\documentclass[12pt]{article}
\usepackage[margin=0.75in]{geometry}
\usepackage{amsmath,amsthm,amssymb}
\usepackage{mathtools}
\usepackage{hyperref}
\usepackage{booktabs}
\usepackage{graphicx}
\graphicspath{{figures/}}
\usepackage{float}
\usepackage{enumitem}
\usepackage{xcolor}
\usepackage{placeins}

\newtheorem{mainthm}{Theorem}

\newtheorem{theorem}{Theorem}[section]
\newtheorem{lemma}[theorem]{Lemma}
\newtheorem{proposition}[theorem]{Proposition}
\newtheorem{corollary}[theorem]{Corollary}

\theoremstyle{definition}
\newtheorem{definition}[theorem]{Definition}

\newtheorem{remark}[theorem]{Remark}

\newcommand{\Du}{\mathbb{D}_u}

\title{Leading Digits of Divisor Sums:\\[6pt]
Explicit Oscillations and the Diophantine Discrepancy of $d(n)$}

\author{
James M.\ Hyman\\
\textit{Department of Mathematics, Tulane University, New Orleans, LA 70118, USA}\\
\texttt{mhyman@tulane.edu}\\
\texttt{ORCID: 0000-0001-5247-5794}
}

\date{November 2026}

\begin{document}
\maketitle

\begin{abstract}
Among the first 500{,}000 values of the sum-of-divisors function $\sigma(n)$, the leading digit~1 appears 18.8\% of the time, against 30.1\% under Benford's Law; among the first 150{,}000, 42\%. We show that this oscillation is permanent, with an Euler-product amplitude, and that for the divisor function the rate of convergence to Benford's Law is a Diophantine property of $\log_{10}2$. For positive multiplicative $f$ with $f(p) \sim p^k$, $k > 0$ and $\sum_p|\log(f(p)/p^k)|/p < \infty$, as for the divisor power sums $\sigma_k$, the numbers $\log_{10}f(n) - k\log_{10}N$, $n \leq N$, modulo~1 have a classical limit law with Euler-product Fourier coefficients. No leading digit has a limiting frequency: for $\sigma(n)$ the limit points of the digit-1 frequency fill the interval from about $0.1866$ to $0.4258$. The discrepancy converges, and for $\sigma_k$ its limit is $\ln 10/(8k) - (\ln 10)^3/(576k^3) + O(k^{-5})$. With a leading constant, $f(p) = c\,p^k e^{r(p)}$ and $r(p) \to 0$, $f$ is Benford exactly when $\log_{10}c$ is irrational or $\sum_p r(p)^2/p = \infty$. The divisor function is Benford, but slowly: the supremum of the admissible powers of $\log\log N$ in its discrepancy is $1/(2w)$, and $1/w$ for $n^k d(n)$, where $w + 1$ is the irrationality exponent of $\log_{10}2$. The same holds for every $f$ with $f(p) = c\,(1 + O(p^{-\vartheta}))$, $\vartheta > 0$, and $\log_{10}c$ irrational, such as the generalized divisor functions, with $\log_{10}c$ in place of $\log_{10}2$. Unconditionally, the discrepancy of $n^k d(n)$ is $O((\log\log N)^{-\gamma})$ for every $\gamma \leq 0.0686$. As $k \to 0$, the amplitude of the first Fourier mode of the significands of $\sigma_k$ behaves like $C k^{\beta}$, with $\beta = 1 - \cos(2\pi\log_{10}2) \approx 1.3152$ and $C$ built from the first-mode Euler product of $d(n)$.
\end{abstract}

\vspace{6pt}

\vspace{3pt}

\section{Introduction}
\label{sec:intro}

\subsection{The Phenomenon}

\begin{figure}[t]
\centering
\includegraphics[width=0.85\textwidth]{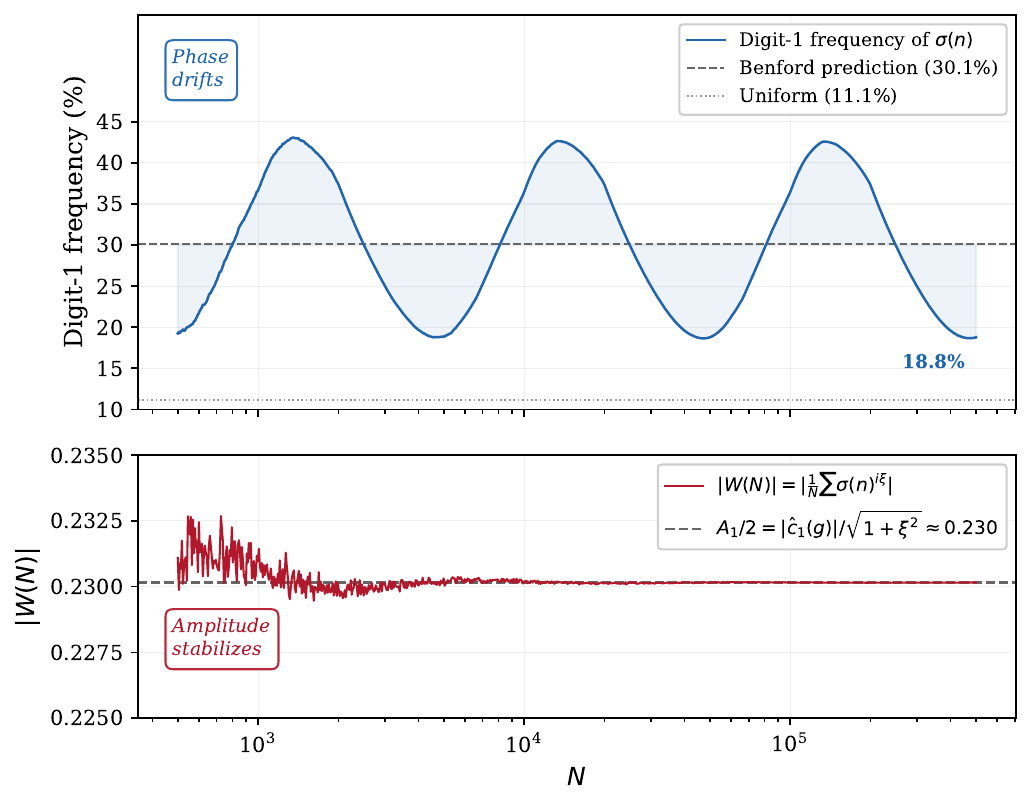}
\caption{\textbf{Top:} The frequency of leading digit~1 among $\sigma(1), \ldots, \sigma(N)$ oscillates between 18\% and 43\% as $N$ varies, far from Benford's prediction of 30.1\% (dashed). \textbf{Bottom:} The modulus of the Weyl sum $|W(N)| = |(1/N)\sum \sigma(n)^{i\xi}|$ stabilizes rapidly to the theoretical value $A_1/2 = |\hat{c}_1(g)|/\sqrt{1+\xi^2} \approx 0.230$ (dashed). The vertical axis of this panel is zoomed to $[0.225, 0.235]$, a window of about $\pm 2\%$ around that value. The contrast is the bridge factorization: the oscillation \emph{amplitude} is $N$-independent and computable from an Euler product over primes, while the \emph{phase} drifts with $N$, producing the dramatic digit-frequency swings in the top panel.}
\label{fig:digit1_oscillation}
\end{figure}

Figure~\ref{fig:digit1_oscillation} shows a striking phenomenon: among the first $N$ values of the sum-of-divisors function $\sigma(n) = \sum_{d \mid n} d$, the frequency of leading digit~1 oscillates between 18\% and 43\% as $N$ varies from $10^3$ to $5 \times 10^5$. At $N = 500{,}000$, digit~1 appears only 18.8\% of the time (far below the 30.1\% predicted by Benford's Law), while middle digits are substantially over-represented (digits~2, 3 and~4 each exceed~14.9\%). At $N = 150{,}000$, the same digit~1 appears at 42\%, well above Benford.

The significand density deviates from its Benford baseline by a single-frequency oscillation:
$\psi_\sigma(s) - 1/(s\ln 10) \approx A\cos(2\pi\log_{10}s + \phi_N)/(s\ln 10)$,
whose amplitude $A \approx 0.46$ is $N$-independent and whose phase $\phi_N$, the negative of the argument of the Weyl sum $W(N)$ of Figure~\ref{fig:digit1_oscillation}, drifts as $-\xi \log N$ (where $\xi = 2\pi/\ln 10$; Remark~\ref{rem:phase_dictionary} gives the phase exactly). Each tenfold increase of $N$ adds $\xi\ln 10 = 2\pi$ to the drift, one full turn, so the pattern repeats with period one in $\log_{10}N$. This paper derives explicit formulas for the amplitude.

The encoding is concrete. Polynomial growth alone already oscillates: the significands of $n^k$ have a first mode of modulus $1/\sqrt{1+k^2\xi^2}$ that never decays. The correction factor $g_k(n) = \sigma_k(n)/n^k$, whose mean is $\zeta(k+1)$, does not create the oscillation of $\sigma_k$; its fluctuations at primes damp it by the factor $|\hat{c}_1(g_k)| < 1$, an Euler product over the primes defined in \S\ref{subsec:main_results}. For $f(n) = n$ the amplitude is $2/\sqrt{1 + \xi^2} \approx 0.688$; for $\sigma$ the factor $|\hat{c}_1(g_1)| \approx 0.669$ brings it down to $0.46$. To within $5\%$ on this family (integer $k \geq 1$) that factor is $\exp(-\xi^2\Du(\sigma_k)^2/2)$, with $\Du(\sigma_k)^2 = P(2k+1) - P(3k+1) + \cdots$, where $\Du$ is the distance of Definition~\ref{def:Du} and $P(s) = \sum_p p^{-s}$ is the prime zeta function (Supplement Proposition~{S6.3}). So $\zeta(k+1)$ fixes the mean of $g_k$, and the prime zeta function fixes how far the digits fall short of the oscillation of $n^k$.

The connection is structural: the classical identity $\sum \sigma_k(n)/n^s = \zeta(s)\zeta(s-k)$ shows that $\sigma_k$ is generated by zeta functions. The digit amplitude, however, is the Euler product $|\hat{c}_1(g_k)|$, not a function of $\zeta(s)\zeta(s-k)$ itself.

\subsection{Main Results}
\label{subsec:main_results}

Throughout, $\xi = 2\pi/\ln 10$, $\theta = \log_{10}2$, and $f$ is a positive multiplicative function. We write $D_N(f)$ for the extreme discrepancy modulo~$1$ of the numbers $\log_{10}f(n)$, $n \leq N$: the largest difference, over arcs $I$ of $\mathbb{R}/\mathbb{Z}$, between the share of these numbers in $I$ and the length $|I|$. It tends to~$0$ exactly when $f$ satisfies Benford's Law. We write $D(\nu) = \sup_I|\nu(I) - |I||$ for that of a probability measure $\nu$ on $\mathbb{R}/\mathbb{Z}$, the supremum taken over arcs~$I$. When $f(p) \sim p^k$ the correction factor is $g(n) = f(n)/n^k$, and its Euler products are
\[
\hat{c}_\ell(g) = \prod_p\Bigl(1 - \frac{1}{p}\Bigr)\sum_{a \geq 0}\frac{g(p^a)^{i\ell\xi}}{p^a}, \qquad \ell \geq 1.
\]
For $\sigma_k(n) = \sum_{d \mid n}d^k$ we write $g_k(n) = \sigma_k(n)/n^k$. The first theorem explains Figure~\ref{fig:digit1_oscillation}.

\begin{mainthm}[The limit law when $c = 1$]
\label{thm:A}
Let $k > 0$, and let $f(p) \sim p^k$ with $\sum_p|\log g(p)|/p < \infty$. As $N \to \infty$, the numbers $\log_{10}f(n) - k\log_{10}N$, $n \leq N$, taken modulo~$1$, converge in distribution to a law $\nu_f$ with a bounded density and Fourier coefficients
\begin{equation}
\hat{\nu}_f(\ell) = \frac{\hat{c}_\ell(g)}{1 + ik\ell\xi}, \qquad \ell \geq 1.
\label{eq:A_coeff}
\end{equation}
Consequently:
\begin{enumerate}[label=(\roman*), nosep]
\item the first digit mode has the $N$-independent amplitude
\begin{equation}
A(f) = \lim_{N \to \infty}2\,\Bigl|\frac{1}{N}\sum_{n \leq N}f(n)^{i\xi}\Bigr| = \frac{2|\hat{c}_1(g)|}{\sqrt{1 + k^2\xi^2}};
\label{eq:A_amplitude}
\end{equation}
\item for each digit $d$, the frequency of leading digit~$d$ among $f(1), \ldots, f(N)$ has no limit, and its limit points fill a closed interval of positive length;
\item the discrepancy converges: $D_N(f) \to D(\nu_f)$. For $f = \sigma_k$ with $k \geq 1$ an integer, $D(\nu_{\sigma_k}) = \ln 10/(8k) - (\ln 10)^3/(576k^3) + O(k^{-5})$.
\end{enumerate}
\end{mainthm}

The second theorem treats a leading constant $c \neq 1$ at the primes, as for the divisor function, where $d(p) = 2$.

\begin{mainthm}[Leading constants]
\label{thm:B}
Let $f(p) = c\,p^k e^{r(p)}$, where $c > 0$ and $k \geq 0$ are constants and $r(p) \to 0$.
\begin{enumerate}[label=(\roman*), nosep]
\item $f$ satisfies Benford's Law if and only if $\log_{10}c$ is irrational or $\sum_p r(p)^2/p = \infty$.
\item If $|r(p)| \leq C p^{-\vartheta}$ for some $C, \vartheta > 0$ (we may take $\vartheta \leq 1/2$), then for each $\ell \geq 1$, with $z_\ell = c^{i\ell\xi}$ and $\beta_\ell(c) = 1 - \cos(2\pi\ell\log_{10}c)$,
\[
\frac{1}{N}\sum_{n \leq N}f(n)^{i\ell\xi} = \frac{G_{f,\ell}}{\Gamma(z_\ell)}\cdot\frac{N^{ik\ell\xi}(\log N)^{z_\ell - 1}}{1 + ik\ell\xi} + O\bigl((\log N)^{-\beta_\ell(c) - 1}\bigr),
\]
where $G_{f,\ell}$ is an absolutely convergent Euler product. For $d(n)$ every $G_{f,\ell}/\Gamma(z_\ell)$ is nonzero.
\end{enumerate}
\end{mainthm}

For $d(n)$ every mode decays, and the third theorem says how fast its digits approach Benford's Law.

\begin{mainthm}[The discrepancy of $d(n)$]
\label{thm:C}
Let $q_j$ be the continued-fraction denominators of $\theta = \log_{10}2$, and put $w = \limsup_{j \to \infty}\log q_{j+1}/\log q_j$, so that $w + 1$ is the irrationality exponent of~$\theta$ and $1 \leq w \leq 14.5640221$. Let $\mathcal{L} = \log\log N$.
\begin{enumerate}[label=(\roman*), nosep]
\item The supremum of the $\gamma \geq 0$ with $D_N(d) = O(\mathcal{L}^{-\gamma})$ is $1/(2w)$.
\item For each integer $k \geq 1$, the supremum of the $\gamma \geq 0$ with $D_N(n^kd(n)) = O_k(\mathcal{L}^{-\gamma})$ is $1/w$.
\item Unconditionally $D_N(d) \gg \mathcal{L}^{-1/2}$ and $D_N(n^kd(n)) \gg 1/(k\mathcal{L})$, and these orders are attained, $D_N(d) = O(\mathcal{L}^{-1/2})$ and $D_N(n^kd(n)) = O_k(\mathcal{L}^{-1})$, if and only if $\theta$ has bounded partial quotients.
\end{enumerate}
In particular $D_N(n^kd(n)) = O_k(\mathcal{L}^{-\gamma})$ for every $\gamma \leq 1/14.5640221 = 0.0686\ldots$.
\end{mainthm}

The rate is slow in any case: even at $N = 10^{100}$, $\mathcal{L} = \log\log N$ is only about $5.44$.

The last theorem joins the two regimes: as $\varepsilon \to 0$ the functions $\sigma_\varepsilon$ approach $d = \sigma_0$.

\begin{mainthm}[The limit $k \to 0$]
\label{thm:D}
For real $\varepsilon > 0$ let $g_\varepsilon(n) = \sigma_\varepsilon(n)/n^\varepsilon$. Put $z = 2^{i\xi}$, $\beta = \beta_1(2) = 1 - \cos(2\pi\theta) \approx 1.3152$, and
\begin{gather*}
G_1 = \prod_p\Bigl(1 - \frac{1}{p}\Bigr)^{z}\sum_{a \geq 0}\frac{(a+1)^{i\xi}}{p^a}, \\ \mathcal{J} = \int_0^1\frac{B(u) - z + 1}{u}\,du + \int_1^\infty\frac{B(u)}{u}\,du, \qquad B(u) = (1 + e^{-u})^{i\xi} - 1.
\end{gather*}
Then, as $\varepsilon \to 0^+$,
\[
\hat{c}_1(g_\varepsilon) = G_1\,e^{(z - 1)\gamma + \mathcal{J}}\,\varepsilon^{1 - z}\bigl(1 + O(\varepsilon)\bigr),
\]
where $\gamma$ is Euler's constant. In particular the amplitude of $\sigma_\varepsilon$ is $A_\varepsilon = C\varepsilon^\beta(1 + O(\varepsilon))$ with $C = 2|G_1|e^{-\beta\gamma + \mathrm{Re}\,\mathcal{J}} \approx 1.705$.
\end{mainthm}

\noindent Theorem~\ref{thm:A} is proved in \S\ref{sec:family} (Theorems~\ref{thm:bridge_general} and~\ref{thm:rotating}). The limit law and its coefficients~\eqref{eq:A_coeff} are the classical characteristic function of Elliott--Ryavec and Levin--Timofeev read at the frequencies $\ell\xi$ (Remark~\ref{rem:ERLT}). Part~(i), the \emph{bridge factorization}, is its first mode; it splits the amplitude into an arithmetic Euler product and a dilution factor from polynomial growth. Parts~(ii) and~(iii) are what we deduce from the limit law. For $\sigma(n)$ the coefficients~\eqref{eq:A_coeff} put the extreme limit points of the digit-1 frequency at $0.1866$ and $0.4258$, computed to within $2 \times 10^{-4}$ (\S\ref{subsec:limitD}), which is the swing between $18\%$ and $43\%$ in Figure~\ref{fig:digit1_oscillation}. For $\sigma_k$ the amplitude decays like $\ln 10/(\pi k)$ and the limiting discrepancy like $\ln 10/(8k)$ (Corollary~\ref{cor:benford_k}). Proposition~\ref{prop:rateA} adds a rate: for $\sigma_k$ the empirical law is within $O((\log N)^{-B})$ of the rotated limit law, uniformly over arcs, for every~$B$.

Theorem~\ref{thm:B} is proved in \S\ref{sec:boundaries}: part~(i) is Theorem~\ref{thm:nps}, and part~(ii) is Theorem~\ref{thm:selberg_delange} with Corollaries~\ref{cor:log10c} and~\ref{cor:dn_modes}. Part~(i) needs no rate at the primes. For $d(n)$, with $c = 2$ and $k = 0$, the record-slow modes sit at the continued-fraction denominators of~$\theta$, and they decay too slowly for any computation to see the limit (Table~\ref{tab:dn_modes}).

Theorem~\ref{thm:C} is proved in \S\ref{sec:dn}. It says that the rate at which $d(n)$ becomes Benford is a Diophantine property of $\log_{10}2$. Whether $\theta$ has bounded partial quotients, or even $w = 1$, is not known. Theorem~\ref{thm:constant_prime} extends Theorem~\ref{thm:C} to every positive multiplicative $F$ with $F(p) = c$ and $\log_{10}c$ irrational, such as the generalized divisor functions $\tau_m$, with an unconditional exponent whenever $c$ is a product of powers of $2$, $3$, $5$ and~$7$. Theorem~\ref{thm:near_c} keeps the exact exponents when the prime values only approach~$c$, $F(p) = c(1 + O(p^{-\vartheta}))$.

Theorem~\ref{thm:D} is proved in \S\ref{sec:regularization} (Theorem~\ref{thm:limit0} and Corollary~\ref{thm:regularization}). The exponent $\beta$ is the decay exponent in $\log N$ of the first mode of $d(n)$, and $G_1$ is the Euler product in its constant. With $\varepsilon = 1/\log N$ the leading terms of the two first modes, the limit in $N$ at fixed $\varepsilon$ for $\sigma_\varepsilon$ and the mode at $N$ for $d(n)$, differ by the factor $\Gamma(z)e^{(z - 1)\gamma + \mathcal{J}}$, of modulus $0.722$ (Remark~\ref{rem:regularization}). Proposition~\ref{prop:limit0_first} gives the first-order term, $A_\varepsilon = C\varepsilon^\beta(1 + \varepsilon\,\mathrm{Re}\,A^{(1)} + O(\varepsilon^2))$ with $\mathrm{Re}\,A^{(1)} \approx -1.26724$.

\subsection{What Was Known, and What Is New}
\label{subsec:known}

The digit distribution question has a long history, from Newcomb~\cite{newcomb1881note} and Benford~\cite{benford1938law} through Pinkham's scale-invariance characterization~\cite{pinkham1961distribution}, the equidistribution connection of Diaconis~\cite{diaconis1977distribution}, and Hill's characterization~\cite{hill1995statistical} (see Berger and Hill~\cite{berger2015introduction,berger2021mathematics} for detailed treatments) and the asymptotic analysis of Kontorovich and Miller~\cite{kontorovich2005benfords} and Lagarias and Soundararajan~\cite{lagarias2006benfords} for Benford behavior of arithmetic dynamical systems. Recent arithmetic examples include Benford behavior of large prime factors~\cite{pollack2023benford}. Most recently, Chandee, Li, Pollack, and Singha Roy~\cite{chandee2023benfords} provided a qualitative criterion (based on Hal\'asz's theorem~\cite{halasz1968mittelwerte}; see also Koukoulopoulos~\cite{koukoulopoulos2019distribution}) for when a multiplicative function satisfies Benford's Law. Our work is \emph{quantitative}: we explain not just that $\sigma(n)$ fails to be Benford, but \emph{how} it fails, with explicit $N$-independent amplitude $A \approx 0.46$, given by an Euler product that for $\sigma$ is approximated through prime zeta values, $P(3)$ first. For polynomial growth at primes with leading constant~$1$, their criterion is the limiting case $\Du = \infty$ of our framework (Supplement, \S{S4} and Corollary~{S4.2}).

The qualitative theory of digit distributions for multiplicative functions is well developed, from Delange's equidistribution criterion~\cite[\S5]{delange1971quelques} through Hal\'asz's mean-value dichotomy~\cite{halasz1968mittelwerte} to the recent sharp Benford criterion of Chandee--Li--Pollack--Singha Roy~\cite{chandee2023benfords} (Supplement, \S{S4}). These results determine \emph{whether} a function satisfies Benford's Law. The distribution of $\log f(n)$ is classical too. For an additive function $F(n) = c\log n + h(n)$ with $\sum_p \min(1, h(p)^2)/p < \infty$, Elliott and Ryavec~\cite{elliott1971distribution} and, independently, Levin and Timofeev~\cite{levin1971analytic} proved that a translate of $F(n)$ has a limit law with an explicit characteristic function; we use the general form for real additive functions in~\cite[Thm.~7.1]{elliott1979probabilistic}. Read at the digit frequency, that characteristic function already gives the modulus of the first digit mode of $f = e^F$ as an Euler product times $1/\sqrt{1+c^2\xi^2}$ (Remark~\ref{rem:ERLT}). The companion paper~\cite{hyman2026prime} proves an oscillating digit law for the whole pretentious class.

The limit law of Theorem~\ref{thm:A} and its Fourier coefficients~\eqref{eq:A_coeff} are this classical characteristic function read at the frequencies $\ell\xi$. What is new in Theorem~\ref{thm:A} is what we deduce from it: every digit frequency oscillates, with explicit limit points, and the discrepancy converges, with leading constant $\ln 10/(8k)$ for $\sigma_k$. Theorem~\ref{thm:B}(i) is a consequence of the criterion of CLPSR, whose distance we evaluate for leading constants $c \neq 1$ without a rate at the primes. For $d(n)$, Aursukaree and Chandee~\cite{aursukaree2016equidistribution} proved Benford's Law by the Selberg--Delange method, as reported in~\cite{chandee2023benfords}. We have not been able to consult their paper, and the asymptotic of any fixed mode in Corollary~\ref{cor:dn_modes} may be in it. %
The paper uses three kinds of result. Its classical inputs are the limit law of an additive function behind Theorem~\ref{thm:A} (Remark~\ref{rem:ERLT}), the Selberg--Delange asymptotics of \S\ref{subsec:counterexample}, and the criterion of Chandee, Li, Pollack and Singha Roy in Theorem~\ref{thm:B}. Several classical objects are made explicit here: the amplitude for $\sigma_k$ and the Jordan totients $J_k$, its monotonicity in~$k$, the split between natural and logarithmic density, and a Gaussian approximation of the amplitude through the prime zeta function, which on the $\sigma_k$ family with integer $k \geq 1$ is certified to within $5\%$ by interval arithmetic (Supplement \S{S6}). As far as we know, the following are new: the nonvanishing of every constant $G_\ell/\Gamma(z_\ell)$ for $d(n)$; the order of the discrepancy of $d(n)$ and $n^kd(n)$ and its exact exponents in terms of the partial quotients of $\log_{10}2$ (Theorem~\ref{thm:C}), with their extension to every multiplicative function with a constant prime value (Theorem~\ref{thm:constant_prime}); and the limit $k \to 0$, with the Euler product it shares with $d(n)$ (Theorem~\ref{thm:D}).

Two probabilistic models explain the shape of the exponents. For a random walk $S_m\theta$ modulo~$1$ with nondegenerate integer steps, Berkes and Borda~\cite{berkes2023random} recall that the law after $m$ steps is within $O(m^{-1/(2\gamma)})$ of uniform when $\inf_hh^\gamma\|h\theta\| > 0$, where $\|x\|$ is the distance from $x$ to the nearest integer, and that this is sharp; Su~\cite{su1998convergence} had obtained such rates for the walk with steps $\pm\theta$, sharp for quadratic irrationals and up to an $\varepsilon$ in the exponent for irrationals of finite type. For the rotation $a^n$ itself the Benford error is the interval discrepancy of $\{n\log_{10}a\}$, so its size depends on the Diophantine type of $\log_{10}a$ through the theorems of Ostrowski and Kesten~\cite{cai2020surprising}. A Poisson number of steps gives the damping seen here: if $P_{\mathcal{L}}$ is Poisson with mean $\mathcal{L} = \log\log N$ and $e(x) = e^{2\pi ix}$, then $\mathbb{E}\,e(h\theta P_{\mathcal{L}}) = \exp(\mathcal{L}(e(h\theta) - 1))$ has modulus $e^{-\beta_h\mathcal{L}}$, with $\beta_h = 1 - \cos(2\pi h\theta)$. In arithmetic, Kowalski and Nikeghbali~\cite[\S4]{kowalski2010mod} show that $\omega(n) - 1$, where $\omega(n)$ is the number of distinct prime factors of~$n$, converges in the mod-Poisson sense with parameter $\mathcal{L}$, uniformly in~$u$, with limit $\Phi(u)$, an Euler product divided by $\Gamma(e^{iu} + 1)$. With $u_h = 2\pi h\log_{10}c$ and $z_h = e^{iu_h}$, the $h$-th mode of $c^{\omega(n)}$ is therefore
\begin{equation*}
\frac{1}{N}\sum_{n \leq N} e^{iu_h\omega(n)} = e^{\mathcal{L}(z_h - 1)}\bigl(z_h\Phi(u_h) + o(1)\bigr).
\end{equation*} The arithmetic adds three things to these models: bounds for the Euler and reciprocal-Gamma factors that hold uniformly in the mode and survive at resonant frequencies (Supplement Lemmas~{S7.3} and~{S7.7}); the survival of a resonant mode when the prime values are perturbed, through the choice between $q$ and $2q$ (Theorem~\ref{thm:near_c}); and the second exponent $1/w$, which the weight $n^k$ produces through the factor $1/(1 + ikh\xi)$ (Theorem~\ref{thm:C}). The discrepancy here is also that of an empirical distribution along $n \leq N$, not of a law at a fixed time.

For the single function $c^{\omega(n)}$ the arithmetic is already in the literature: this formula bounds every mode by a constant times $e^{-\beta_h\mathcal{L}}$, uniformly in~$h$, and keeps the modes away from zero at the resonant frequencies, where $\beta_h\mathcal{L} = O(1)$; with the arguments of \S\ref{sec:dn} it gives the unweighted part of Theorem~\ref{thm:constant_prime} for $c^{\omega(n)}$. The general theorems need more, because a resonant mode can vanish. If $F(2^a) = \sqrt{10}$ for $a \geq 1$ and $F(p^a) = c^a$ at odd primes, the factor of $G_h$ at $p = 2$ is $2^{-z_h}(1 + (-1)^h)$, which vanishes at every odd~$h$. Consecutive convergent denominators of $\theta_c$ are coprime, so infinitely many of them are odd. Doubling the frequency removes the obstruction: Supplement Lemma~{S7.7} gives $\max(|G_h|, |G_{2h}|) \gg (\log(2 + h))^{-2}$, and since only $p = 2$ is exceptional this function satisfies Theorem~\ref{thm:near_c}(iv), which gives a lower bound independent of~$h$.

\subsection{Organization}

Section~\ref{sec:prelim} sets notation. Section~\ref{sec:family} proves Theorem~\ref{thm:A} and evaluates the amplitude for $\sigma_k$ and $J_k$. Sections~\ref{sec:boundaries}, \ref{sec:dn} and~\ref{sec:regularization} prove Theorems~\ref{thm:B}, \ref{thm:C} and~\ref{thm:D}. Section~\ref{sec:numerical} compares the formulas with direct computation, and \S\ref{sec:conclusion} lists limitations and open problems. An online Supplement holds the coefficients $L_k$, the digit fingerprint, base dependence, the comparison with CLPSR, the phase formula, the Gaussian approximation of the amplitude and its accuracy, parameter recovery, the second digit and twisted divisor sums. Its \S{S7} holds lemmas and proofs that are part of the argument of \S\ref{sec:dn}, and \S{S11} proves Propositions~\ref{prop:rateA} and~\ref{prop:limit0_first}. The Supplement is part of the article, and the table at the start of \S\ref{sec:dn} lists where each ingredient of Theorem~\ref{thm:C} lies.

\section{Preliminaries}
\label{sec:prelim}

We recall standard notation and establish the tools used throughout.
For a positive real $x$, the \emph{significand} is $S(x) = 10^{\{\log_{10} x\}} \in [1,10)$.
A sequence satisfies Benford's Law if its significands have the density $\psi_B(s) = 1/(s \ln 10)$ on $[1, 10)$. This is the strong sense, for the full significand and not only the first digit, used by Chandee, Li, Pollack and Singha Roy~\cite{chandee2023benfords}.
By Diaconis's classical equivalence~\cite{diaconis1977distribution}, a sequence $\{x_n\}$ is Benford if and only if $\{\log_{10}|x_n|\}$ is uniformly distributed modulo~$1$. This reformulation reduces the digit-distribution question to a question about equidistribution mod~$1$, which is the starting point for all results that follow. The leading digit of $x$ is $d$ exactly when $\{\log_{10}x\}$ lies in $[\log_{10}d, \log_{10}(d+1))$, an interval of length $\log_{10}(1 + 1/d)$, which is Benford's probability for~$d$.
The key objects are the following.

\begin{definition}[Correction Factor]
\label{def:correction_factor}
For a positive multiplicative function $f$ whose prime values satisfy $f(p) \sim p^k$ as $p \to \infty$ for a constant $k \geq 0$ (polynomial growth of degree $k$ at primes), the \emph{correction factor} is $g(n) = f(n)/n^k$. It is multiplicative, satisfies $g(p) = f(p)/p^k \to 1$ at primes, and captures the deviation of $f$ from pure polynomial growth. This prime-value condition is the appropriate notion of growth order: the pointwise ratio $f(n)/n^k$ need not converge (for $\sigma_k$ it does not, since $\sigma_k(n)/n^k$ oscillates and is unbounded for $k=1$), yet $g$ remains well defined and its significand statistics are the object of study. The leading constant is not a free normalization. If instead $f(p) \sim c\,p^k$ with $c \neq 1$, the quotient $f(n)/(cn^k)$ is no longer multiplicative, and the oscillation behaves differently: under a power saving at primes its first mode decays with $N$ unless $\log_{10} c$ is an integer (\S\ref{sec:boundaries}). Every function treated before \S\ref{sec:boundaries} has $c = 1$.
\end{definition}

The associated \emph{logarithmic bias} is
\[
L_f = \sum_p \frac{\log g(p)}{p},
\]
a prime sum, convergent when $\sum_p |\log g(p)|/p < \infty$, measuring the weighted average deviation of $g$ from unity at primes. For the divisor sum family, $L_{\sigma_k} = \sum_p \log(1+p^{-k})/p \approx P(k+1)$, a value of the prime zeta function (\S\ref{sec:family}). This quantity controls the oscillation phase (Supplement, Theorem~{S5.1}). The key analytic invariant is the following extension of the Granville--Soundararajan pretentious distance~\cite{granville2007large} to unbounded functions.

\begin{definition}[Unbounded Pretentious Distance]
\label{def:Du}
For a multiplicative function $f$ with correction factor $g$, the \emph{unbounded pretentious distance} is
\begin{equation}
\Du(f)^2 = \sum_p \frac{(\log g(p))^2}{p}.
\label{eq:Du}
\end{equation}
\end{definition}

It is $0$ when $g(p) = 1$ at every prime, as for $n^k$, and infinite for $d(n)$, where $g(p) = 2$.

\noindent Since $\Du(f)$ is the weighted $\ell^2$-norm of the additive function $H(p) = \log g(p)$ over primes (with weight $1/p$), it satisfies the triangle inequality by Minkowski's inequality: $\Du(f_1 f_2) \leq \Du(f_1) + \Du(f_2)$. Read as a distance, $\Du(f_1/f_2)$ is only a pseudometric: it sees prime values alone, so functions that agree at every prime are at distance~$0$. The classical Hal\'asz--Elliott convergence theorems apply because the associated function $g(n)^{i\xi}$ is bounded ($|g(n)^{i\xi}| = 1$ for all $n$), so the extension to unbounded $f$ introduces no new analytic difficulties.

For example, $\sigma(n)$ has $g(p) = (1+p)/p$, giving $\Du(\sigma) \approx 0.35$ (\S\ref{sec:sigma}). The series $\Du(f)^2$ is not new as a quantity: it is the second-moment series $\sum_p h(p)^2/p$ of the additive function $h = \log g$ that appears in the theorems of Erd\H{o}s--Wintner~\cite{erdos1939additive} and of Elliott--Ryavec and Levin--Timofeev~\cite[Thms.~5.1 and~7.1]{elliott1979probabilistic}. What we add is its reading as a pretentious distance for unbounded functions, in the Granville--Soundararajan sense, that approximates the digit amplitude. The companion paper~\cite{hyman2026prime} develops it into the Prime Approximation Condition for arbitrary multiplicative functions. A parallel extension to unbounded multiplicative functions in a different theorem-class was carried out by Mangerel~\cite{mangerel2023divisor}, who extended the Matom\"aki--Radziwi{\l}{\l} short-interval theorem to divisor-bounded multiplicative functions that are uniformly bounded on primes but not by~$1$. The setting of the present paper differs: $\sigma_k$ is unbounded at primes too, $\sigma_k(p) = 1 + p^k$, but it is bounded relative to $p^k$, and the function whose mean value matters, $g_k^{i\xi}$, has modulus one. The series enters this paper through the Gaussian law of Supplement Theorem~{S6.1}, which approximates the oscillation amplitude of $\sigma_k$ (Supplement Proposition~{S6.3}); Supplement \S{S6} shows where that law fails.

\begin{remark}[Relation to the classical pretentious distance]
\label{rem:Du_vs_D}
The Granville--Soundararajan distance is defined for functions bounded by~$1$, so for a positive multiplicative $f$ it applies to the unimodular function $g^{i\xi}$, not to $f$ or $g$. With $H(p) = \log g(p)$ we have $1 - \mathrm{Re}\,g(p)^{i\xi} = 1 - \cos(\xi H(p))$, and the two-sided bound $y^2/2 - y^4/24 \leq 1 - \cos y \leq y^2/2$ gives
\[
\frac{\xi^2}{2}\,\Du(f)^2 - \frac{\xi^4}{24}\,S_4(f) \;\leq\; \mathbb{D}(g^{i\xi}, 1; \infty)^2 \;\leq\; \frac{\xi^2}{2}\,\Du(f)^2, \qquad S_4(f) = \sum_p \frac{(\log g(p))^4}{p}.
\]
So, up to the factor $\xi/\sqrt{2}$ and a fourth-order error, $\Du$ is the classical distance of the function whose mean value produces the digit oscillation; the Supplement (Corollary~{S4.2}) uses the same bound at every frequency $\ell\xi$. Unlike $\mathbb{D}(g^{i\xi}, 1)$, $\Du$ does not depend on the frequency, which is why it is the same in every base (Supplement, Theorem~{S3.1}).
\end{remark}

\noindent\textbf{Conventions.} A subscripted $L$, as in $L_f$, $L_{\sigma_k}$ or $L_F$, is always a logarithmic bias $\sum_p (\log g(p))/p$, and $L(s,\chi)$ with an argument is always a Dirichlet $L$-function; bare $L$ does not occur. The amplitude is always decorated: $A_k$ for $\sigma_k$, $A(g)$ for a correction factor, $A_\varepsilon$ for the regularized amplitude and $\hat{A}$ for an empirical value. The subscript $u$ in $\Du$ stands for ``unbounded''. Logarithms: $\log_{10}$ is always written out, $\ln$ is the natural logarithm beside a constant or an explicit number, such as $\ln 10$ or $\ln 2$, and bare $\log$ is the natural logarithm in prime sums and asymptotics.
\section{Explicit Oscillations when $c = 1$}
\label{sec:family}

This section proves Theorem~\ref{thm:A}. We begin with $\sigma(n)$, prove the bridge factorization for general~$f$ with leading constant~$1$, give the rate and the split between natural and logarithmic density, and then prove the limit law. The section ends with the evaluation for $\sigma_k$ and $J_k$.

\subsection{Motivating Example: $\sigma(n)$}
\label{sec:sigma}

Before proving the general result, we summarize the key objects for $\sigma(n) = \sum_{d \mid n} d$, which serves as the prototype for the family $\sigma_k$.

The correction factor $g_\sigma(n) = \sigma(n)/n$ satisfies $g_\sigma(p) = 1 + 1/p$ at primes. Under Definition~\ref{def:correction_factor}, the correction factor $g_k(n) = \sigma_k(n)/n^k$ has asymptotic mean $\zeta(k+1)$ rather than unity. This choice keeps the prime values $g_k(p) = 1 + p^{-k}$ transparent; the constant $\zeta(k+1)$ enters through the mean-value theory (the pole of $\zeta(s)\zeta(s-k)$ at $s = k+1$) rather than through the normalization. The unbounded pretentious distance is
\begin{equation}
\Du(\sigma)^2 = \sum_p \frac{(\log(1 + 1/p))^2}{p} = P(3) - P(4) + O(P(5)).
\label{eq:Du_sigma}
\end{equation}
Using $P(3) = 0.174763$ and $P(4) = 0.076993$ (computed by explicit summation over $10^6$ primes using the provided scripts; the classical tables of Fr\"oberg~\cite{froberg1968prime} give consistent values), the leading-order approximation gives $\Du \approx 0.31$; including higher-order terms, the full series converges to $\Du(\sigma) \approx 0.35$. All prime zeta function values cited in this paper are computed to at least six decimal places by the same method.

The explicit $N$-independent parameters for $\sigma(n)$ are: pretentious distance $\Du \approx 0.35$, logarithmic bias $L_\sigma = \sum_p \log(1+1/p)/p \approx 0.384$, correction factor amplitude $2|\hat{c}_1(g)| \approx 1.34$, and significand amplitude $A \approx 0.46$ (the amplitudes are verified in Table~\ref{tab:validation}, and $L_\sigma = L_1$ is in Supplement Table~{S1}). The phase $\phi_N$ drifts with the truncation limit~$N$ (Figure~\ref{fig:digit1_oscillation}). With the drift $-\xi\log N$ removed, its fixed part is $-\arg\hat{c}_1(g_1) + \arctan\xi \approx +0.03$\,rad, against $+0.17$\,rad from the linear prediction $-\xi L_\sigma$ of Supplement Theorem~{S5.1} (\S{S5}). The 5\% discrepancy between the Gaussian approximation ($A \approx 0.44$) and the empirical value arises from the correction $\delta_1 \approx 0.0471$ (Supplement Proposition~{S6.3}).

Euler's totient $\varphi(n)$ provides a useful contrast: $L_\varphi \approx -0.580$ (all negative terms), giving near-antiphase oscillation with $\sigma(n)$. Supplement Figure~{S2} displays the resulting oscillatory significand density of $\sigma(n)$ at $N = 500{,}000$. The general family $\sigma_k$ and Jordan's totient $J_k$ are treated below.

\subsection{The Family $\sigma_k(n)$}

The \emph{divisor power sum} is defined by
\[
\sigma_k(n) = \sum_{d \mid n} d^k.
\]
Special cases include $\sigma_0(n) = d(n)$ (divisor count), $\sigma_1(n) = \sigma(n)$ (sum of divisors), and $\sigma_2(n)$ (sum of squares of divisors).

\begin{proposition}[Properties at Primes]
For primes $p$ and $k \geq 0$:
\begin{equation}
\sigma_k(p) = 1 + p^k, \quad g_k(p) = \frac{\sigma_k(p)}{p^k} = 1 + p^{-k}.
\label{eq:sigma_k_prime}
\end{equation}
\end{proposition}

The Dirichlet series $\sum_{n=1}^\infty \sigma_k(n) n^{-s} = \zeta(s) \zeta(s-k)$ for $\mathrm{Re}\,s > k+1$ links $\sigma_k$ directly to the Riemann zeta function.

\noindent For this family and $k > 0$ the logarithmic bias is
\[
L_k = L_{\sigma_k} = \sum_p \frac{\log(1 + p^{-k})}{p} = P(k+1) - \frac{P(2k+1)}{2} + O(P(3k+1)),
\]
by the series for $\log(1 + x)$, with $L_1 = 0.384031$, $L_2 = 0.159227$ and $L_3 = 0.073155$ (Supplement, Theorem~{S1.1} and Table~{S1}). It does not depend on~$N$. For $k = 0$ the sum diverges, $L_0 = (\ln 2)\sum_p 1/p = \infty$ (\S\ref{sec:regularization}).

\subsection{The Bridge Factorization}
\label{subsec:bridge}

\begin{theorem}[Bridge Factorization]
\label{thm:bridge_general}
Let $f$ be a positive multiplicative function whose prime values satisfy $f(p) \sim p^k$ as $p \to \infty$ for a constant $k > 0$, with correction factor $g(n) = f(n)/n^k$. If
\[
\sum_p \frac{|\log g(p)|}{p} < \infty,
\]
then $\Du(f) < \infty$, the Euler product $\hat{c}_1(g) = \prod_p (1-1/p)\sum_{a \geq 0} g(p^a)^{i\xi} p^{-a}$ converges absolutely, and the first Fourier coefficient of the empirical distribution of $\log_{10}f(n)$ modulo~$1$, $n \leq N$, has a limiting modulus
\[
\left|\frac{1}{N}\sum_{n=1}^{N} f(n)^{i\xi}\right| = \frac{|\hat{c}_1(g)|}{\sqrt{1 + k^2\xi^2}} + o(1),
\qquad
A(f) = \frac{2|\hat{c}_1(g)|}{\sqrt{1 + k^2\xi^2}}.
\]
The Euler product, and hence $A(f)$, is nonzero if and only if $g(2^a)^{i\xi} \neq -1$ for at least one $a \geq 1$.
\end{theorem}

The two factors have separate sources. In $f(n)^{i\xi} = n^{ik\xi}g(n)^{i\xi}$ the first factor turns slowly and averages to $N^{ik\xi}/(1 + ik\xi)$; the second varies with the factorization of $n$ but has the mean $\hat{c}_1(g)$; summation by parts shows that the average of the product is the product of the averages.

\begin{proof}
Since $\log g(p) \to 0$, we have $(\log g(p))^2 \leq |\log g(p)|$ for all but finitely many primes, so $\Du(f)^2 = \sum_p (\log g(p))^2/p < \infty$. The hypothesis also gives $\sum_p |g(p)^{i\xi} - 1|/p \leq \xi \sum_p |\log g(p)|/p < \infty$, and in each local factor the terms with $a \geq 2$ contribute at most $2/(p(p-1))$, so the Euler product $\hat{c}_1(g)$ converges absolutely. The theorem of Delange, Wirsing and Hal\'asz~\cite[Thm.~6.3]{elliott1979probabilistic}, applied to the unimodular multiplicative function $g^{i\xi}$, shows that $T(x) = \sum_{n \leq x}g(n)^{i\xi} = \hat{c}_1(g)\,x + E(x)$ with $E(x) = o(x)$, and that $\hat{c}_1(g) \neq 0$ exactly when $g(2^a)^{i\xi} \neq -1$ for some $a \geq 1$. The product shows the same thing directly: for odd $p$, $|\sum_{a \geq 1} g(p^a)^{i\xi}p^{-a}| \leq 1/(p-1) < 1$, so only the factor at $p = 2$ can vanish, and it vanishes exactly when every $g(2^a)^{i\xi}$ equals~$-1$.

Since $f(n)^{i\xi} = n^{ik\xi}g(n)^{i\xi}$, Abel's summation formula gives
\[
\sum_{n=1}^{N} f(n)^{i\xi} = T(N)\,N^{ik\xi} - ik\xi \int_1^N T(t)\, t^{ik\xi - 1}\, dt.
\]
The boundary term is $\hat{c}_1(g)N^{1+ik\xi} + o(N)$, and since $\int_1^N |E(t)|\,t^{-1}\,dt = o(N)$,
\[
\int_1^N T(t)\, t^{ik\xi-1}\, dt = \hat{c}_1(g)\int_1^N t^{ik\xi}\,dt + o(N) = \frac{\hat{c}_1(g)}{1+ik\xi}\, N^{1+ik\xi} + o(N).
\]
Dividing by $N$ and combining the two contributions,
\begin{equation}
\frac{1}{N}\sum_{n=1}^{N} f(n)^{i\xi} = \hat{c}_1(g)\, N^{ik\xi}\Bigl(1 - \frac{ik\xi}{1 + ik\xi}\Bigr) + o(1) = \frac{\hat{c}_1(g)}{1 + ik\xi}\, N^{ik\xi} + o(1).
\label{eq:bridge_identity}
\end{equation}
Since $|N^{ik\xi}| = 1$, the modulus is $|\hat{c}_1(g)|/\sqrt{1 + k^2\xi^2} + o(1)$.
\end{proof}

\noindent When $\hat{c}_1(g) \neq 0$, the complex mean in~\eqref{eq:bridge_identity} does not converge, because the factor $N^{ik\xi}$ rotates, but its modulus does. Since $|g(p)^{i\ell\xi} - 1| \leq \ell\xi|\log g(p)|$, the same proof with $\ell\xi$ in place of $\xi$ gives, for every $\ell \geq 1$,
\begin{equation}
\frac{1}{N}\sum_{n=1}^{N} f(n)^{i\ell\xi} = \frac{\hat{c}_\ell(g)}{1 + ik\ell\xi}\, N^{ik\ell\xi} + o(1).
\label{eq:bridge_ell}
\end{equation}
Equivalently, Elliott's Theorem~6.2 (Wirsing, Hal\'asz)~\cite[Thm.~6.2]{elliott1979probabilistic}, applied to the unimodular function $h(n) = f(n)^{i\xi}$ with $\tau = k\xi$, gives~\eqref{eq:bridge_identity} in one step, because $h(p^m)p^{-imk\xi} = g(p^m)^{i\xi}$ and $\sum_p (1 - \cos(\xi\log g(p)))/p < \infty$.

\begin{corollary}[The divisor power sums]
\label{thm:main_full}
For fixed real $k \geq 1$, the first Fourier mode of the significands of $\sigma_k(1), \ldots, \sigma_k(N)$ has a modulus that converges as $N \to \infty$, although its argument drifts with~$N$. The limit $A_k = \lim_{N\to\infty} 2\,\bigl|N^{-1}\sum_{n \leq N}\sigma_k(n)^{i\xi}\bigr|$ is
\begin{equation}
A_k = \frac{2|\hat{c}_1(g_k)|}{\sqrt{1 + k^2\xi^2}}, \qquad
\hat{c}_1(g_k) = \prod_p \left(1 - \frac{1}{p}\right)\sum_{a=0}^{\infty} \frac{g_k(p^a)^{i\xi}}{p^a},
\label{eq:Ak_formula}
\end{equation}
where the convergent Euler product $\hat{c}_1(g_k) \neq 0$ is the mean value $\lim_{N\to\infty}(1/N)\sum_{n \leq N} g_k(n)^{i\xi}$.
\end{corollary}

\begin{proof}
For $\sigma_k$, $\log g_k(p) = \log(1+p^{-k}) \leq p^{-k}$, so $\sum_p |\log g_k(p)|/p \leq P(k+1) < \infty$, and $g_k(2^a) \in (1, 2)$ gives $0 < \xi\log g_k(2^a) < \xi\ln 2 < \pi$, so $g_k(2^a)^{i\xi} \neq -1$. Theorem~\ref{thm:bridge_general} applies.
\end{proof}

\noindent For a general correction factor~$g$ we write the same product as
\begin{equation}
\hat{c}_1(g) = \prod_p \left(1 - \frac{1}{p}\right)\sum_{a=0}^{\infty} \frac{g(p^a)^{i\xi}}{p^a}.
\label{eq:chat1_euler}
\end{equation}
The Jordan totients $J_k$ also satisfy the hypotheses of Theorem~\ref{thm:bridge_general}, with nonzero Euler products: $g(2^a) = 1 - 2^{-k} \in [1/2, 1)$, so $|\xi\log g(2^a)| \leq \xi\ln 2 < \pi$.

\begin{remark}[The bridge factorization as a characteristic function]
\label{rem:ERLT}
Theorem~\ref{thm:bridge_general} has a probabilistic reading. The function $F(n) = \log f(n) = k\log n + h(n)$, with $h = \log g$, is additive, and $\sum_p h(p)^2/p < \infty$. By the theorem of Elliott and Ryavec~\cite{elliott1971distribution} and of Levin and Timofeev~\cite{levin1971analytic}, in the general form for real additive functions of~\cite[Thm.~7.1]{elliott1979probabilistic}, which covers $\log\sigma_k$ (its values at prime powers are not determined by its values at primes), the frequencies of $F(n) - k\log x - \sum_{p \leq x} h(p)/p$ over $n \leq x$ converge to a law with characteristic function
\[
\frac{1}{1+ikt}\prod_p w_p(t)\,e^{-ith(p)/p}, \qquad w_p(t) = \Bigl(1 - \frac{1}{p}\Bigr)\Bigl(1 + \sum_{a \geq 1} p^{-a} e^{ith(p^a)}\Bigr).
\]
At $t = \xi$, $\prod_p w_p(\xi) = \hat{c}_1(g)$ is the Erd\H{o}s--Wintner characteristic function of $\log g$~\cite[Thm.~5.1]{elliott1979probabilistic}, and $1/(1+ik\xi)$ is the dilution factor, the characteristic function of $k\log U$ at $t = \xi$ for $U$ uniform on $(0, 1)$. Elliott's Theorem~6.2 (Wirsing, Hal\'asz)~\cite[Thm.~6.2]{elliott1979probabilistic} gives the same identity for $f^{i\xi}$ directly. Both theorems need only $\Du(f) < \infty$ for the modulus; the stronger hypothesis $\sum_p |\log g(p)|/p < \infty$ used here makes the centring sum converge, so, when $\hat{c}_1(g) \neq 0$, $\arg W_N$ takes the clean form $\arg\hat{c}_1(g) + k\xi\log N - \arctan(k\xi) + o(1)$. Convergence of the characteristic function at the single point $t = \xi$ gives $W_N = \hat{c}_1(g)N^{ik\xi}/(1+ik\xi) + o(1)$. So the bridge factorization is the modulus of a classical characteristic function at the digit frequency, and $\exp(-\xi^2\Du^2/2)$ is the Gaussian characteristic function with the same second-moment series. What the present paper adds is the digit reading, the explicit evaluation for $\sigma_k$ and $J_k$, the regime $c \neq 1$ of \S\ref{sec:boundaries}, where no translate of $\log f$ has a limit law, the consequences for digits and discrepancy of the limit law of the rotated significands, whose Fourier coefficients are this characteristic function at $t = \ell\xi$ (Theorem~\ref{thm:rotating}), and the limit $k \to 0$ (\S\ref{sec:regularization}).
\end{remark}

\begin{remark}[Phase dictionary]
\label{rem:phase_dictionary}
Let $W_N = N^{-1}\sum_{n \leq N}f(n)^{i\xi}$ be the first Fourier coefficient of the empirical distribution of $\log_{10}f(n)$ modulo~$1$, so that $2|W_N|$ is the empirical amplitude. By the bridge factorization, $W_N = \hat{c}_1(g)N^{ik\xi}/(1 + ik\xi) + o(1)$. Hence $|W_N| \to |\hat{c}_1(g)|/\sqrt{1 + k^2\xi^2}$, and when $\hat{c}_1(g) \neq 0$, modulo~$2\pi$,
\[
\arg W_N = k\xi\log N - \phi_g - \arctan(k\xi) + o(1), \qquad \phi_g = -\arg\hat{c}_1(g).
\]
The Euler-product phase $\phi_g$ is the quantity bounded in Corollary~\ref{cor:phase_opposition}. The dilution factor adds the shift $-\arctan(k\xi)$, and the factor $N^{ik\xi}$ adds the drift $k\xi\log N$. Supplement \S{S5} compares $\phi_g$ with $-\xi L_f$, and the density phase $\phi_N = -\arg W_N$ carries the extra terms $+\arctan(k\xi) - k\xi\log N$. Outside the families $\sigma_k$ and $J_k$ the sign of $\phi_g$ need not be that of $-L_f$: a value of $g$ at a prime power can outweigh the prime sum $L_f$.
\end{remark}

\subsection{Rate and Logarithmic Density}
\label{subsec:rate}

\begin{proposition}[Rate of Convergence]
\label{prop:finiteN}
For $k \geq 1$, $\ell \geq 1$ and every $\varepsilon > 0$,
\[
\frac{1}{N}\sum_{n \leq N} \sigma_k(n)^{i\ell\xi} = \frac{\hat{c}_\ell(g_k)}{1 + ik\ell\xi}\,N^{ik\ell\xi} + O_{k,\ell,\varepsilon}\bigl(N^{-1+\varepsilon}\bigr),
\]
where $\hat{c}_\ell(g_k)$ is the Euler product~\eqref{eq:chat1_euler} with $\xi$ replaced by $\ell\xi$. In particular the modulus of the $\ell$-th mode converges to $|\hat{c}_\ell(g_k)|/\sqrt{1 + k^2\ell^2\xi^2}$ at the rate $N^{-1+\varepsilon}$.
\end{proposition}

\begin{proof}
Put $h(n) = g_k(n)^{i\ell\xi}$ and write $h = 1 * b$, so that $b$ is multiplicative with $b(p^a) = h(p^a) - h(p^{a-1})$. Since $g_k(p^a) = \sum_{j=0}^{a} p^{-jk}$, we have $0 \leq \log g_k(p^a) - \log g_k(p^{a-1}) \leq p^{-ak}$, so $|b(p^a)| \leq \ell\xi\,p^{-ak}$. Hence $\sum_m |b(m)|\,m^{-\sigma}$ converges for $\sigma > 1 - k$, in particular for every $\sigma > 0$. Then
\[
\sum_{n \leq x} h(n) = \sum_{m \leq x} b(m)\Bigl\lfloor \frac{x}{m} \Bigr\rfloor = x\sum_{m \geq 1}\frac{b(m)}{m} + O\Bigl(x\sum_{m > x}\frac{|b(m)|}{m} + \sum_{m \leq x}|b(m)|\Bigr) = \hat{c}_\ell(g_k)\,x + O_\varepsilon(x^{\varepsilon}),
\]
because $\sum_m b(m)/m = \prod_p (1 - 1/p)\sum_{a \geq 0} h(p^a)p^{-a} = \hat{c}_\ell(g_k)$, and both error sums are $O(x^{\varepsilon})$ by the convergence at $\sigma = \varepsilon$. Feeding $T(x) = \hat{c}_\ell(g_k)\,x + O(x^{\varepsilon})$ into the Abel summation in the proof of Theorem~\ref{thm:bridge_general}, with $\xi$ replaced by $\ell\xi$, gives the stated error.
\end{proof}

\noindent The rate is fast in practice. For $\sigma(n)$ and every $N$ between $10^5$ and $4 \times 10^6$, the correction-factor mean $|(1/N)\sum_{n \leq N} g_1(n)^{i\xi}|$ agrees with its limit $|\hat{c}_1(g_1)| = 0.668880$ to within $1.5 \times 10^{-5}$, and $\sqrt{1 + \xi^2}\,|W_N|$ to within $4.3 \times 10^{-5}$ (\texttt{make\_tables.py}). This is why the bottom panel of Figure~\ref{fig:digit1_oscillation} settles so quickly.

\begin{corollary}[Logarithmic Density]
\label{cor:log_density}
For $k \geq 1$ and $\ell \geq 1$ there is a constant $K_{k,\ell}$ such that
\[
\sum_{n \leq N}\frac{\sigma_k(n)^{i\ell\xi}}{n} = K_{k,\ell} + \frac{\hat{c}_\ell(g_k)}{ik\ell\xi}\,N^{ik\ell\xi} + O_{k,\ell,\varepsilon}\bigl(N^{-1+\varepsilon}\bigr).
\]
Consequently $\sigma_k(n)$ satisfies Benford's Law in logarithmic density, while in natural density its significand distribution has no limit.
\end{corollary}

\noindent For $\sigma(n)$ and $\varphi(n)$, Pollack and Singha Roy~\cite[Thm.~2]{pollack2022dirichlet} proved Benford's Law in logarithmic density in every base, and they remark that Hal\'asz's theorem shows that these functions are not Benford in natural density. Corollary~\ref{cor:log_density} adds the expansion of each mode, with its remainder, for every $\sigma_k$ with real $k \geq 1$.

\begin{proof}
Let $\omega = k\ell\xi$. The proof of Proposition~\ref{prop:finiteN} gives $S(t) := \sum_{n \leq t}\sigma_k(n)^{i\ell\xi} = \hat{c}_\ell(g_k)\,t^{1+i\omega}/(1+i\omega) + R(t)$ with $R(t) = O(t^{\varepsilon})$. Partial summation gives $\sum_{n \leq N}\sigma_k(n)^{i\ell\xi}/n = S(N)/N + \int_1^N S(t)\,t^{-2}\,dt$. The main part of $S$ contributes $\hat{c}_\ell(g_k)N^{i\omega}[1/(1+i\omega) + 1/(i\omega(1+i\omega))] = \hat{c}_\ell(g_k)N^{i\omega}/(i\omega)$ plus a constant. The remainder $R$ contributes a constant plus $O(N^{-1+\varepsilon})$, since $\int_N^\infty |R(t)|\,t^{-2}\,dt = O(N^{-1+\varepsilon})$. After division by $\log N$ every mode of the logarithmic average is $O(1/\log N)$, and the Weyl criterion in logarithmic density gives Benford's Law. In natural density, Proposition~\ref{prop:finiteN} shows that the first mode has a nonzero limiting modulus and an argument that rotates with $\log N$; weak convergence of the significand distribution would force that mode to converge.
\end{proof}

\noindent Benli, Dartyge, Dombrowsky, Pollack and Thompson~\cite{benli2026digits} prove the same dichotomy for the sum of proper divisors $s(n) = \sigma(n) - n$: Benford's Law holds in logarithmic density but not in natural density. Jameson, Thorner and Ye~\cite{jameson2016benfords} found the same split for the Hecke eigenvalues $\lambda_f(p)$ of a newform at the primes. Carmichael's function behaves differently: Pollack~\cite[Thm.~1.3]{pollack2023two} proves that it obeys Benford's Law in natural density, and notes that $\varphi(n)$ and $\sigma(n)$ do so only in logarithmic density. Mass\'e and Schneider~\cite{masse2011survey} survey the weighted densities used for the first-digit problem. Corollary~\ref{cor:log_density} gives it for every $\sigma_k$, and the bridge factorization makes the natural-density failure explicit. The companion paper~\cite{hyman2026prime} characterizes, for every multiplicative function, when Benford's Law holds in logarithmic and in natural density. Corollary~\ref{cor:log_density} is its case $f = \sigma_k$, with the rate of Proposition~\ref{prop:finiteN} added. The partial sums of $\sigma(n)^{i\xi}/n$ circle a fixed center with radius $|\hat{c}_1(g_1)|/\xi = 0.245$. Figure~\ref{fig:two_regimes}(a) shows the digit-$1$ frequency swinging between about $18\%$ and $43\%$ in natural density, while its logarithmic average drifts toward $30.1\%$.

\subsection{The Limit Law and the Limiting Discrepancy}
\label{subsec:rotating}

On the circle $\mathbb{T} = \mathbb{R}/\mathbb{Z}$ an arc is an interval or the complement of one, and $|\nu(I^c) - |I^c|| = |\nu(I) - |I||$. So the discrepancy $D(\nu) = \sup_I|\nu(I) - |I||$ is the same whether the supremum runs over arcs or over subintervals of $[0, 1)$, and it is unchanged when $\nu$ is rotated. Part~(a) of the next theorem is the classical limit law of Remark~\ref{rem:ERLT}, reduced modulo~$1$; we derive it from~\eqref{eq:bridge_ell} for completeness. Parts~(b)--(e) are the new content. $D_N(f)$ is the same supremum for the points $\log_{10}f(n)$ modulo~$1$, $n \leq N$ (\S\ref{subsec:main_results}).

\begin{theorem}[Limit law]
\label{thm:rotating}
Let $f$ satisfy the hypotheses of Theorem~\ref{thm:bridge_general}. Let $\mu_g$ be the probability measure on $\mathbb{T}$ with Fourier coefficients $\hat{\mu}_g(\ell) = \hat{c}_\ell(g)$, the limit law of $\log_{10}g(n)$ modulo~$1$. Let $\nu_f$ be the law of $X + k\log_{10}U$ modulo~$1$, where $X \sim \mu_g$ and $U$, uniform on $(0, 1)$, are independent. Put $\delta = \ln 10/k$ and $r_N = k\log_{10}N$.
\begin{enumerate}[label=(\alph*), nosep]
\item The empirical distribution of $\log_{10}f(n) - r_N$ modulo~$1$, $n \leq N$, converges weakly to $\nu_f$, whose Fourier coefficients are~\eqref{eq:A_coeff}.
\item $\nu_f$ has a density bounded by $\delta e^\delta/(e^\delta - 1)$.
\item $D_N(f) \to D(\nu_f)$.
\item For each digit $d \in \{1, \ldots, 9\}$ let $I_d = [\log_{10}d, \log_{10}(d+1))$ and $F_d(r) = \nu_f(I_d - r)$. The frequency of leading digit $d$ among $f(1), \ldots, f(N)$ equals $F_d(r_N) + o(1)$. Its set of limit points is the interval $F_d(\mathbb{T})$, which has positive length.
\item For $f = \sigma_k$ with $k \geq 1$, $D(\nu_{\sigma_k}) = \ln 10/(8k) - (\ln 10)^3/(576k^3) + O(k^{-5})$.
\end{enumerate}
\end{theorem}

\begin{proof}
(a) For $\ell \geq 1$, by~\eqref{eq:bridge_ell}, the $\ell$-th Fourier coefficient of the empirical distribution satisfies
\[
N^{-ik\ell\xi}\,\frac{1}{N}\sum_{n \leq N}f(n)^{i\ell\xi} \longrightarrow \frac{\hat{c}_\ell(g)}{1 + ik\ell\xi}.
\] The same identity with $k$ replaced by $0$, that is, the mean-value theorem applied to $g^{i\ell\xi}$, shows that the empirical distributions of $\log_{10}g(n)$ modulo~$1$ have Fourier coefficients tending to $\hat{c}_\ell(g)$, so $\mu_g$ exists as their weak limit. Since $e(\ell k\log_{10}U) = U^{ik\ell\xi}$ and $\int_0^1u^{is}\,du = 1/(1 + is)$, the coefficients of $\nu_f$ are $\hat{c}_\ell(g)/(1 + ik\ell\xi)$. On $\mathbb{T}$, convergence of every Fourier coefficient implies weak convergence.

(b) Write $k\log_{10}U = -E/\delta$ with $E$ exponential of mean~$1$. Its reduction modulo~$1$ has density $\sum_{m \geq 1}\delta e^{-\delta(m - u)} = q_\delta(u) := \delta e^{\delta u}/(e^\delta - 1)$ on $[0, 1)$. So $\nu_f = \mu_g * q_\delta$ has a density bounded by $\max q_\delta = \delta e^\delta/(e^\delta - 1)$.

(c) Let $\nu_N$ be the empirical distribution of~(a). Because $\nu_f$ has a continuous distribution function, weak convergence is uniform over arcs, as in the proof of P\'olya's theorem: for $\eta > 0$ choose points $t_1, \ldots, t_m$ that cut $\mathbb{T}$ into arcs of $\nu_f$-measure at most $\eta$; for large $N$, $|\nu_N(I) - \nu_f(I)| \leq \eta$ for every arc $I$ with endpoints among the $t_i$, and every arc lies between two such arcs whose $\nu_f$-measures differ by at most $2\eta$. So $\sup_I|\nu_N(I) - \nu_f(I)| \to 0$. The points $\log_{10}f(n)$ modulo~$1$ are those of $\nu_N$ rotated by $r_N$, and the discrepancy does not depend on the rotation. Hence $D_N(f) = \sup_I|\nu_N(I) - |I|| \to D(\nu_f)$.

(d) The frequency of leading digit $d$ is the empirical measure of $I_d$ before the rotation, that is $\nu_N(I_d - r_N) = F_d(r_N) + o(1)$, uniformly by~(c). The function $F_d$ is continuous on $\mathbb{T}$ because $\nu_f$ has a density. The increments $r_{N+1} - r_N = k\log_{10}(1 + 1/N)$ tend to zero while $r_N \to \infty$, so every point of $\mathbb{T}$ is a limit point of $r_N$ modulo~$1$, and the limit points of $F_d(r_N)$ fill $F_d(\mathbb{T})$. Expanding $\mathbf{1}_{I_d}$ in Fourier series gives $F_d(r) = \sum_{\ell}a_\ell\,\hat{\nu}_f(\ell)e(\ell r)$ with $a_\ell = \int_{I_d}e(-\ell x)\,dx$ and $e(x) = e^{2\pi ix}$. Since $0 < |I_d| \leq \log_{10}2 < 1/2$, neither $a_1$ nor $a_2$ vanishes. At least one of $\hat{c}_1(g)$ and $\hat{c}_2(g)$ is nonzero, because the factor at $p = 2$ of $\hat{c}_\ell(g)$ vanishes only if $g(2^a)^{i\ell\xi} = -1$ for every $a \geq 1$, and this cannot hold for both $\ell = 1$ and $\ell = 2$. So $F_d$ is not constant.

(e) The distribution function of $q_\delta$ on $[0, 1)$ is $F(u) = (e^{\delta u} - 1)/(e^\delta - 1)$, which is convex, so $u - F(u) \geq 0$ and $D(q_\delta) = \max_u(u - F(u))$. The maximum is at the point $u_*$ where $F'(u_*) = 1$, that is $\delta e^{\delta u_*} = e^\delta - 1$, so $u_* = \delta^{-1}\log\bigl((e^\delta - 1)/\delta\bigr)$. Then $F(u_*) = 1/\delta - 1/(e^\delta - 1)$, and
\[
D(q_\delta) = \frac{1}{\delta}\log\frac{e^\delta - 1}{\delta} - \frac{1}{\delta} + \frac{1}{e^\delta - 1}.
\]
Since $\log\bigl((e^\delta - 1)/\delta\bigr) = \delta/2 + \delta^2/24 - \delta^4/2880 + O(\delta^6)$ and $1/(e^\delta - 1) = 1/\delta - 1/2 + \delta/12 - \delta^3/720 + O(\delta^5)$ for $0 < \delta \leq \ln 10$, this gives $D(q_\delta) = \delta/8 - \delta^3/576 + O(\delta^5)$. Next, $\nu_f(I) = \int q_\delta(I - x)\,d\mu_g(x)$, where $q_\delta(\cdot)$ also denotes the measure with density $q_\delta$, and $|q_\delta(I - x) - q_\delta(I)| \leq 2\|q_\delta\|_\infty\|x\|$, since $I$ and $I - x$ differ by two arcs of length at most $\|x\|$. Hence $|D(\nu_f) - D(q_\delta)| \leq 2\|q_\delta\|_\infty\int\|x\|\,d\mu_g(x)$. For $\sigma_k$, $\log g_k(p^a) = \log\bigl((1 - p^{-k(a+1)})/(1 - p^{-k})\bigr) \leq \eta_p := -\log(1 - p^{-k})$, so $0 \leq \log g_k(n) \leq \sum_{p \mid n}\eta_p$ and
\[
\int\|x\|\,d\mu_{g_k}(x) = \lim_{N\to\infty}\frac{1}{N}\sum_{n \leq N}\|\log_{10}g_k(n)\| \leq \frac{1}{\ln 10}\sum_p\frac{\eta_p}{p} \leq \frac{2P(k+1)}{\ln 10} = O(2^{-k}),
\]
the limit existing because $x \mapsto \|x\|$ is continuous on $\mathbb{T}$. With $\delta = \ln 10/k$ and $\|q_\delta\|_\infty \leq \ln 10\cdot 10/9$ for $k \geq 1$, this gives $D(\nu_{\sigma_k}) = D(q_\delta) + O(2^{-k}) = \ln 10/(8k) - (\ln 10)^3/(576k^3) + O(k^{-5})$, because $2^{-k} = O(k^{-5})$.
\end{proof}

\begin{proposition}[A rate in Theorem~\ref{thm:A}]
\label{prop:rateA}
Let $f$ satisfy the hypotheses of Theorem~\ref{thm:bridge_general}, and suppose that $|\log g(p)| \leq C_0p^{-\vartheta}$ for every prime~$p$, with constants $C_0, \vartheta > 0$. For $\sigma_k$ this holds with $C_0 = 1$ and $\vartheta = k$, for every real $k > 0$. Let $\nu_N$ be the empirical distribution of $\log_{10}f(n) - k\log_{10}N$ modulo~$1$, $n \leq N$. Then for every $B > 0$
\[
\sup_I|\nu_N(I) - \nu_f(I)| = O_{f,B}\bigl((\log N)^{-B}\bigr),
\]
the supremum taken over arcs $I$. Hence $D_N(f) = D(\nu_f) + O((\log N)^{-B})$, and the frequency of each leading digit $d$ is $F_d(k\log_{10}N) + O((\log N)^{-B})$.
\end{proposition}

\noindent The proof (Supplement \S{S11}) writes $g^{i\ell\xi} = 1 * b_\ell$, bounds the $\ell$-th Fourier mode uniformly in~$\ell$, and smooths the arcs with the Fej\'er kernel. For $\sigma_k$ with $k \geq 1$ the error in each fixed mode is $O_{k,\ell,\varepsilon}(N^{-1+\varepsilon})$ (Proposition~\ref{prop:finiteN}); for $0 < k < 1$ the supremum of the admissible exponents for a fixed mode is~$k$ (Supplement \S{S11}). The bound for the $\ell$-th mode grows like $\exp(C\ell^{\eta/\vartheta})$, so with $\eta$ fixed the method gives powers of $\log N$. Letting $\eta$ shrink with $N$ gives more: the supremum is $O\bigl(\exp(-(\sqrt{\vartheta}/8)\sqrt{\log N\log\log N})\bigr)$ (Supplement \S{S11}).

\begin{figure}[!tbp]
\centering
\includegraphics[width=0.72\textwidth]{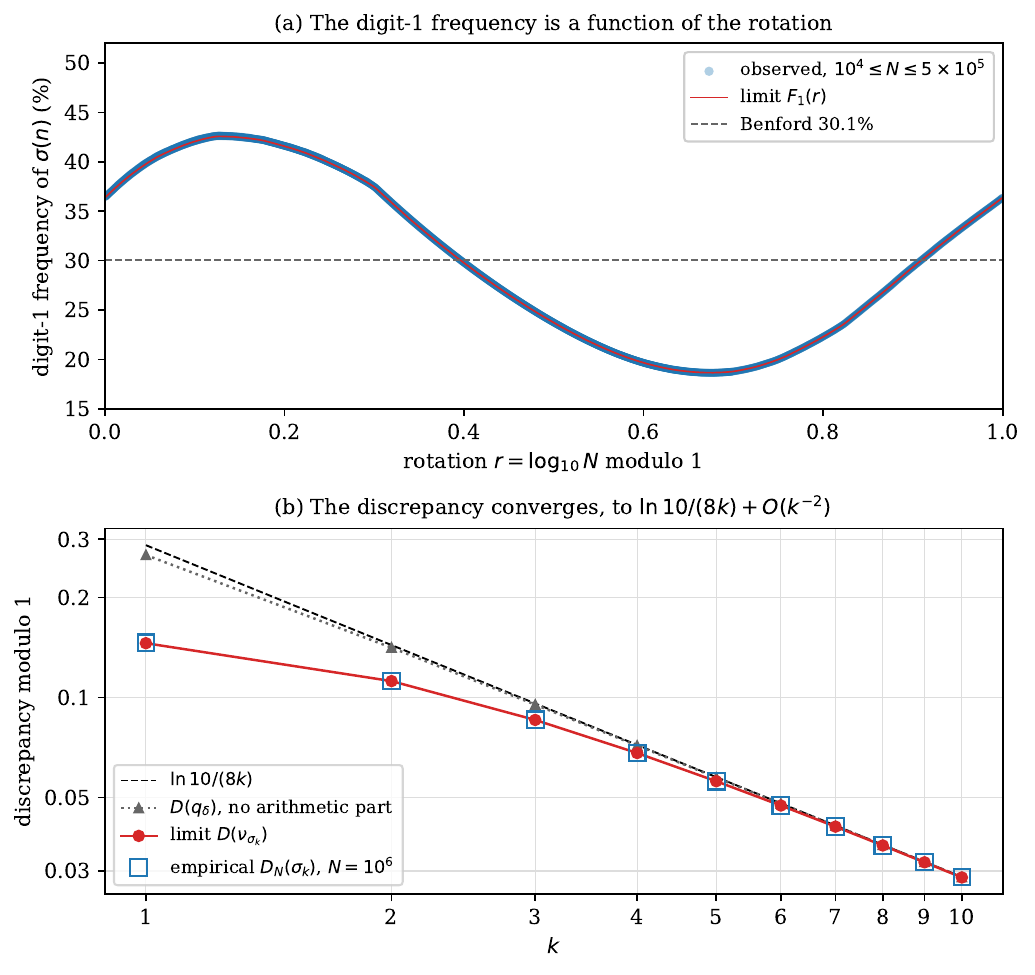}
\caption{Theorem~\ref{thm:rotating} for $\sigma_k$. \textbf{(a)} The observed frequency of leading digit~1 among $\sigma(1), \ldots, \sigma(N)$, for $3000$ values of $N$ between $10^4$ and $5 \times 10^5$, plotted against the rotation $\log_{10}N$ modulo~$1$ (blue), and the limit $F_1(r)$ computed from the Fourier coefficients~\eqref{eq:A_coeff} (red). To plotting accuracy the frequency is a function of the rotation alone; it oscillates between about $0.187$ and $0.426$ and has no limit. \textbf{(b)} The limiting discrepancy $D(\nu_{\sigma_k})$ (red), the empirical discrepancy at $N = 10^6$ (blue squares), the discrepancy of the wrapped exponential $q_\delta$, $\delta = \ln 10/k$, which omits the arithmetic part (grey), and the asymptote $\ln 10/(8k)$ (dashed), on logarithmic axes.}
\label{fig:limitlaw}
\end{figure}

\noindent Theorem~\ref{thm:rotating}(d) is the phenomenon of Figure~\ref{fig:digit1_oscillation}: the digit frequencies are continuous functions of the rotation $k\log_{10}N$ modulo~$1$, which never settles. For $\sigma(n)$ the limit points of the digit-1 frequency fill the interval from about $0.1866$ to $0.4258$ (\S\ref{subsec:limitD}). The discrepancy, a supremum over all arcs, does not see the rotation and converges. Figure~\ref{fig:limitlaw} shows both effects, and Table~\ref{tab:limitD} compares $D(\nu_{\sigma_k})$ with the empirical discrepancy for $k \leq 6$. The shape of the limit density for $\sigma_k$ is described mode by mode below.

\begin{remark}[The limit density of $\sigma_k$]
\label{thm:main}
For $\sigma_k$ with $k \geq 1$ the amplitude $A_k$ of Corollary~\ref{thm:main_full} measures the first Fourier mode only. For large $N$, the empirical significand distribution of the values $\sigma_k(n)$, $n \leq N$, which is atomic, is approximated, mode by mode, by the limit density of Theorem~\ref{thm:rotating}, rotated by $k\log_{10}N$,
\[
\psi_k(s) = \frac{1}{s \ln 10}\left(1 + A_k \cos(2\pi \log_{10} s + \phi_k) + E_k(s)\right), \quad s \in [1, 10),
\]
in the sense that each of its Fourier coefficients differs from the corresponding coefficient of $\psi_k$ by $O(N^{-1+\varepsilon})$ (Proposition~\ref{prop:finiteN}); here $A_k$ does not depend on $N$ but the phase $\phi_k = \phi_k(N)$ does. By Remark~\ref{rem:phase_dictionary}, $\phi_k(N) = \phi_{g_k} + \arctan(k\xi) - k\xi\log N$ modulo~$2\pi$. The correction-factor phase $\phi_{g_k} = -\arg\hat{c}_1(g_k)$ is approximated to first order by $-\xi L_k$ with $L_k \approx P(k+1) = \sum_p p^{-(k+1)}$ (Theorem~{S5.1}); the shift $\arctan(k\xi)$ comes from the dilution factor, and the drift linear in $\log N$ from the factor $N^{ik\xi}$ (proof of Theorem~\ref{thm:bridge_general}). Because the phase never settles, the significand distribution has no limit as $N \to \infty$. The quantities independent of $N$ are the moduli of its Fourier modes. The remainder $E_k(s)$ collects higher Fourier modes $\ell \geq 2$, whose phases also drift with~$N$. The bridge dilution bounds the $\ell$-th density coefficient in modulus by $|\hat{c}_\ell(g_k)|/\sqrt{1+k^2\ell^2\xi^2} = O(1/\ell)$ (using $|\hat{c}_\ell(g_k)| \leq 1$), so the higher modes are square-summable and $\psi_k \in L^2[1,10)$. The moduli $|\hat{c}_\ell(g_k)|$ are not known to decay in~$\ell$ (at $k = 1$ the computed values for $\ell \leq 5$ are not monotone; Lemma~\ref{lem:frequency_extension}), so the size of $E_k$ is measured in mean square, in the variable $u = \log_{10} s$. From $|\hat{c}_\ell(g_k)| \leq 1$, $\|E_k\|_{L^2}^2 \leq 2\sum_{\ell \geq 2}(1+k^2\ell^2\xi^2)^{-1} \leq 2(\pi^2/6 - 1)/(k\xi)^2$, so $\|E_k\|_{L^2} \leq 0.42/k$. Euler-product computation of the modes $\ell \leq 10$, with this tail bound beyond, gives $\|E_k\|_{L^2} \leq 0.18$ for $k = 1, 2$ (certified by interval arithmetic), and at $k = 1$ the second-mode amplitude is $0.043$. The combined bound $\min(0.18,\, 0.42/k)$ lies below the first mode's root-mean-square size $A_k/\sqrt{2}$ for every integer $k \geq 1$ (for $k \geq 5$ the bound $|\hat{c}_1(g_k)| \geq 1 - 3.28\cdot 2^{-(k+1)}$ of Proposition~\ref{prop:monotonicity} gives $A_k/\sqrt{2} > 0.49/k$), so the first mode dominates.
\end{remark}

\subsection{The Families $\sigma_k$ and $J_k$}
\label{subsec:sigmaJ}

As $k \to \infty$, the correction factor approaches unity: $g_k(p) = 1 + p^{-k} \to 1$ uniformly, so the pretentious distance $\Du(\sigma_k) \to 0$ and $|\hat{c}_1(g_k)| \to 1$. Meanwhile $\sqrt{1 + k^2\xi^2} \to k\xi$, giving $A_k \to 2/(k\xi) = \ln 10/(\pi k)$. The approach is fast. Evaluating the Euler product~\eqref{eq:chat1_euler} over the first $10^6$ primes gives $|\hat{c}_1(g_k)| = 0.669$, $0.930$, $0.984$, $0.996$, $0.999$ and $1.000$ for $k = 1, \ldots, 6$, to three decimals. The deficit $1 - |\hat{c}_1(g_k)|$ falls by about a factor of four per unit increase in~$k$, as the prime $p = 2$ comes to dominate the product. For $k \geq 3$, $A_k$ already lies within $2\%$ of the pure dilution value $2/\sqrt{1+k^2\xi^2}$.

As $k$ increases, the first-mode amplitude $A_k$ of $\sigma_k$ decreases strictly, and the limiting discrepancy tends to zero (Corollary~\ref{cor:benford_k}).

\begin{proposition}[Strict Monotonicity of $A_k$]
\label{prop:monotonicity}
The oscillation amplitude $A_k$ is strictly decreasing in the integer $k \geq 1$.
\end{proposition}

\begin{proof}
Write $A_k = N(k)/D(k)$ where $N(k) = 2|\hat{c}_1(g_k)|$ and $D(k) = \sqrt{1 + k^2\xi^2}$.

\emph{For $k \geq 5$:} we bound the local factors $L_p = (1-1/p)\sum_{a \geq 0} g_k(p^a)^{i\xi}p^{-a}$ of the Euler product one prime at a time, using $(1-1/p)\sum_{a \geq 0}p^{-a} = 1$ and $|g_k(p^a)^{i\xi} - 1| \leq \xi\log g_k(p^a) \leq \xi p^{-k}/(1-p^{-k})$:
\[
|L_p - 1| \leq \Bigl(1 - \frac{1}{p}\Bigr)\sum_{a \geq 1}\frac{\xi\,p^{-k}}{(1-p^{-k})\,p^{a}} = \frac{\xi\,p^{-(k+1)}}{1 - p^{-k}} \leq 3\,p^{-(k+1)},
\]
where the last step uses $\xi/(1 - 2^{-5}) < 2.82$, so that $|\hat{c}_1(g_k)| = \prod_p |L_p| \geq 1 - \sum_p |L_p - 1| \geq 1 - 3P(k+1)$. The quantity $2^sP(s) = 1 + \sum_{p \geq 3}(2/p)^s$ decreases in~$s$, and $2^6P(6) < 1.093$~\cite{froberg1968prime}, so $1 - |\hat{c}_1(g_k)| \leq 3.28 \cdot 2^{-(k+1)}$. For the dilution, $D(k)^2/D(k+1)^2 = 1 - (2k+1)\xi^2/(1 + (k+1)^2\xi^2) \leq 1 - 1.8/(k+1)$ when $k \geq 5$, so $D(k)/D(k+1) \leq 1 - 0.9/(k+1)$. Since $|\hat{c}_1(g_{k+1})| \leq 1$,
\[
\frac{A_{k+1}}{A_k} \leq \frac{D(k)/D(k+1)}{|\hat{c}_1(g_k)|} \leq \frac{1 - 0.9/(k+1)}{1 - 3.28 \cdot 2^{-(k+1)}} < 1,
\]
because $3.28\,(k+1)\,2^{-(k+1)} \leq 3.28 \cdot 6/64 < 0.9$ for $k \geq 5$.

\emph{For $1 \leq k \leq 4$:} The Euler products give $A_1 = 0.4603 > A_2 = 0.3353 > A_3 = 0.2387 > A_4 = 0.1818 > A_5 = 0.1461$ (Table~\ref{tab:validation}); these inequalities are certified by interval arithmetic over the primes $p \leq 2 \times 10^4$, with the remaining primes bounded through $|L_p - 1| \leq \xi p^{-(k+1)}/(1 - p^{-k})$ (\texttt{certify.py}).
\end{proof}

\begin{corollary}[Approach to Benford's Law as $k \to \infty$]
\label{cor:benford_k}
For integers $k \to \infty$:
\begin{enumerate}[label=(\roman*)]
\item $A_k = \frac{\ln 10}{\pi k}\left(1 + O\left(\frac{1}{k^2}\right)\right) \approx \frac{0.733}{k}$ (inverse-linear decay),
\item $L_k = 2^{-(k+1)}\left(1 + O\left((2/3)^k\right)\right)$ (exponential decay),
\item every Fourier mode of the significands of $\sigma_k$ has limiting modulus at most $1/(k\ell\xi)$, and $\lim_{N\to\infty} D_N(\sigma_k) = D(\nu_{\sigma_k})$, with the expansion of Theorem~\ref{thm:rotating}(e).
\end{enumerate}
\end{corollary}

\begin{proof}
(i) For $k \geq 5$ the proof of Proposition~\ref{prop:monotonicity} gives $1 - 3.28 \cdot 2^{-(k+1)} \leq |\hat{c}_1(g_k)| \leq 1$, and $\sqrt{1+k^2\xi^2} = k\xi(1 + O(k^{-2}))$. Hence
\[
A_k = \frac{2}{k\xi}\bigl(1 + O(2^{-k})\bigr)\bigl(1 + O(k^{-2})\bigr) = \frac{\ln 10}{\pi k}\left(1 + O\left(\frac{1}{k^2}\right)\right).
\]

(ii) Since $\log(1+x) = x + O(x^2)$, $L_k = P(k+1) + O(P(2k+1))$, and $P(2k+1) = O(4^{-k})$ is $O((2/3)^k)$ relative to $2^{-(k+1)}$. The prime zeta function satisfies $P(s) = 2^{-s} + 3^{-s} + 5^{-s} + \cdots$. For $s = k+1$:
\[
\frac{P(k+1)}{2^{-(k+1)}} = 1 + \left(\frac{2}{3}\right)^{k+1} + \left(\frac{2}{5}\right)^{k+1} + \cdots = 1 + O\left((2/3)^k\right).
\]

(iii) By Proposition~\ref{prop:finiteN}, the $\ell$-th mode has limiting modulus $|\hat{c}_\ell(g_k)|/\sqrt{1+k^2\ell^2\xi^2} \leq 1/(k\ell\xi)$. The discrepancy is Theorem~\ref{thm:rotating}(c) and~(e).
\end{proof}

\medskip
\noindent\textbf{Jordan's totients.} Jordan's totient $J_k(n) = n^k \prod_{p|n}(1 - p^{-k})$ provides a useful comparison because its correction factor $g_{J_k}(p) = 1 - p^{-k}$ has the opposite sign of logarithmic deviation from unity.

\begin{proposition}[Jordan Totient Parameters]
\label{prop:jordan}
For $k \geq 1$, Jordan's totient $J_k(n)$ has:
\begin{enumerate}[label=(\roman*), nosep]
\item Correction factor: $g_{J_k}(p) = 1 - p^{-k}$
\item Pretentious distance: $\Du(J_k)^2 = P(2k+1) + P(3k+1) + O(P(4k+1))$
\item Logarithmic bias: $L_{J_k} = -P(k+1) - \frac{P(2k+1)}{2} - \cdots < 0$
\end{enumerate}
\end{proposition}

\begin{proof}
At primes $p$: $J_k(p) = p^k - 1$, so $g_{J_k}(p) = (p^k - 1)/p^k = 1 - p^{-k}$. Then $H(p) = \log(1 - p^{-k}) = -p^{-k} - p^{-2k}/2 - \cdots$, giving the stated results.
\end{proof}

\begin{corollary}[Phase Opposition]
\label{cor:phase_opposition}
For each real $k \geq 1$, the functions $\sigma_k(n)$ and $J_k(n)$ have pretentious distances equal to leading order, $\Du(\sigma_k)^2 = P(2k+1) - P(3k+1) + O(P(4k+1))$ and $\Du(J_k)^2 = P(2k+1) + P(3k+1) + O(P(4k+1))$, and logarithmic biases of opposite sign, $L_{\sigma_k} = P(k+1) + O(P(2k+1))$ and $L_{J_k} = -P(k+1) + O(P(2k+1))$. Their correction-factor phases $\phi_g = -\arg\hat{c}_1(g)$ have opposite signs, $\phi_g(\sigma_k) < 0 < \phi_g(J_k)$, and by Supplement Theorem~{S5.1} they differ by $\xi(L_{\sigma_k} - L_{J_k}) \approx 2\xi P(k+1)$ at leading order.
\end{corollary}

\begin{proof}
The distances and biases follow from Proposition~\ref{prop:jordan} and $(\log(1 \pm p^{-k}))^2 = p^{-2k} \mp p^{-3k} + O(p^{-4k})$, summed with weights $1/p$. For the signs and the bound, let $r = 1/p$, $M_{p,k} = -\xi\log(1 - p^{-k})$, $F_p(v) = 1 - r + re^{iv}$ and $a_p(v) = \arg F_p(v)$. The derivative $a_p'(v) = r(r + (1 - r)\cos v)/|F_p(v)|^2$ is positive for $0 \leq v \leq M_{p,1}$: at $p = 2$ because $M_{2,1} = \xi\ln 2 < \pi$, and for $p \geq 3$ because $M_{p,1} \leq \xi\ln(3/2) < \pi/2$. So $a_p$ increases on $[0, M_{p,1}]$, with values in $[0, \pi/2)$. Write the local factor of $\hat{c}_1(g)$ as $L_p = (1-1/p)\bigl(1 + \sum_{a \geq 1} e^{i\theta_a}p^{-a}\bigr)$ with $\theta_a = \xi\log g(p^a)$. For $J_k$, $\theta_a = -M_{p,k}$ for every $a \geq 1$, so $L_p = F_p(-M_{p,k})$. For $\sigma_k$, $0 < \theta_a < M_{p,k}$, and $L_p = \sum_{a \geq 1}(p - 1)p^{-a}F_p(\theta_a)$ is a convex combination of points whose arguments lie in $(0, a_p(M_{p,k})]$. So in both families $\arg L_p$ has the sign of the $\theta_a$, and $|\arg L_p| \leq a_p(M_{p,k}) \leq a_p(M_{p,1})$, since $M_{p,k}$ decreases in~$k$. The sum $\sum_p a_p(M_{p,1})$ is $|\arg\hat{c}_1(g)|$ for $\varphi = J_1$. Interval arithmetic over the primes $p \leq 10^4$, with the remaining primes bounded through $a_p(M_{p,1}) \leq (\pi/2)\xi/(p(p-1))$, puts it in $[1.55905, 1.55949]$ (\texttt{cert\_s30.py}). So for every real $k \geq 1$ the local arguments have one sign, and their sum, the Euler-product value of $\arg\hat{c}_1(g)$, has modulus at most $1.56 < \pi$. It is therefore the principal argument, with the stated sign.
\end{proof}

\noindent The Euler product gives correction-factor phases $-1.185$ and $+1.559$\,rad at $k = 1$ ($\sigma$ and $\varphi$), $-0.475$ and $+0.534$ at $k = 2$, and $-0.210$ and $+0.222$ at $k = 3$. The differences $2.74$, $1.01$ and $0.43$\,rad compare with $2\xi P(k+1) = 2.47$, $0.95$ and $0.42$. So $\sigma(n)$ and $\varphi(n)$ oscillate in near antiphase: where $\sigma(n)$ shows excess probability for certain leading digits, $\varphi(n)$ shows a deficit. For larger $k$ the two families differ by a phase shift that shrinks like $2^{-k}$. Their amplitudes nearly coincide for $k \geq 2$ ($0.335$ and $0.329$ at $k = 2$) but not at $k = 1$ ($0.460$ against $0.334$), where the Euler products differ most.

\medskip
\noindent\textbf{Higher modes.} The bridge factorization holds at every frequency $\ell\xi$, by~\eqref{eq:bridge_ell}.

\begin{lemma}[Frequency Extension]
\label{lem:frequency_extension}
For any integer $\ell \geq 1$, Supplement Theorem~{S6.1} and the bridge factorization (Theorem~\ref{thm:bridge_general} and~\eqref{eq:bridge_ell}) hold with $\xi$ replaced by $\ell\xi$. Specifically, the $\ell$-th Fourier mode of the significand density of $\sigma_k$ has $N$-independent modulus $|\hat{c}_\ell(g_k)|/\sqrt{1+k^2\ell^2\xi^2}$.
\end{lemma}

\begin{proof}
The multiplicative function $h_\ell(n) = g_k(n)^{i\ell\xi}$ satisfies $|h_\ell(n)| = 1$. By the comparison bound $\mathbb{D}(h_\ell, 1; x)^2 = \sum_p (1-\cos(\ell\xi H(p)))/p \leq \ell^2\xi^2\Du(\sigma_k)^2/2 < \infty$ (since $1 - \cos y \leq y^2/2$), the mean-value theorem~\cite[Thm.~6.3]{elliott1979probabilistic} applies at frequency~$\ell\xi$ (its series condition holds because $\sum_p |\log g_k(p)|/p < \infty$) and gives the Euler product $\hat{c}_\ell(g_k)$ as the limit. The Abel summation in the proof of Theorem~\ref{thm:bridge_general} is purely analytic and frequency-independent: replacing $\xi$ by $\ell\xi$ throughout produces the $\ell$-th mode identity with no additional hypotheses required. The Gaussian form of Supplement Theorem~{S6.1} carries over only together with its correction~$\delta_f$, and $\delta_f$ need not be small at higher frequency. The Taylor bound of Supplement Proposition~{S6.3} becomes $\ell^4\xi^4 S_4/24$, which exceeds~$1$ for $k = 1$ once $\ell \geq 3$. For $k = 1$ the Euler product gives $|\hat{c}_3(g_1)| = 0.129$ against the Gaussian value $\exp(-9\xi^2\Du^2/2) = 0.018$, so $\delta_3 \approx 2.0$, and the moduli $|\hat{c}_\ell(g_1)|$ for $\ell = 1, \ldots, 5$ are $0.669$, $0.118$, $0.129$, $0.152$ and $0.172$, which are not monotone. Higher modes are evaluated from the Euler product throughout this paper, never from the Gaussian.
\end{proof}

\begin{figure}[t]
\centering
\includegraphics[width=0.85\textwidth]{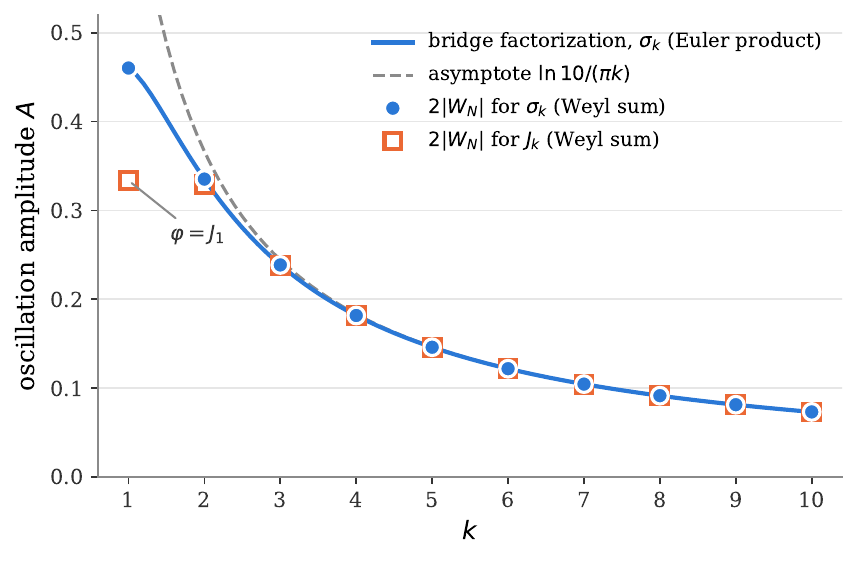}
\caption{Decay of the oscillation amplitude with~$k$. The solid curve is the bridge factorization $A_k = 2|\hat{c}_1(g_k)|/\sqrt{1+k^2\xi^2}$ for $\sigma_k$, evaluated from the Euler product~\eqref{eq:chat1_euler} at real $k \in [1, 10]$. Circles ($\sigma_k$) and squares ($J_k$) are the empirical amplitudes $2|W_N|$ from direct Weyl sums ($N = 500{,}000$ for $k \leq 6$ and $10^6$ for $k \geq 7$); each agrees with its bridge value to within $7 \times 10^{-5}$ in relative terms. The dashed line is the asymptote $\ln 10/(\pi k) \approx 0.733/k$. The two families separate visibly only at $k = 1$, where $\varphi = J_1$ has amplitude $0.334$ against $0.460$ for~$\sigma$.}
\label{fig:Ak_decay_new}
\end{figure}

The bridge factorization is verified numerically in Table~\ref{tab:validation}: the ratio of bridge formula to direct Weyl sum lies within $10^{-4}$ of~$1$ for $\sigma_k$ and $J_k$ with $k \leq 10$, at the sample sizes of Figure~\ref{fig:Ak_decay_new}. The decay of $A_k$ with increasing~$k$ is shown in Figure~\ref{fig:Ak_decay_new}.

\noindent For $\sigma_k$ the Euler product has a short approximate form. The series $\Du(\sigma_k)^2 = P(2k+1) - P(3k+1) + \cdots$ is a sum of prime zeta values, and $2\exp(-\xi^2\Du^2/2)$ approximates $2|\hat{c}_1(g_k)|$ to within $5\%$ for every integer $k \geq 1$. This is certified by interval arithmetic and is a property of this family, not a general law (Supplement \S{S6} and Proposition~{S6.3}).

\section{Leading Constants}
\label{sec:boundaries}

Every function in \S\ref{sec:family} grows like $p^k$ at primes with leading constant~$1$. This section removes that restriction. A leading constant $c \neq 1$ is not a harmless rescaling: $f(n)/(cn^k)$ is not multiplicative, and the mean value of $f(n)^{i\xi}$ acquires a slowly decaying factor that the Selberg--Delange method makes explicit. The same analysis settles the digit behavior of the divisor function $d(n) = \sigma_0(n)$, which has $c = 2$ and $k = 0$. This section proves Theorem~\ref{thm:B}. The analytic tools are classical: the criterion of CLPSR for the classification without a rate at the primes, and the Selberg--Delange method for the modes.

\subsection{Classification without a rate at the primes}
\label{subsec:nps}

\begin{theorem}[Leading constants]
\label{thm:nps}
Let $f$ be a positive multiplicative function with $f(p) = c\,p^k e^{r(p)}$, where $c > 0$ and $k \geq 0$ are constants and $r(p) \to 0$. Then $f$ satisfies Benford's Law if and only if $\log_{10}c$ is irrational or $\sum_p r(p)^2/p = \infty$.
\end{theorem}

\begin{proof}
We use the criterion of Chandee, Li, Pollack and Singha Roy~\cite[Thm.~2.2]{chandee2023benfords}: a multiplicative function $h$ with nonzero real values is a strong Benford sequence if and only if $\mathbb{D}(f_\ell, n^{i\tau}; \infty) = \infty$ for every real $\tau$ and every integer $\ell \neq 0$, where $f_\ell(n) = e^{2\pi i\ell\log_{10}|h(n)|}$. By~\cite[Lemma~2.5]{chandee2023benfords}, which is Diaconis's equivalence~\cite{diaconis1977distribution}, the strong Benford property is Benford's Law in the sense of \S\ref{sec:prelim}. Take $h = f$, so that $f_\ell(p) = f(p)^{i\ell\xi}$, and put $a = 2\pi\ell\log_{10}c$ and $\tau' = k\ell\xi - \tau$. Then
\[
\mathbb{D}(f_\ell, n^{i\tau}; \infty)^2 = \sum_p\frac{1 - \cos\bigl(a + \ell\xi r(p) + \tau'\log p\bigr)}{p}.
\]
Fix $\ell$ and choose $p_0$ with $|\ell\xi r(p)| \leq \pi/4$ for $p > p_0$.

If $\tau' \neq 0$, consider the primes $p > p_0$ for which $a + \tau'\log p$ lies in $[\pi/2, 3\pi/2]$ modulo $2\pi$. For them the argument of the cosine lies in $[\pi/4, 7\pi/4]$ modulo $2\pi$, so each term is at least $(1 - \cos(\pi/4))/p > 0.29/p$. These primes are those with $\log p$ in a periodic union of intervals of length $\pi/|\tau'|$, and their reciprocals have divergent sum by the prime number theorem, as in the proof of Supplement Corollary~{S4.2}. So the distance is infinite.

If $\tau' = 0$ and $\ell\log_{10}c \notin \mathbb{Z}$, then $\cos a < 1$, and since $r(p) \to 0$ the terms are at least $(1 - \cos a)/(2p)$ for all large~$p$. The distance is infinite.

If $\tau' = 0$ and $\ell\log_{10}c \in \mathbb{Z}$, then the terms are $(1 - \cos(\ell\xi r(p)))/p$, and $y^2/4 \leq 1 - \cos y \leq y^2/2$ for $|y| \leq 1$ puts them between $\ell^2\xi^2r(p)^2/(4p)$ and $\ell^2\xi^2r(p)^2/(2p)$ for all large~$p$. The distance is infinite if and only if $\sum_p r(p)^2/p = \infty$.

So $f$ is Benford if and only if $\sum_p r(p)^2/p = \infty$ or no integer $\ell \neq 0$ has $\ell\log_{10}c \in \mathbb{Z}$, and the latter holds exactly when $\log_{10}c$ is irrational.
\end{proof}

\noindent For $c = 1$ we have $r(p) = \log g(p)$ and $\sum_p r(p)^2/p = \Du(f)^2$, so Theorem~\ref{thm:nps} contains Supplement Corollary~{S4.2}: a function with $f(p) \sim p^k$ is Benford if and only if $\Du(f) = \infty$. For $c \neq 1$ the series $\Du(f)^2$, computed with $g(n) = f(n)/n^k$, diverges, and the series that decides is $\sum_p r(p)^2/p$, computed relative to $c\,p^k$. Under a power saving $|r(p)| \leq Cp^{-\vartheta}$ it converges, so $f$ is Benford exactly when $\log_{10}c$ is irrational. This is the qualitative part of Corollary~\ref{cor:log10c} below, and it contains the result of CLPSR~\cite[Cor.~1.4]{chandee2023benfords} that $\tau_m$ is Benford if and only if $m \neq 10^j$. The Selberg--Delange theorem below adds the rate.

\subsection{The Selberg--Delange modes}
\label{subsec:counterexample}

\begin{theorem}[Bridge Factorization with a Leading Constant]
\label{thm:selberg_delange}
Let $f$ be a positive multiplicative function, and suppose there are constants $c > 0$, $k \geq 0$, $C > 0$ and $\vartheta \in (0, 1/2]$ with
\[
\bigl|f(p)/(c\,p^k) - 1\bigr| \leq C p^{-\vartheta} \qquad \text{for every prime } p.
\]
Put $z = c^{i\xi} = e^{2\pi i \log_{10} c}$ and $h(n) = f(n)^{i\xi} n^{-ik\xi}$, a multiplicative function of modulus one. The product
\[
G_f = \prod_p \Bigl(1 - \frac{1}{p}\Bigr)^{z} \sum_{a \geq 0} \frac{h(p^a)}{p^a}
\]
converges absolutely, and as $N \to \infty$
\begin{equation}
\frac{1}{N}\sum_{n \leq N} f(n)^{i\xi} = \frac{G_f}{\Gamma(z)} \cdot \frac{N^{ik\xi}(\log N)^{z-1}}{1 + ik\xi} + O\bigl((\log N)^{\cos(2\pi\log_{10}c) - 2}\bigr),
\label{eq:sd_bridge}
\end{equation}
where $1/\Gamma$ denotes the entire reciprocal Gamma function. In particular the oscillation amplitude at size $N$ is
\begin{equation}
A_f(N) = 2\Bigl|\frac{G_f}{\Gamma(z)}\Bigr|\frac{(\log N)^{-\beta_1(c)}}{\sqrt{1 + k^2\xi^2}} + O\bigl((\log N)^{-\beta_1(c)-1}\bigr), \qquad \beta_1(c) = 1 - \cos(2\pi\log_{10} c).
\label{eq:sd_amplitude}
\end{equation}
\end{theorem}

\noindent The leading coefficient $G_f/\Gamma(z)$ vanishes if $G_f = 0$, or if $z = -1$, that is, $\log_{10}c \equiv 1/2 \pmod 1$, since $1/\Gamma(-1) = 0$. Then the first mode is $O((\log N)^{-\beta_1(c)-1})$. Otherwise it is of exact order $(\log N)^{-\beta_1(c)}$.

\begin{proof}
The Dirichlet series $F(s) = \sum_n h(n)n^{-s}$ factors as $F(s) = \zeta(s)^z G_f(s)$ with $G_f(s) = \prod_p (1-p^{-s})^z \sum_{a \geq 0} h(p^a)p^{-as}$. Because $|h(p^a)| = |z| = 1$, the local factor equals $1 + (h(p) - z)p^{-s} + O(p^{-2\sigma})$ with an absolute implied constant, where $\sigma = \mathrm{Re}\, s$. For all large $p$, $|h(p) - z| = |(f(p)/(cp^k))^{i\xi} - 1| \leq 2\xi C p^{-\vartheta}$. Hence $G_f(s)$ converges absolutely and is bounded on $\sigma \geq 1 - \vartheta/2$, and $G_f = G_f(1)$. The Selberg--Delange method (Tenenbaum~\cite[II.5]{tenenbaum2015introduction}; we use the form of Granville and Koukoulopoulos~\cite[Thm.~1]{granville2019beyond}, with $|h| \leq 1 = \tau_1$ and $A = 7/2$, whose hypothesis $\sum_{p \leq x} h(p)\log p = zx + O(x/(\log x)^A)$ follows from the prime number theorem and $|h(p) - z| \ll p^{-\vartheta}$; its terms $j = 1, 2, 3$ are $O(x(\log x)^{\mathrm{Re}\, z - 2})$) then gives
\[
S(x) := \sum_{n \leq x} h(n) = \frac{G_f}{\Gamma(z)}\, x(\log x)^{z-1} + O\bigl(x(\log x)^{\mathrm{Re}\, z - 2}\bigr).
\]
Since $f(n)^{i\xi} = n^{ik\xi}h(n)$, Abel summation as in the proof of Theorem~\ref{thm:bridge_general} gives
\[
\sum_{n \leq N} n^{ik\xi}h(n) = N^{ik\xi}S(N) - ik\xi\int_1^N S(t)\,t^{ik\xi - 1}\,dt.
\]
Integration by parts gives
\[
\int_2^N t^{ik\xi}(\log t)^{z-1}\,dt = \frac{N^{1+ik\xi}(\log N)^{z-1}}{1 + ik\xi} + O\bigl(N(\log N)^{\mathrm{Re}\, z - 2}\bigr),
\]
and the error term of $S$ contributes $O(N(\log N)^{\mathrm{Re}\, z - 2})$. The main terms combine with the factor $1 - ik\xi/(1 + ik\xi) = 1/(1 + ik\xi)$, which gives~\eqref{eq:sd_bridge}. Since $\mathrm{Re}\, z = \cos(2\pi\log_{10}c)$, taking moduli gives~\eqref{eq:sd_amplitude}.
\end{proof}

\noindent For constant prime values ($k = 0$), the companion paper~\cite{hyman2026prime} obtains the same exponent $1 - \cos(2\pi\log_{10} c)$ mode by mode and calls it a modular Benford index. Theorem~\ref{thm:selberg_delange} allows any growth $c\,p^k$ and combines the exponent with the dilution factor of the bridge factorization.

\noindent When $c = 1$ we have $z = 1$, $\Gamma(1) = 1$ and $(\log N)^{z-1} = 1$, so~\eqref{eq:sd_bridge} is the bridge factorization of Theorem~\ref{thm:bridge_general} with $G_f = \hat{c}_1(g)$. When $\log_{10}c$ is not an integer the first mode decays, and the restriction $c = 1$ in Theorem~\ref{thm:bridge_general} cannot be dropped. For $f(n) = n\,2^{\omega(n)}$ we have $f(p) = 2p$, so $c = 2$ and $k = 1$. Applied with the non-multiplicative quotient $f(n)/(2n)$, which equals $1$ at every prime, Theorem~\ref{thm:bridge_general} would predict a constant amplitude $2/\sqrt{1+\xi^2} \approx 0.688$. By Theorem~\ref{thm:selberg_delange} the amplitude instead decays like $(\log N)^{-\beta_1(2)}$, with $\beta_1(2) \approx 1.3152$; at $N = 4 \times 10^6$ the measured value is $0.072$ against the leading term $0.058$.

\begin{corollary}[Classification by $\log_{10} c$]
\label{cor:log10c}
Under the hypotheses of Theorem~\ref{thm:selberg_delange}, the $\ell$-th Fourier mode of the significands of $f(1), \ldots, f(N)$ has modulus
\[
\Bigl|\frac{G_{f,\ell}}{\Gamma(z_\ell)}\Bigr|\frac{(\log N)^{-\beta_\ell(c)}}{\sqrt{1 + k^2\ell^2\xi^2}} + O\bigl((\log N)^{-\beta_\ell(c) - 1}\bigr),
\]
where $z_\ell = c^{i\ell\xi}$, $\beta_\ell(c) = 1 - \cos(2\pi\ell\log_{10}c)$, and $G_{f,\ell}$ is $G_f$ with $\xi$ replaced by $\ell\xi$. Consequently:
\begin{enumerate}[label=(\roman*), nosep]
\item if $\log_{10} c$ is irrational, every mode tends to zero and $f$ satisfies Benford's Law in natural density;
\item if $\log_{10} c = r/q$ in lowest terms, each mode with $q \mid \ell$ has the limiting modulus $|G_{f,\ell}|(1 + k^2\ell^2\xi^2)^{-1/2}$, and $G_{f,q}$ and $G_{f,2q}$ are not both zero, so $f$ is not Benford.
\end{enumerate}
\end{corollary}

\begin{proof}
The hypothesis of Theorem~\ref{thm:selberg_delange} holds with $\ell\xi$ in place of $\xi$, with constant $\ell C$, which gives~\eqref{eq:sd_bridge} at frequency $\ell\xi$ and hence the modulus. In case~(i), $\ell\log_{10}c$ is never an integer, so $\beta_\ell(c) > 0$ for every $\ell \geq 1$; every mode tends to zero, and the Weyl criterion~\cite{weyl1916gleichverteilung} with Diaconis's equivalence~\cite{diaconis1977distribution} gives Benford's Law. In case~(ii), $\beta_\ell(c) = 0$ exactly when $q \mid \ell$, and then $z_\ell = 1$ and $\Gamma(z_\ell) = 1$. For such $\ell$, $G_{f,\ell} = \prod_p(1 - 1/p)\sum_{a \geq 0}h_\ell(p^a)p^{-a}$ with $h_\ell = h^\ell$ of modulus one, and the product converges absolutely. For $p \geq 3$ the local factor has modulus at least $(1 - 1/p)(1 - 1/(p-1)) > 0$, so $G_{f,\ell} = 0$ only if the factor at $p = 2$ vanishes, that is, only if $h_\ell(2^a) = -1$ for every $a \geq 1$. If this holds for $\ell = q$, then $h_{2q}(2^a) = h_q(2^a)^2 = 1$ for every $a$, and the factor at $2$ for $\ell = 2q$ is~$1$. So the mode $q$ or the mode $2q$ has a nonzero limiting modulus, and $f$ is not Benford.
\end{proof}

\noindent The case $c = 1$ ($q = 1$) is the oscillatory theory of \S\ref{sec:family}. For the generalized divisor functions $\tau_m$ ($c = m$, $k = 0$), $\log_{10} m$ is irrational unless $m = 10^j$, so part~(i) shows that $\tau_m$ is Benford for $m \neq 10^j$, with an explicit rate for each mode; Chandee, Li, Pollack and Singha Roy~\cite[Cor.~1.4]{chandee2023benfords} prove that $\tau_m$ is Benford if and only if $m \neq 10^j$.

\subsection{Classification}
\label{subsec:classification}

Under the power saving $|f(p)/(cp^k) - 1| \leq Cp^{-\vartheta}$, Theorem~\ref{thm:selberg_delange} and Corollary~\ref{cor:log10c} sort positive multiplicative functions of regular prime growth by their leading constant ($\Omega(n)$ counts the prime factors of~$n$ with multiplicity):

\begin{center}
\begin{tabular}{@{}p{3.2cm}p{3.2cm}p{3.6cm}p{4.2cm}@{}}
\toprule
\textbf{Class} & \textbf{Condition} & \textbf{Mode decay} & \textbf{Examples} \\
\midrule
Oscillatory & $c \in 10^{\mathbb{Z}}$ & none at modes with $G_{f,\ell} \neq 0$, whose limiting amplitude is $N$-independent (stationary if $k = 0$) & $\sigma_k$, $\varphi$, $J_k$ ($k \geq 1$) \\
Benford, slowly & $\log_{10} c$ irrational & $O((\log N)^{-\beta_\ell(c)})$, of exact order when $G_{f,\ell} \neq 0$ & $d(n)$, $2^{\omega(n)}$, $n\,2^{\omega(n)}$, $\tau_m$ ($m \neq 10^j$) \\
Partly oscillatory & $\log_{10} c = r/q$, $q \geq 2$ & $q \nmid \ell$: decay; of $q$ and $2q$, one does not & $10^{\Omega(n)/2}$ \\
\bottomrule
\end{tabular}
\end{center}

\noindent The function $2^{\omega(n)}$ has $f(p) = 2$, the same prime values as $d(n)$, so its modes decay with the same exponents $\beta_\ell$; only the constants $G_\ell$ differ. Its significands $m\log_{10}2$ modulo~$1$ are dense, and it is Benford. The completely multiplicative $10^{\Omega(n)/2}$ has significand $1$ or $\sqrt{10}$ according to the parity of $\Omega(n)$, so it is not Benford. The non-multiplicative $n!$ and $p(n)$ are Benford by other methods and lie outside the table. The pretentious distance of Definition~\ref{def:Du}, computed with $g(n) = f(n)/n^k$, is infinite throughout the second and third rows and for $c = 10^j \neq 1$, since $\log g(p) \to \ln c$. Under the power saving, the leading constant, not the distance, decides the class. Without it a rational $\log_{10}c$ does not exclude Benford's Law: by Theorem~\ref{thm:nps}, $f(p) = 10\exp((\log\log p)^{-1/2})$ for $p \geq 3$, with any positive value at $p = 2$, gives a Benford function.

Ramanujan's highly composite numbers~\cite{ramanujan1915highly,nicolas1997highly} are the record values of $d(n)$; the digit statistics of \S\ref{subsec:dn_anomaly} concern its typical values. The partition function $p(n)$, which is not multiplicative, satisfies Benford's Law; a direct proof was given by Anderson, Rolen, and Stoehr~\cite[Cor.~1.2]{anderson2011benfords}, building on the Hardy--Ramanujan asymptotic~\cite{hardy1918asymptotic}.

\section{The Discrepancy of $d(n)$ and $n^k d(n)$}
\label{sec:dn}

This section proves Theorem~\ref{thm:C}. We first make the modes of $d(n)$ explicit, then bound the discrepancy above and below, and finally identify the exact exponents. Table~\ref{tab:cdeps} lists where each ingredient is stated or proved. As in Theorem~\ref{thm:C}, $\theta = \log_{10}2$, the $q_j$ are its continued-fraction denominators, $w = \limsup_j\log q_{j+1}/\log q_j$, $\mathcal{L} = \log\log N$, and $D_N(d)$ is the discrepancy of $\log_{10}d(n)$ modulo~$1$, $n \leq N$. Lemmas with long proofs are in the Supplement, which is part of the article.

\begin{table}[htbp]
\centering\small
\caption{Where the ingredients of Theorem~\ref{thm:C} are stated and proved. Labels with the prefix S refer to the Supplement.}
\label{tab:cdeps}
\begin{tabular}{@{}p{6.0cm}p{8.4cm}@{}}
\toprule
\textbf{Ingredient} & \textbf{Where} \\
\midrule
Modes of $d(n)$; nonvanishing of $G_\ell/\Gamma(z_\ell)$ & Corollary~\ref{cor:dn_modes}; Supplement Lemma~{S7.3} (constants) \\
Modes of $d(n)$ and $n^kd(n)$, uniformly in $h$ & Supplement Lemma~{S7.4} \\
Erd\H{o}s--Tur\'an inequality; one-mode bound $|W_h| \leq 2hD_N$ & Supplement Lemmas~{S7.1} and~{S7.2} \\
Lower bound $D_N(d) \gg \mathcal{L}^{-1/2}$ & Proposition~\ref{prop:dn_discrepancy} \\
Order of $D_N(d)$ in terms of $q_j$ & Proposition~\ref{prop:dn_twosided} \\
Sums over $h$ of $e^{-\lambda\|h\theta\|^2}/h^2$ and $/h$ & Lemma~\ref{lem:dioph}; Lemma~\ref{lem:dioph3}; Supplement Lemma~{S7.5} \\
Discrepancy of $n^kd(n)$ & Proposition~\ref{prop:nkd} \\
Unconditional rate & Corollary~\ref{cor:dn_power}; Supplement \S{S7} \\
Exact exponents $1/(2w)$ and $1/w$ & \S\ref{subsec:exponents} \\
Constant prime values & Theorem~\ref{thm:constant_prime}; Supplement \S{S7.4} \\
Prime values near $c$ & Theorem~\ref{thm:near_c}; Supplement \S{S7.5}, Lemmas~{S7.6} and~{S7.7} \\
Numerical constants & \texttt{cert\_dn.py}, \texttt{cert\_s7.py}, \texttt{cert\_s29.py}; Supplement \S{S12} \\
\bottomrule
\end{tabular}
\end{table}

\subsection{The divisor function: Benford in the limit}
\label{subsec:dn_anomaly}

The divisor function has $d(p) = 2$, so $c = 2$, $k = 0$, and $f(p)/(cp^k) = 1$ exactly. Aursukaree and Chandee~\cite{aursukaree2016equidistribution} proved that $d(n)$ is Benford by the Selberg--Delange method, as reported in~\cite{chandee2023benfords}, and CLPSR recovered this from their criterion. Theorem~\ref{thm:selberg_delange} supplies the rate, and it shows why the convergence is invisible in practice.

\begin{corollary}[Digit Modes of $d(n)$]
\label{cor:dn_modes}
For each integer $\ell \geq 1$, with $z_\ell = 2^{i\ell\xi}$ and $\beta_\ell = 1 - \cos(2\pi\ell\log_{10}2) > 0$,
\[
\frac{1}{N}\sum_{n \leq N} d(n)^{i\ell\xi} = \frac{G_\ell}{\Gamma(z_\ell)}\,(\log N)^{z_\ell - 1} + O\bigl((\log N)^{-\beta_\ell - 1}\bigr), \qquad G_\ell = \prod_p \Bigl(1 - \frac{1}{p}\Bigr)^{z_\ell}\sum_{a \geq 0}\frac{(a+1)^{i\ell\xi}}{p^a}.
\]
In particular the first mode decays like $(\log N)^{-\beta_1}$, with $\beta_1 \approx 1.3152$, and its exponent $\beta_1$ equals the exponent $\beta$ of Corollary~\ref{thm:regularization}. Every mode has exact order $(\log N)^{-\beta_\ell}$: $G_\ell/\Gamma(z_\ell) \neq 0$.
\end{corollary}

\begin{proof}
Theorem~\ref{thm:selberg_delange} applies with $f = d$, $c = 2$ and $k = 0$, since $d(p)/2 = 1$ exactly, and Corollary~\ref{cor:log10c} gives the $\ell$-th mode. For $p \geq 3$ the local factor of $G_\ell$ is nonzero, because $|\sum_{a \geq 1}(a+1)^{i\ell\xi}p^{-a}| \leq 1/(p-1) < 1$. At $p = 2$ the sum $1 + \sum_{a \geq 1}(a+1)^{i\ell\xi}2^{-a}$ vanishes only if $(a+1)^{i\ell\xi} = -1$ for every $a \geq 1$, because $\sum_{a \geq 1}2^{-a} = 1$. This cannot hold for both $a = 1$ and $a = 3$, since $4^{i\ell\xi} = (2^{i\ell\xi})^2$. The factors are $1 + O(p^{-2})$, so the product converges absolutely to a nonzero value. Finally $1/\Gamma(z_\ell) = 0$ only at $z_\ell \in \{0, -1, -2, \ldots\}$, and since $|z_\ell| = 1$ only $z_\ell = -1$ is possible; it would need $\ell\log_{10}2 \equiv 1/2 \pmod 1$, which is impossible because $\log_{10}2$ is irrational.
\end{proof}

\begin{figure}[t]
\centering
\includegraphics[width=0.85\textwidth]{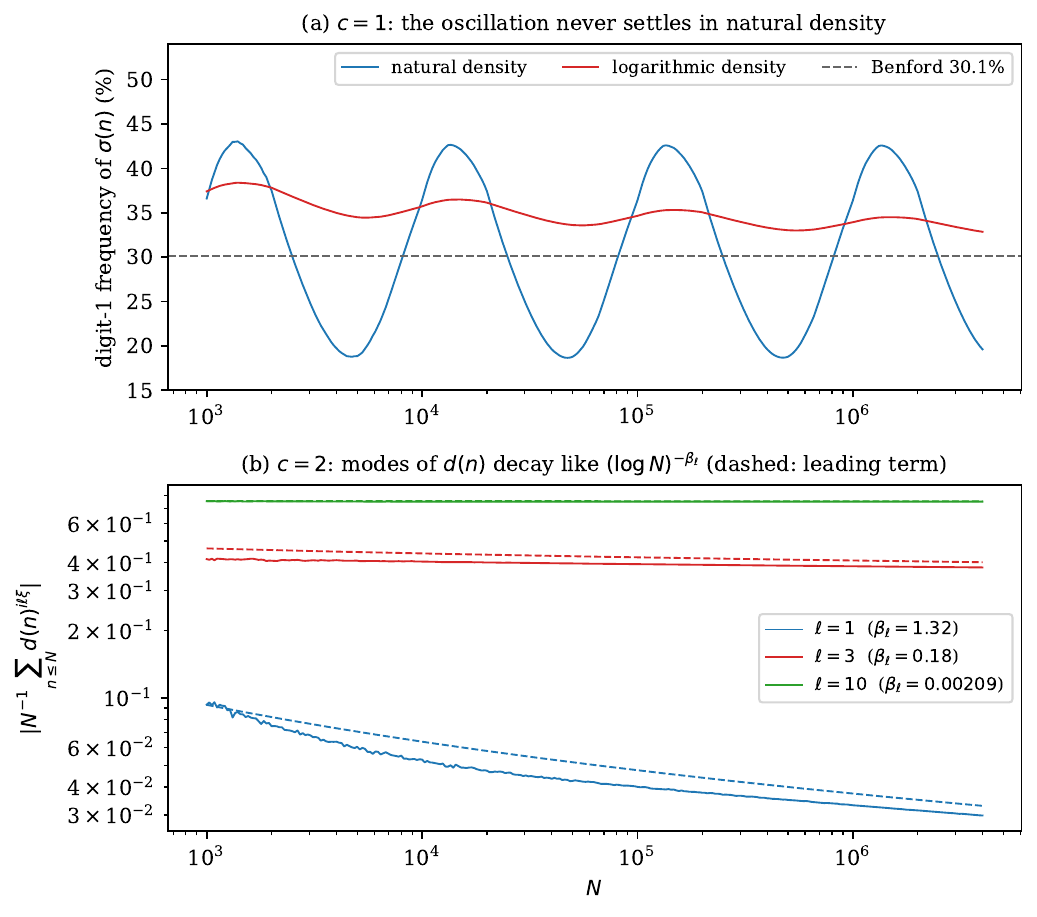}
\caption{The two regimes of Theorem~\ref{thm:selberg_delange}. \textbf{(a)} $c = 1$: the frequency of leading digit~$1$ among $\sigma(1), \ldots, \sigma(N)$ oscillates log-periodically in natural density and never settles, while the logarithmically weighted frequency drifts toward Benford's $30.1\%$ (dashed). \textbf{(b)} $c = 2$: the moduli of the modes $\ell = 1, 3, 10$ of $d(n)$ (solid) against the leading term of Corollary~\ref{cor:dn_modes} (dashed), on logarithmic axes. The $\ell = 10$ mode, with $\beta_{10} = 0.0021$, is visually constant. At $\ell = 1$ the gap between data and leading term is the $O((\log N)^{-\beta_1 - 1})$ correction of Corollary~\ref{cor:dn_modes}.}
\label{fig:two_regimes}
\end{figure}

\noindent The decay is slowest for the modes $\ell = q$ at which $q\log_{10}2$ is nearly an integer. These are the denominators of the continued-fraction convergents of $\log_{10}2 = [0; 3, 3, 9, 2, 2, \ldots]$, namely $q = 3, 10, 93, 196, 485, \ldots$ Table~\ref{tab:dn_modes} compares the leading term of Corollary~\ref{cor:dn_modes} with direct computation, and Figure~\ref{fig:two_regimes}(b) shows the decay for $\ell = 1, 3, 10$.

\begin{table}[htbp]
\centering
\caption{Digit modes of $d(n)$ at the convergent denominators $q$ of $\log_{10}2$. Here $\|x\|$ is the distance to the nearest integer, $\beta_q = 1 - \cos(2\pi q\log_{10}2)$, the constant $G_q/\Gamma(z_q)$ is evaluated over primes below $10^6$, the measured modulus is $|N^{-1}\sum_{n \leq N} d(n)^{iq\xi}|$, and the leading term is evaluated at $N = 4 \times 10^6$.}
\label{tab:dn_modes}
\small\setlength{\tabcolsep}{4pt}
\begin{tabular}{@{}rccccc@{}}
\toprule
$q$ & $\|q\log_{10}2\|$ & $\beta_q$ & $|G_q/\Gamma(z_q)|$ & measured, $N = 10^5,\,10^6,\,4{\cdot}10^6$ & leading term \\
\midrule
1 & 0.3010 & 1.315 & 1.180 & 0.0400,\; 0.0332,\; 0.0298 & 0.0329 \\
3 & 0.0969 & 0.180 & 0.656 & 0.3944,\; 0.3859,\; 0.3813 & 0.4024 \\
10 & 0.0103 & $2.1\times10^{-3}$ & 0.757 & 0.7496,\; 0.7498,\; 0.7499 & 0.7526 \\
93 & 0.0042 & $3.5\times10^{-4}$ & 0.569 & 0.5680,\; 0.5681,\; 0.5682 & 0.5687 \\
196 & 0.0019 & $7.0\times10^{-5}$ & 0.508 & 0.5080,\; 0.5081,\; 0.5082 & 0.5082 \\
485 & 0.00045 & $4.0\times10^{-6}$ & 0.553 & 0.5525,\; 0.5525,\; 0.5526 & 0.5526 \\
\bottomrule
\end{tabular}
\end{table}

Read at leading order, the $\ell = 3$ mode falls below $0.05$ only once $\log N$ exceeds about $10^6$, and the $\ell = 10$ mode only once $\log N$ exceeds about $10^{564}$. These thresholds are on $\log N$, not on~$N$. No feasible computation can show $d(n)$ close to Benford. At $N = 500{,}000$ the leading digits $1, 2, 4, 8$ occur with frequencies $23.9\%$, $16.9\%$, $24.7\%$ and $22.7\%$, while $5$, $7$ and $9$ each occur less than $0.5\%$ of the time. For squarefree $n$, $d(n) = 2^{\omega(n)}$, and the powers $2, 4, 8, 16, 32, 64$ begin with $2, 4, 8, 1, 3, 6$, never with $5$, $7$ or~$9$. The mechanism, a near-integer value of $\ell\log_{10}2$ (for $\ell = 10$, $2^{10} = 1024 \approx 10^3$), is the continued-fraction resonance that also governs the persistence of geometric sequences $b^n$~\cite{hyman2026eight}.

Every squarefree $n$ with $\omega(n) = j$ has $d(n) = 2^j$, so all of them sit at the one point $\{j\log_{10}2\}$ of the circle. An even spread cannot hide such a heavy point, and the next proposition turns this into a lower bound.

\begin{proposition}[Discrepancy of $d(n)$]
\label{prop:dn_discrepancy}
Let $D_N$ be the discrepancy of the sequence $\{\log_{10} d(n)\}_{n \leq N}$ modulo~$1$, and let $m_N = \sum_{p \leq N} 1/p$. For $N \geq 8$,
\[
D_N \;\geq\; \frac{0.3658}{6.634\sqrt{m_N} + 1}.
\]
In particular $D_N \gg (\log\log N)^{-1/2}$.
\end{proposition}

\begin{proof}
If $m$ of the numbers $n \leq N$ share one fractional part $t_0$, the interval $[t_0, t_0 + \eta)$ shows $D_N \geq m/N - \eta$ for every $\eta > 0$, so $D_N \geq m/N$. For squarefree $n$ we have $d(n) = 2^{\omega(n)}$, so all squarefree $n \leq N$ with $\omega(n) = j$ share the fractional part $\{j\log_{10}2\}$. At least $N(1 - \sum_p p^{-2}) > 0.5477N$ of the integers $n \leq N$ are squarefree. Next, $\sum_{n \leq N}\omega(n) = \sum_{p \leq N}\lfloor N/p\rfloor \geq Nm_N - \pi(N)$ and $\sum_{n \leq N}\omega(n)^2 \leq Nm_N^2 + Nm_N$, so
\[
\sum_{n \leq N}(\omega(n) - m_N)^2 \;\leq\; Nm_N + 2m_N\pi(N) \;\leq\; 2Nm_N \qquad (N \geq 8\text{, where }\pi(N) \leq N/2),
\]
an explicit form of Tur\'an's inequality. By Chebyshev's inequality at most $2Nm_N/T^2$ integers $n \leq N$ have $|\omega(n) - m_N| > T$. Take $T^2 = 11m_N$. Then at least $(0.5477 - 2/11)N > 0.3658N$ squarefree $n \leq N$ have $\omega(n)$ in an interval that contains at most $2T + 1 \leq 6.634\sqrt{m_N} + 1$ integers, and one value $j$ carries at least $0.3658N/(6.634\sqrt{m_N} + 1)$ of them. Mertens' theorem~\cite[Thm.~I.1.10]{tenenbaum2015introduction} gives $m_N = \log\log N + O(1)$.
\end{proof}

\noindent The bound comes from atoms of the empirical distribution, not from the slow modes: at $N = 10^4$, $10^5$ and $10^6$ the exact discrepancy is $0.264$, $0.244$ and $0.231$, and the largest atom alone is $0.264$, $0.240$ and $0.227$. The modes of Corollary~\ref{cor:dn_modes} are consistent with it, since each satisfies $|N^{-1}\sum_{n \leq N} d(n)^{iq\xi}| \leq 2q D_N$ (Supplement Lemma~{S7.2}).

\noindent The modes also give a matching upper bound. The only obstruction is the size of the partial quotients of $\theta = \log_{10}2 = [0; a_1, a_2, \ldots]$. Let $q_j$ denote the convergent denominators of~$\theta$ ($q_1 = 3$, $q_2 = 10$, $q_3 = 93$, \ldots) and put $K_j = \max(a_1, \ldots, a_j)$.

\begin{proposition}[Order of the discrepancy of $d(n)$]
\label{prop:dn_twosided}
Let $D_N$ be as in Proposition~\ref{prop:dn_discrepancy}. There is an absolute constant $N_0$ such that for $N \geq N_0$:
\begin{enumerate}[label=(\roman*), nosep]
\item if $j \geq 1$ and $q_j \leq (\log\log N)^{1/2} < q_{j+1}$, then $c_*/q_j \leq D_N \leq 110\,(K_j + 2)/q_j$, where $c_* = 2.4 \times 10^{-10}$, and $c_* = 0.033$ if also $(\log\log N)^{1/2} \leq q_{j+1}/(\pi\sqrt{2})$;
\item if every partial quotient of $\theta$ is at most $K$, then $D_N \leq 110\,(K + 2)(\log\log N)^{-1/2}$;
\item $\sup_{N \geq 16} D_N(\log\log N)^{1/2} < \infty$ if and only if $\theta$ has bounded partial quotients.
\end{enumerate}
\end{proposition}

\noindent The proof, given below, makes the asymptotic of Corollary~\ref{cor:dn_modes} uniform in~$\ell$. This is possible because $d(p)^{i\ell\xi} = z_\ell$ exactly at every prime, so the Selberg--Delange theorem in the form of Granville and Koukoulopoulos~\cite[Thm.~1]{granville2019beyond} applies with constants independent of~$\ell$. The Erd\H{o}s--Tur\'an inequality~\cite[Ch.~2, Thm.~2.5]{kuipers1974uniform} then reduces the upper bound to the Diophantine sum $\sum_{\ell \leq H}e^{-8\|\ell\theta\|^2\log\log N}/\ell$ with $H \asymp (\log\log N)^{1/2}$. The lower bound comes from the single slow mode $\ell = q_j$, through $|N^{-1}\sum_{n \leq N}d(n)^{i\ell\xi}| \leq 2\ell D_N$. Whether $\log_{10}2$ has bounded partial quotients is not known. Its first forty partial quotients include $a_{13} = 18$ and $a_{22} = 42$, and for $N \geq N_0$ part~(i) gives $D_N \leq 1210/q_j$ whenever $3 \leq (\log\log N)^{1/2} < q_{13} = 6\,107\,016$. The constant $N_0$ is not explicit, because the constant in the theorem of Granville and Koukoulopoulos is not, so this window may lie below~$N_0$. The lower bound with $c_* = 2.4 \times 10^{-10}$ needs $\log N \gtrsim 1.7 \times 10^{11}C_3\log\log N$, with $C_3$ the constant of Supplement Lemma~{S7.4}, so its $N_0$ is astronomically large.

\noindent The proof uses the notation and four lemmas of Supplement \S{S7}: $\mathcal{L} = \log\log N$, $e(x) = e^{2\pi ix}$, $W_h = N^{-1}\sum_{n \leq N}e(h\log_{10}d(n))$, $z_h = e(h\theta)$ and $\beta_h = 1 - \mathrm{Re}\,z_h$, so that $8\|h\theta\|^2 \leq \beta_h \leq 2\pi^2\|h\theta\|^2$. The lemmas are the Erd\H{o}s--Tur\'an inequality (Lemma~{S7.1}), the one-mode bound $|W_h| \leq 2hD_N$ (Lemma~{S7.2}), the bounds $|c_h| \leq C_c = 15.9$ and, when $\beta_h \leq 1/2$, $|G_h| \geq \Pi_2 = \prod_p(1 - 2/p^2) > 0.3226$ for the mode constants (Lemma~{S7.3}), and the asymptotic for $W_h$ with a remainder constant~$C_3$ uniform in~$h$ (Lemma~{S7.4}). 
With $k = 0$, Lemmas~{S7.3}(a) and~{S7.4} give, since $|(\log N)^{z_h - 1}| = e^{-\beta_h\mathcal{L}}$,
\begin{equation}
|W_h| \leq C_ce^{-\beta_h\mathcal{L}} + C_3\frac{\mathcal{L}}{\log N} \leq C_ce^{-8\|h\theta\|^2\mathcal{L}} + C_3\frac{\mathcal{L}}{\log N}.
\label{eq:dn_modebound}
\end{equation}

\begin{lemma}[Diophantine sum]
\label{lem:dioph}
Let $c > 0$, $\lambda > 0$ and an integer $H \geq 1$ satisfy $\|h\theta\| \geq c/h$ for $1 \leq h \leq H$, and put $M_* = c\sqrt{\lambda}$. Then
\[
\sum_{h=1}^H\frac{e^{-\lambda\|h\theta\|^2}}{h} \leq \frac{1}{M_*}\Bigl[11.2 + \mathbf{1}_{H > M_*}\sqrt{\pi}\bigl(1 + \log_2(H/M_*)\bigr)\Bigr].
\]
\end{lemma}

\begin{proof}
Split $[1, H]$ into the blocks $B_M = [M, 2M)$, $M = 2^i$. For distinct $h, h' \in B_M$ we have $1 \leq |h - h'| \leq \min(M - 1, H)$, so $\|(h - h')\theta\| \geq c/M =: \sigma_M$, and $\|h\theta\| > c/(2M) =: \rho_M$. Represent $h\theta$ modulo~$1$ by $t_h \in (-1/2, 1/2]$. Two values $t_h$, $t_{h'}$ of the same sign differ by less than $1/2$, so $|t_h - t_{h'}| = \|(h - h')\theta\| \geq \sigma_M$. Ordering the positive values as $t^{(0)} < t^{(1)} < \cdots$ gives $t^{(0)} \geq \rho_M$ and $t^{(j)} \geq j\sigma_M$, and likewise for the negative values. Hence
\[
\sum_{h \in B_M}e^{-\lambda\|h\theta\|^2} \leq 2e^{-\lambda\rho_M^2} + 2\sum_{j \geq 1}e^{-\lambda\sigma_M^2j^2}, \qquad \sqrt{\lambda}\rho_M = \frac{M_*}{2M}, \quad \sqrt{\lambda}\sigma_M = \frac{M_*}{M}.
\]
For $a > 0$, $\sum_{j \geq 1}e^{-a^2j^2} \leq \sqrt{\pi}/(2a)$, and for $a \geq 1$ also $\sum_{j \geq 1}e^{-a^2j^2} \leq e^{-a^2}(1 + \sqrt{\pi}/(2a)) \leq 1.887e^{-a^2}$. Divide by $M \leq h$ and sum over the blocks. The first terms contribute at most $8/M_*$ from the blocks with $M \geq M_*/2$ and, with $u = M_*/(2M) > 1$, at most $(4/M_*)\sum ue^{-u^2} \leq (4/M_*)\sum_{j \geq 0}2^je^{-4^j} < 1.62/M_*$ from the others. The second terms contribute at most $(3.774/M_*)\sum_{j \geq 0}2^je^{-4^j} < 1.53/M_*$ from the blocks with $M \leq M_*$, and at most $(2/M)\cdot\sqrt{\pi}M/(2M_*) = \sqrt{\pi}/M_*$ from each block with $M_* < M \leq H$, of which there are at most $1 + \log_2(H/M_*)$, and none if $H \leq M_*$. Since $8 + 1.62 + 1.53 < 11.2$, the lemma follows.
\end{proof}

\begin{proof}[Proof of Proposition~\ref{prop:dn_twosided}]
\emph{A general upper bound.} Suppose $\|h\theta\| \geq c/h$ for $1 \leq h \leq H$, where $c \leq \|\theta\| < 1/2$. Lemma~{S7.1}, \eqref{eq:dn_modebound} and Lemma~\ref{lem:dioph} with $\lambda = 8\mathcal{L}$ and $M_* = c\sqrt{8\mathcal{L}}$ give
\begin{equation}
D_N \leq \frac{6}{H+1} + \frac{4C_c}{\pi M_*}\Bigl[11.2 + \mathbf{1}_{H > M_*}\sqrt{\pi}\bigl(1 + \log_2(H/M_*)\bigr)\Bigr] + \frac{4C_3}{\pi}(1 + \log H)\frac{\mathcal{L}}{\log N}.
\label{eq:dn_general}
\end{equation}
Let $\mathcal{R}_N = (4C_3/\pi)(1 + \log(1 + 3\sqrt{\mathcal{L}}))\mathcal{L}/\log N$, which is $o(\mathcal{L}^{-1/2})$. If $M_* \geq 1$ and $H = \lceil M_*\rceil < 2M_*$, then $H \leq 3\sqrt{\mathcal{L}}$, the bracket is at most $11.2 + 2\sqrt{\pi}$, and $(4/\pi)C_c < 20.3$ gives
\begin{equation}
D_N \leq \frac{6 + 20.3(11.2 + 2\sqrt{\pi})}{M_*} + \mathcal{R}_N < \frac{108}{c\sqrt{\mathcal{L}}} + \mathcal{R}_N.
\label{eq:dn_U}
\end{equation}
If $M_* < 1$, the right side of~\eqref{eq:dn_U} exceeds~$1$ and the bound holds trivially.

\emph{Continued fractions.} If $q_i \leq h < q_{i+1}$, the best-approximation property gives $\|h\theta\| \geq \|q_i\theta\| > 1/(q_i + q_{i+1})$, and $q_{i+1} \leq (a_{i+1} + 1)q_i$, so $\|h\theta\| > 1/((a_{i+1} + 2)h)$. Hence $\|h\theta\| \geq 1/((K_j + 2)h)$ for $1 \leq h < q_j$, and $\|h\theta\| \geq 1/((K + 2)h)$ for all $h$ if every partial quotient is at most~$K$.

\emph{Part~(ii).} Take $c = 1/(K+2)$, valid for all $h$. By~\eqref{eq:dn_U}, $D_N \leq 108(K+2)/\sqrt{\mathcal{L}} + \mathcal{R}_N \leq 110(K+2)/\sqrt{\mathcal{L}}$ for $N \geq N_0$.

\emph{Part~(i), upper bound.} Take $c = 1/(K_j + 2)$, valid for $h \leq q_j - 1$. Then $M_* = c\sqrt{8\mathcal{L}} \geq \sqrt{8}\,cq_j$. If $\lceil M_*\rceil \leq q_j - 1$, \eqref{eq:dn_U} applies with $H = \lceil M_*\rceil$ and gives $D_N \leq 108(K_j + 2)/q_j + \mathcal{R}_N$, because $\sqrt{\mathcal{L}} \geq q_j$. Otherwise take $H = q_j - 1 \geq 2$. Then $H < M_*$, the indicator in~\eqref{eq:dn_general} vanishes, $M_* > q_j - 1 \geq 2q_j/3$, and $D_N \leq (6 + 20.3 \cdot 11.2 \cdot 1.5)/q_j + \mathcal{R}_N < 350/q_j + \mathcal{R}_N$, which is at most $70(K_j + 2)/q_j + \mathcal{R}_N$ because $K_j \geq a_1 = 3$. Since $1/q_j \geq \mathcal{L}^{-1/2}$, the term $\mathcal{R}_N$ is absorbed for $N \geq N_0$, and $D_N \leq 110(K_j + 2)/q_j$.

\emph{One slow mode.} Let $q \geq 1$ satisfy $\beta_q \leq 1/2$. Lemmas~{S7.2}, {S7.3}(b) and~{S7.4} give
\begin{equation}
D_N \geq \frac{|W_q|}{2q} \geq \frac{1}{q}\Bigl(\frac{\Pi_2}{2\sqrt{\pi}}e^{-\beta_q\mathcal{L}} - \frac{C_3\mathcal{L}}{2\log N}\Bigr), \qquad \frac{\Pi_2}{2\sqrt{\pi}} > 0.0910.
\label{eq:dn_slow}
\end{equation}
For $q = q_j$ with $j \geq 1$ we have $\|q_j\theta\| < 1/q_{j+1} \leq 1/10$, so $\beta_{q_j} < 2\pi^2/q_{j+1}^2 < 1/2$.

\emph{Part~(i), lower bound.} Here $\mathcal{L} < q_{j+1}^2$, so $\beta_{q_j}\mathcal{L} < 2\pi^2$, and~\eqref{eq:dn_slow} gives $D_N > (2.43 \times 10^{-10} - C_3\mathcal{L}/(2\log N))/q_j \geq 2.4 \times 10^{-10}/q_j$ for $N \geq N_0$. If $\sqrt{\mathcal{L}} \leq q_{j+1}/(\pi\sqrt{2})$, then $\beta_{q_j}\mathcal{L} < 1$, and the same argument gives $D_N \geq 0.033/q_j$.

\emph{Part~(iii).} If the partial quotients are bounded, part~(ii) gives $\sup_N\sqrt{\mathcal{L}}D_N < \infty$. If they are unbounded, take $j$ with $a_{j+1}$ large and $N \geq N_0$ with $0.9\,q_{j+1}^2/(2\pi^2) \leq \mathcal{L} \leq q_{j+1}^2/(2\pi^2)$. Then $\beta_{q_j}\mathcal{L} < 1$, so $D_N \geq 0.033/q_j$, and $\sqrt{\mathcal{L}}D_N \geq 0.033\sqrt{0.9}\,q_{j+1}/(\pi\sqrt{2}\,q_j) > 0.007\,a_{j+1}$, which is unbounded.
\end{proof}

\noindent Without any hypothesis on the partial quotients, a lower bound for linear forms in logarithms still gives a rate. Matveev's theorem~\cite[Cor.~2.3]{matveev2000explicit}, applied to $q\ln 2 - p\ln 10$, gives $\|q\theta\| \geq 0.3\,q^{-\mu}$ for every $q \geq 1$, with $\mu = 2.4 \times 10^9$.

\begin{corollary}[Unconditional rate]
\label{cor:dn_power}
\begin{enumerate}[label=(\roman*), nosep]
\item $D_N \leq 470\,(\log\log N)^{-\gamma_0}$ for $N \geq N_0$, where $\gamma_0 = 1/(2\mu)$ exceeds $2 \times 10^{-10}$.
\item With $\gamma_1 = 1/(2 \cdot 14.5640221) = 0.03433\ldots$, we have $D_N \ll (\log\log N)^{-\gamma_1}$.
\end{enumerate}
\end{corollary}

\noindent Part~(ii) uses the bound of Luchin, Salikhov and Zolotukhina~\cite[Thm.~1]{luchin2019estimates} for linear forms in $1, \ln 2, \ln 3, \ln 5$, which gives $\|q\theta\| \gg q^{-14.5640221}$ for every $q \geq 1$; its implied constant is not explicit here. It improves the exponent $15.3577 + \eta$ of Wu~\cite[Thm.~II-2.6]{wu2000mesure} (see also~\cite{wu2003linear}). The exponent of part~(i) is far too small to matter numerically, and that of part~(ii) is still small. The point is that $D_N \to 0$ at least as fast as a fixed power of $\log\log N$, whatever the partial quotients do. If $\log_{10}2$ has irrationality exponent $\mu_0$, the same argument gives every $\gamma_0 < 1/(2(\mu_0 - 1))$. Almost every real number has $\mu_0 = 2$, which would bring $\gamma_0$ arbitrarily close to $1/2$, the exponent in the lower bound of Proposition~\ref{prop:dn_discrepancy}. The proof is in the Supplement (\S{S7}); part~(ii) is also a case of Theorem~\ref{thm:C}, proved in \S\ref{subsec:exponents}.

The same method applies to $n^k d(n)$, which has $c = 2$ and growth exponent~$k$. Partial summation against $n^{ik\ell\xi}$ divides the $\ell$-th mode by $1 + ik\ell\xi$, as in the bridge factorization, and the high modes no longer limit the discrepancy.

\begin{proposition}[Discrepancy of $n^k d(n)$]
\label{prop:nkd}
Let $k \geq 1$ be an integer, and let $D_N^{(k)}$ be the discrepancy of $\{\log_{10}(n^k d(n))\}_{n \leq N}$ modulo~$1$. There is $N_0(k)$ such that $D_N^{(k)} \geq 4.5 \times 10^{-4}/(k\log\log N)$ for $N \geq N_0(k)$, and $\liminf_{N \to \infty}k\log\log N \cdot D_N^{(k)} \geq 8.5 \times 10^{-4}$. If every partial quotient of $\theta$ is at most~$M$, there is $N_0'(k)$ such that $D_N^{(k)} \leq 61\,(M + 2)^2/(k\log\log N)$ for $N \geq N_0'(k)$. The lower bound sharpens to $D_N^{(k)} > 0.0178/(kq^2)$ for $N \geq N_0(k)$, where $q$ is the largest convergent denominator of $\theta$ with $q \leq 2\pi(\log\log N)^{1/2}$, and $\sup_{N \geq 16}k\log\log N \cdot D_N^{(k)} < \infty$ if and only if $\theta$ has bounded partial quotients.
\end{proposition}

\noindent Under bounded partial quotients, then, the discrepancy of $n^k d(n)$ is of order $1/(k\log\log N)$, the square of the order for $d(n)$. The lower bound is unconditional, and, as for $d(n)$, the order holds for all large $N$ only under bounded partial quotients. As in Proposition~\ref{prop:dn_twosided}, neither $N_0(k)$ nor $N_0'(k)$ is explicit (Supplement, \S{S7}).

\subsection{Exact exponents}
\label{subsec:exponents}

Let $w = \limsup_{j \to \infty}\log q_{j+1}/\log q_j$. The convergents satisfy $1/(2q_jq_{j+1}) < |\theta - p_j/q_j| < 1/(q_jq_{j+1})$, and every fraction $p/q$ with $|\theta - p/q| < 1/(2q^2)$ is a convergent, so $w + 1$ is the irrationality exponent of~$\theta$. Clearly $w \geq 1$. By the bound of Luchin, Salikhov and Zolotukhina~\cite[Thm.~1]{luchin2019estimates}, used in the proof of Corollary~\ref{cor:dn_power}(ii), $\|q\theta\| \geq c\,q^{-14.5640221}$ for every $q \geq 1$, with some $c > 0$; with $\|q_j\theta\| < 1/q_{j+1}$ this gives $q_{j+1} < q_j^{14.5640221}/c$, so $w \leq 14.5640221$.

\begin{lemma}[Diophantine sum, third form]
\label{lem:dioph3}
Let $\nu \geq 1$ and $c \in (0, 1]$ satisfy $\|h\theta\| \geq c\,h^{-\nu}$ for every integer $h \geq 1$. Let $\lambda > 0$ and suppose $Q = \lfloor(c\sqrt{\lambda})^{1/\nu}\rfloor \geq 1$. Then
\[
\sum_{h \geq 1}\frac{e^{-\lambda\|h\theta\|^2}}{h^2} \leq \frac{21}{Q^2}.
\]
\end{lemma}

\begin{proof}
For $1 \leq r \leq Q - 1$ we have $\|r\theta\| \geq c\,r^{-\nu} > cQ^{-\nu} \geq 1/\sqrt{\lambda}$, because $Q^\nu \leq c\sqrt{\lambda}$. Let $S$ be a set of integers whose pairwise differences lie in $[1, Q - 1]$, and let $m = \min_{h \in S}\|h\theta\|$. As in the proof of Lemma~\ref{lem:dioph}, represent $h\theta$ modulo~$1$ by $t_h \in (-1/2, 1/2]$. Two values of the same sign differ by $\|(h - h')\theta\| \geq 1/\sqrt{\lambda}$, so the $j$-th smallest of them in modulus is at least $m + j/\sqrt{\lambda}$. Since $(m + j/\sqrt{\lambda})^2 \geq m^2 + j^2/\lambda$ and $\sum_{j \geq 0}e^{-j^2} < 1.3864$,
\begin{equation}
\sum_{h \in S}e^{-\lambda\|h\theta\|^2} \leq 2e^{-\lambda m^2}\sum_{j \geq 0}e^{-j^2} < 2.773\,e^{-\lambda m^2}.
\label{eq:dioph3_block}
\end{equation}

\emph{The range $h > Q$.} For $m' \geq 1$ the block $\{m'Q + 1, \ldots, (m'+1)Q\}$ has pairwise differences at most $Q - 1$, so by~\eqref{eq:dioph3_block} it contributes at most $2.773/(m'Q)^2$. Summing over $m' \geq 1$ gives at most $2.773\,\pi^2/(6Q^2) < 4.57/Q^2$.

\emph{The range $h \leq Q$.} Split it into the pieces $[M, 2M) \cap [1, Q]$ with $M = 2^i \leq Q$. Their pairwise differences are less than $M \leq Q$, and on such a piece $\|h\theta\| \geq c(2M)^{-\nu}$, so $\sqrt{\lambda}\,m \geq c\sqrt{\lambda}(2M)^{-\nu} \geq (Q/(2M))^\nu$. By~\eqref{eq:dioph3_block} and $1/h^2 \leq 1/M^2$, the piece contributes at most $2.773\,e^{-(Q/(2M))^{2\nu}}/M^2$. For the one $M$ with $Q/2 < M \leq Q$ this is less than $2.773 \cdot 4/Q^2 < 11.1/Q^2$. For $M \leq Q/2$ put $y = Q/(2M) \geq 1$; then $e^{-y^{2\nu}} \leq e^{-y^2}$ and $1/M^2 = 4y^2/Q^2$, and the values of $y^2$ form a geometric sequence of ratio~$4$ starting in $[1, 4)$. Since $x e^{-x}$ decreases for $x \geq 1$, $\sum y^2e^{-y^2} \leq \sum_{i \geq 0}4^ie^{-4^i} < 0.442$, and these pieces contribute less than $2.773 \cdot 4 \cdot 0.442/Q^2 < 5.0/Q^2$.

The total is less than $(4.57 + 11.1 + 5.0)/Q^2 < 21/Q^2$. The numerical constants in this proof are certified by interval arithmetic in \texttt{cert\_s29.py}.
\end{proof}

\begin{proof}[Proof of Theorem~\ref{thm:C}]
\emph{Upper bounds.} Let $\nu > w$. Then $q_{i+1} \leq q_i^\nu$ for all $i \geq i_0$. If $q_i \leq h < q_{i+1}$ with $i \geq i_0$, the best-approximation property gives $\|h\theta\| \geq \|q_i\theta\| > 1/(q_i + q_{i+1}) \geq 1/(2q_i^\nu) \geq h^{-\nu}/2$. The finitely many $h < q_{i_0}$ have $\|h\theta\| > 0$. So $\|h\theta\| \geq c\,h^{-\nu}$ for all $h \geq 1$, with some $c \in (0, 0.3]$. For $d(n)$, the argument of the proof of Corollary~\ref{cor:dn_power} (Supplement \S{S7}), run with this exponent, gives $D_N(d) \ll \mathcal{L}^{-1/(2\nu)}$. For $n^kd(n)$, the proof of Proposition~\ref{prop:nkd} gives, for every $H \geq 1$,
\[
D_N^{(k)} \leq \frac{6}{H+1} + \frac{4C_c}{\pi k\xi}\sum_{h \geq 1}\frac{e^{-\beta_h\mathcal{L}}}{h^2} + \frac{4C_3}{\pi}(2 + k\xi)H\frac{\mathcal{L}}{\log N},
\]
with the constants of Supplement Lemmas~{S7.3} and~{S7.4}. Since $\beta_h \geq 8\|h\theta\|^2$, Lemma~\ref{lem:dioph3} with $\lambda = 8\mathcal{L}$ bounds the sum by $21/Q^2$, where $Q = \lfloor(c\sqrt{8\mathcal{L}})^{1/\nu}\rfloor \geq \frac{1}{2}(c\sqrt{8\mathcal{L}})^{1/\nu}$ once $\mathcal{L}$ is large. So the middle term is $O_k(\mathcal{L}^{-1/\nu})$, and with $H = \lceil(\log N)^{1/2}\rceil$ the other two are $O_k(\mathcal{L}(\log N)^{-1/2})$. Hence $D_N^{(k)} \ll_k \mathcal{L}^{-1/\nu}$. Letting $\nu \downarrow w$ shows that the suprema in~(i) and~(ii) are at least $1/(2w)$ and $1/w$.

\emph{Lower bounds.} Let $\gamma > 1/(2w)$. If $w = 1$, then $\gamma > 1/2$, and Proposition~\ref{prop:dn_discrepancy} shows that $D_N(d) = O(\mathcal{L}^{-\gamma})$ fails. If $w > 1$, choose $v$ with $\max(1, 1/(2\gamma)) < v < w$. Infinitely many $j$ have $q_{j+1} > q_j^v$. For such $j$ put $L_j = q_{j+1}^2/(2\pi^2)$ and $N_j = \lfloor\exp(\exp L_j)\rfloor$, so that $\log\log N_j = L_j + o(1)$ and $\log\log N_j \leq L_j$. Then $(\log\log N_j)^{1/2} \leq q_{j+1}/(\pi\sqrt{2})$, and $(\log\log N_j)^{1/2} \geq q_j$ for large $j$ because $q_{j+1}/q_j > q_j^{v-1} \to \infty$. Proposition~\ref{prop:dn_twosided}(i) gives $D_{N_j}(d) \geq 0.033/q_j$ for large~$j$, so
\[
(\log\log N_j)^\gamma D_{N_j}(d) \gg \frac{q_{j+1}^{2\gamma}}{q_j} > q_j^{2\gamma v - 1} \to \infty.
\]
So the supremum in~(i) is $1/(2w)$. For $n^kd(n)$ let $\gamma > 1/w$. If $w = 1$, then $\gamma > 1$ and the unconditional bound $D_N^{(k)} \geq 4.5 \times 10^{-4}/(k\mathcal{L})$ of Proposition~\ref{prop:nkd} shows that $D_N^{(k)} = O_k(\mathcal{L}^{-\gamma})$ fails. If $w > 1$, choose $v$ with $\max(1, 1/\gamma) < v < w$, take $j$ with $q_{j+1} > q_j^v$, and put $L_j = q_{j+1}^2/(16\pi^2)$ and $N_j$ as before. Then $2\pi(\log\log N_j)^{1/2} \leq q_{j+1}/2 < q_{j+1}$ and, for large $j$, $2\pi(\log\log N_j)^{1/2} \geq q_j$, so the convergent denominator in the last lower bound of Proposition~\ref{prop:nkd} is $q_j$, and $D_{N_j}^{(k)} > 0.0178/(kq_j^2)$. Hence
\[
(\log\log N_j)^\gamma D_{N_j}^{(k)} \gg_k \frac{q_{j+1}^{2\gamma}}{q_j^2} > q_j^{2\gamma v - 2} \to \infty,
\]
and the supremum in~(ii) is $1/w$.

\emph{Part~(iii)} collects Propositions~\ref{prop:dn_discrepancy}, \ref{prop:dn_twosided}(iii) and~\ref{prop:nkd}. The final statement follows from the upper-bound argument with $\nu = 14.5640221$, for which $\|h\theta\| \geq c\,h^{-\nu}$ holds for all $h \geq 1$ by~\cite[Thm.~1]{luchin2019estimates}, so that no loss $\eta$ occurs.
\end{proof}

\noindent So the rate at which $d(n)$ becomes Benford is fixed by how well $\log_{10}2$ is approximated by rationals. If, like almost every real number, $\theta$ has irrationality exponent~$2$, then $w = 1$ and $D_N(d) = O(\mathcal{L}^{-1/2 + \epsilon})$ for every $\epsilon > 0$; the endpoint $\epsilon = 0$ needs bounded partial quotients, which is a stronger property. Part~(ii) of Corollary~\ref{cor:dn_power} is the case $\nu = 14.5640221$ of the upper bound.

\begin{remark}[A possible improvement]
\label{rem:chudnovsky}
Chudnovsky~\cite{chudnovsky2026irrationality} states (Theorem~11.1) an upper bound of three for the irrationality exponent of ratios of logarithms of multiplicatively independent positive rationals. For $\ln 2/\ln 10$ this would give $w + 1 \leq 3$, hence $w \leq 2$, and by Theorem~\ref{thm:C} every $\gamma < 1/4$ for $d(n)$ and every $\gamma < 1/2$ for $n^kd(n)$. The author reports a Lean-checked endpoint. A second preprint~\cite{chudnovsky2026linear} reports an ineffective lower bound with exponent $n + \varepsilon$ for linear forms in the logarithms of $n$ multiplicatively independent positive rationals, also with a Lean verification; with $n = 2$ and the form $q\ln 2 - p\ln 10$ it gives $w \leq 2 + \varepsilon$ for every $\varepsilon > 0$, and the same conclusion. We have not checked the proofs of these recent preprints, and nothing in this paper depends on them.
\end{remark}

\begin{remark}[Explicit and inexplicit constants]
\label{rem:effectivity}
The numerical coefficients in the proofs of this section are explicit and certified by interval arithmetic (Supplement \S{S12}). The thresholds $N_0$, $N_0'(k)$ and $N_0(k)$ come from the mean-value theorem of Granville and Koukoulopoulos~\cite{granville2019beyond}, and we have not made them numerical. The constant $c$ in $\|h\theta\| \geq c\,h^{-14.5640221}$ depends on the threshold $H_0$ of~\cite{luchin2019estimates}, and the article gives no value for $H_0$ and does not say whether it is computable. The threshold $H_0(\eta)$ in the bound of Wu~\cite{wu2000mesure}, which the new exponent replaces, is effectively computable.
\end{remark}

\begin{theorem}[Constant prime values]
\label{thm:constant_prime}
Let $F$ be a positive multiplicative function with $F(p) = c$ for every prime~$p$, where $\theta_c = \log_{10}c$ is irrational. Let $q_j$ be the continued-fraction denominators of the fractional part of $\theta_c$, put $w_c = \limsup_{j \to \infty}\log q_{j+1}/\log q_j \in [1, \infty]$, with $1/w_c = 0$ when $w_c = \infty$, and let $k \geq 1$ be an integer.
\begin{enumerate}[label=(\roman*), nosep]
\item The supremum of the $\gamma \geq 0$ with $D_N(F) = O(\mathcal{L}^{-\gamma})$ is $1/(2w_c)$, and the supremum of the $\gamma \geq 0$ with $D_N(n^kF) = O_k(\mathcal{L}^{-\gamma})$ is $1/w_c$.
\item For $\nu \geq 1$ the following are equivalent: $\inf_{h \geq 1}h^\nu\|h\theta_c\| > 0$; $D_N(F) = O(\mathcal{L}^{-1/(2\nu)})$; $D_N(n^kF) = O_k(\mathcal{L}^{-1/\nu})$.
\item Unconditionally $D_N(F) \gg \mathcal{L}^{-1/2}$ and $D_N(n^kF) \gg 1/(k\mathcal{L})$.
\item If $c = 2^a3^b5^e7^m$ with integers $a$, $b$, $e$, $m$, then $w_c \leq \nu_c$, and $D_N(F) = O(\mathcal{L}^{-1/(2\nu_c)})$ and $D_N(n^kF) = O_k(\mathcal{L}^{-1/\nu_c})$, where $\nu_c = 14.5640221$ if $m = 0$ and $\nu_c = 135.898431$ if $m \neq 0$.
\end{enumerate}
\end{theorem}

\noindent For $c = 2$ and $F = d$ the theorem contains Theorem~\ref{thm:C}: part~(ii) with $\nu = 1$ is the last statement of Theorem~\ref{thm:C}(iii), and for $\nu > 1$ it refines Theorem~\ref{thm:C}(i) and~(ii). The generalized divisor functions $\tau_m$, and $m^{\omega(n)}$ and $m^{\Omega(n)}$, have $F(p) = m$. The theorem applies to them for every integer $m \geq 2$ that is not a power of~$10$, and part~(iv) gives an unconditional exponent whenever $m$ has no prime factor above~$7$. For every rational $c$ the theorem of Matveev used for Corollary~\ref{cor:dn_power} gives $w_c < \infty$, so the exponents in~(i) are positive. The proof is in Supplement \S{S7.4}. It uses the base~$10$ only through $\xi = 2\pi/\ln 10$ and $\theta_c = \log_{10}c$, and the constants that depend on the base do not enter the statements. So in base $b \geq 2$, with $\xi_b = 2\pi/\ln b$, $\theta_c = \log_b c$ and $\log_b c$ irrational throughout, parts~(i) to~(iii) hold, and part~(iv) holds whenever $b$ and $c$ are products of integer powers of $2$, $3$, $5$ and~$7$, with $\nu_c = 135.898431$ if $7$ occurs in $b$ or~$c$.

\begin{theorem}[Prime values near $c$]
\label{thm:near_c}
Let $F$ be a positive multiplicative function with $F(p) = c\,(1 + O(p^{-\vartheta}))$ for some $\vartheta > 0$, where $\theta_c = \log_{10}c$ is irrational, and let $w_c$ and $k$ be as in Theorem~\ref{thm:constant_prime}.
\begin{enumerate}[label=(\roman*), nosep]
\item The supremum of the $\gamma \geq 0$ with $D_N(F) = O(\mathcal{L}^{-\gamma})$ is $1/(2w_c)$, and the supremum of the $\gamma \geq 0$ with $D_N(n^kF) = O_k(\mathcal{L}^{-\gamma})$ is $1/w_c$.
\item If $\inf_{h \geq 1}h^\nu\|h\theta_c\| > 0$ for some $\nu \geq 1$, then $D_N(F) = O(\mathcal{L}^{-1/(2\nu)})$ and $D_N(n^kF) = O_k(\mathcal{L}^{-1/\nu})$. This holds with $\nu = \nu_c$ when $c$ is as in Theorem~\ref{thm:constant_prime}(iv).
\item Unconditionally $D_N(F) \gg \mathcal{L}^{-1/2}(\log\mathcal{L})^{-2}$ and $D_N(n^kF) \gg_k \mathcal{L}^{-1}(\log\mathcal{L})^{-2}$.
\item If in addition $\sum_{F(p) \neq c}1/p < \infty$, the factors $(\log\mathcal{L})^{-2}$ in~(iii) can be dropped, and the equivalences of Theorem~\ref{thm:constant_prime}(ii) hold for~$F$.
\end{enumerate}
\end{theorem}

\noindent Compared with Theorem~\ref{thm:constant_prime}, only the converse in~(ii) and the factor $(\log\mathcal{L})^{-2}$ in~(iii) are lost, and part~(iv) recovers both when the primes with $F(p) \neq c$ have a convergent reciprocal sum. The constant $G_h$ is no longer bounded below uniformly on the resonant modes: we only know that one of $G_h$, $G_{2h}$ has modulus $\gg(\log h)^{-2}$. The proof (Supplement \S{S7.5}) compares $F(n)^{ih\xi}$ with $c^{ih\xi\Omega(n)}$ by Dirichlet convolution. The cost grows like $\exp(Ch^{\eta/\vartheta})$ for a fixed $\eta \in (0, \vartheta)$, which is harmless for $h$ up to a power of~$\mathcal{L}$, and the Diophantine sums of \S\ref{sec:dn} need no more modes than that.

\section{The Limit $k \to 0$}
\label{sec:regularization}

At $k = 0$ both $L_0 = (\ln 2)P(1)$ and $\Du(d)^2 = (\ln 2)^2 P(1)$ diverge, so the bridge factorization does not apply; the divisor function has leading constant $c = 2$ and is treated in \S\S\ref{sec:boundaries}--\ref{sec:dn}. This section describes the approach $k \to 0^+$ along $\sigma_\varepsilon$ with real $\varepsilon > 0$. For each $\varepsilon > 0$, $g_\varepsilon(p) = 1 + p^{-\varepsilon}$ and $\sum_p\log(1 + p^{-\varepsilon})/p \leq P(1 + \varepsilon) < \infty$, so Theorems~\ref{thm:bridge_general} and~\ref{thm:rotating} apply, and the amplitude is $A_\varepsilon = 2|\hat{c}_1(g_\varepsilon)|/\sqrt{1 + \varepsilon^2\xi^2}$.

\begin{theorem}[The limit $k \to 0$, mode by mode]
\label{thm:limit0}
Let $\ell \geq 1$, $\tau = \ell\xi$ and $z = 2^{i\tau}$, and put
\[
B(u) = (1 + e^{-u})^{i\tau} - 1, \qquad \mathcal{J}_\ell = \int_0^1\frac{B(u) - z + 1}{u}\,du + \int_1^\infty\frac{B(u)}{u}\,du.
\]
Let $G_\ell = \prod_p(1 - 1/p)^{z}\sum_{a \geq 0}(a+1)^{i\tau}p^{-a}$ be the Euler product of the $\ell$-th mode of $d(n)$ (Corollary~\ref{cor:dn_modes}). Then, as $\varepsilon \to 0^+$,
\begin{equation}
\hat{c}_\ell(g_\varepsilon) = G_\ell\,e^{(z - 1)\gamma + \mathcal{J}_\ell}\,\varepsilon^{1 - z}\bigl(1 + O_\ell(\varepsilon)\bigr).
\label{eq:limit0}
\end{equation}
The implied constant depends on $\ell$ only.
\end{theorem}

\begin{proof}
For $\varepsilon \in [0, 1]$ and prime $p$ let $L_\varepsilon(p) = (1 - 1/p)\sum_{a \geq 0}g_\varepsilon(p^a)^{i\tau}p^{-a}$, where $g_\varepsilon(p^a) = \sum_{j \leq a}p^{-j\varepsilon}$, so that $g_0(p^a) = a + 1$. Then $\hat{c}_\ell(g_\varepsilon) = \prod_pL_\varepsilon(p)$ for $\varepsilon > 0$, and the local factor of $G_\ell$ is $(1 - 1/p)^{z-1}L_0(p)$.

\emph{Step 1 (local factors).} Since $(1 - 1/p)\sum_{a \geq 1}p^{-a} = 1/p$,
\[
L_\varepsilon(p) = 1 + \Bigl(1 - \frac{1}{p}\Bigr)\sum_{a \geq 1}\frac{g_\varepsilon(p^a)^{i\tau} - 1}{p^a} = 1 + u_\varepsilon(p) + v_\varepsilon(p), \qquad u_\varepsilon(p) = \frac{B(\varepsilon\log p)}{p},
\]
because $g_\varepsilon(p)^{i\tau} - 1 = (1 + p^{-\varepsilon})^{i\tau} - 1 = B(\varepsilon\log p)$. Here $|L_\varepsilon(p) - 1| \leq 2/p$ and $|v_\varepsilon(p)| \leq 4/p^2$. For $p \geq 3$ the principal logarithm of $L_\varepsilon(p)$ is defined, and $R_\varepsilon(p) := \log L_\varepsilon(p) - u_\varepsilon(p)$ satisfies $|R_\varepsilon(p)| \leq 10/p^2$. At $p = 2$, $L_0(2) \neq 0$ because $G_\ell \neq 0$ (Corollary~\ref{cor:dn_modes}), and $L_\varepsilon(2)$ is continuous in~$\varepsilon$, so there is $\varepsilon_0 = \varepsilon_0(\ell) \in (0, 1]$ with $|L_\varepsilon(2)| \geq |L_0(2)|/2$ on $[0, \varepsilon_0]$; we take the continuous branch of $\log L_\varepsilon(2)$ there. (For $\ell = 1$, $\varepsilon_0 = 1$. In $2L_\varepsilon(2) = 1 + \sum_{a \geq 1}g_\varepsilon(2^a)^{i\xi}2^{-a}$ the term $a = 1$ has $0 < \xi\log g_\varepsilon(2) \leq \xi\ln 2 < \pi$, and the terms $a \geq 2$ have total weight $1/2$, so $\mathrm{Re}\,[2L_\varepsilon(2)] \geq 1 + \frac{1}{2}\cos(\xi\ln 2) - \frac{1}{2} > 0.34$.) Since $|\partial_\varepsilon\log g_\varepsilon(p^a)| \leq a\log p$, we have $|\partial_\varepsilon u_\varepsilon(p)| \leq \tau\log p/p$ and $|\partial_\varepsilon v_\varepsilon(p)| \ll \tau\log p/p^2$, and $\partial_\varepsilon R_\varepsilon = (\partial_\varepsilon v_\varepsilon - (u_\varepsilon + v_\varepsilon)\partial_\varepsilon u_\varepsilon)/L_\varepsilon$, with $|L_\varepsilon(p)|$ bounded below. Hence
\begin{equation}
|R_\varepsilon(p) - R_0(p)| \leq C_\ell\,\varepsilon\,\frac{\log p}{p^2} \qquad (0 \leq \varepsilon \leq \varepsilon_0).
\label{eq:limit0_R}
\end{equation}

\emph{Step 2 (the prime sum).} Let $M = \gamma + \sum_p[\log(1 - 1/p) + 1/p]$ be the Meissel--Mertens constant. We show
\begin{equation}
\sum_p\frac{B(\varepsilon\log p)}{p} = (z - 1)\log(1/\varepsilon) + (z - 1)M + \mathcal{J}_\ell + O_\ell(\varepsilon).
\label{eq:limit0_sum}
\end{equation}
For $x \geq 2$ write $\sum_{p \leq x}1/p = \log\log x + M + \mathcal{E}(x)$. The prime number theorem with the classical error term~\cite[Thm.~II.4.1]{tenenbaum2015introduction} gives, by partial summation, $\mathcal{E}(x) \ll \exp(-c_0\sqrt{\log x})$. Stieltjes integration, with the atom $1/2 = \ln\ln 2 + M + \mathcal{E}(2)$ at $x = 2$, and one integration by parts of the $dE$ part give
\[
\sum_p\frac{B(\varepsilon\log p)}{p} = B(\varepsilon\ln 2)(\ln\ln 2 + M) + \int_{\varepsilon\ln 2}^\infty\frac{B(u)}{u}\,du - \varepsilon\int_2^\infty \mathcal{E}(x)B'(\varepsilon\log x)\,\frac{dx}{x}.
\]
Since $|B'(u)| \leq \tau$, the last term is at most $\varepsilon\tau\int_{\ln 2}^\infty|\mathcal{E}(e^y)|\,dy = O(\varepsilon\tau)$. Since $|B(u) - z + 1| \leq \tau u$, $B(\varepsilon\ln 2) = z - 1 + O(\tau\varepsilon)$ and
\begin{align*}
\int_{\varepsilon\ln 2}^\infty\frac{B(u)}{u}\,du &= \mathcal{J}_\ell - \int_0^{\varepsilon\ln 2}\frac{B(u) - z + 1}{u}\,du + (z - 1)\int_{\varepsilon\ln 2}^1\frac{du}{u} \\ &= \mathcal{J}_\ell + (z - 1)\log(1/\varepsilon) - (z - 1)\ln\ln 2 + O(\tau\varepsilon).
\end{align*}
Adding these gives~\eqref{eq:limit0_sum}. The integrals defining $\mathcal{J}_\ell$ converge because $|B(u) - z + 1| \leq \tau u$ and $|B(u)| \leq \tau\log(1 + e^{-u}) \leq \tau e^{-u}$.

\emph{Step 3 (assembly).} For $0 < \varepsilon \leq \varepsilon_0$, the series $\sum_p\log L_\varepsilon(p) = \sum_pu_\varepsilon(p) + \sum_pR_\varepsilon(p)$ converges absolutely and is a logarithm of $\hat{c}_\ell(g_\varepsilon)$. By~\eqref{eq:limit0_R}, $\sum_pR_\varepsilon(p) = \sum_pR_0(p) + O_\ell(\varepsilon)$. At $\varepsilon = 0$, $u_0(p) = (z - 1)/p$, so the series
\begin{align*}
\sum_p\bigl[(z - 1)\log(1 - 1/p) + \log L_0(p)\bigr] &= (z - 1)\sum_p\Bigl[\log\Bigl(1 - \frac{1}{p}\Bigr) + \frac{1}{p}\Bigr] + \sum_pR_0(p) \\ &= (z - 1)(M - \gamma) + \sum_pR_0(p)
\end{align*}
converges absolutely and is a logarithm of $G_\ell$. With~\eqref{eq:limit0_sum},
\[
\sum_p\log L_\varepsilon(p) = \log G_\ell + (z - 1)\gamma + \mathcal{J}_\ell + (z - 1)\log(1/\varepsilon) + O_\ell(\varepsilon),
\]
and exponentiating gives~\eqref{eq:limit0}, since $e^{(z - 1)\log(1/\varepsilon)} = \varepsilon^{1-z}$.
\end{proof}

\noindent The error is $O(\varepsilon)$ because the prime number theorem controls $\mathcal{E}(x)$; with Mertens' theorem alone, $\mathcal{E}(x) = O(1/\log x)$, the same argument gives $O(\varepsilon\log(1/\varepsilon))$.

\begin{corollary}[Power law at $k = 0$]
\label{thm:regularization}
As $\varepsilon \to 0^+$,
\begin{equation}
A_\varepsilon \;=\; C\cdot\varepsilon^{\beta}\,\bigl(1 + O(\varepsilon)\bigr), \qquad \beta \;=\; 1 - \cos(\xi\ln 2) \;=\; 1 - \cos(2\pi\log_{10} 2) \;\approx\; 1.3152,
\label{eq:reg_asymptotic}
\end{equation}
where, with $\mathcal{J} = \mathcal{J}_1$,
\begin{equation}
C \;=\; 2|G_1|\,e^{-\beta\gamma + \mathrm{Re}\,\mathcal{J}} \;=\; 2\exp\!\bigl(-\beta M - I_1 - I_2 + K_0\bigr) \;\approx\; 1.705.
\label{eq:constant_C}
\end{equation}
Here
\[
I_1 = \int_0^1\frac{F(e^{-u}) - \beta}{u}\,du \approx -1.1633, \qquad I_2 = \int_1^\infty\frac{F(e^{-u})}{u}\,du \approx 0.1386,
\]
and $K_0 = \sum_p(\log|L_0(p)| + \beta/p) \approx -0.8404$, with $F(x) = 1 - \cos(\xi\log(1+x))$ and $L_0(p) = (1-1/p)\sum_{a\geq 0}(a+1)^{i\xi}/p^a$. The argument satisfies, modulo $2\pi$,
\[
\arg\hat{c}_1(g_\varepsilon) = \arg G_1 + \mathrm{Im}((z - 1)\gamma + \mathcal{J}) + \sin(2\pi\log_{10}2)\log(1/\varepsilon) + O(\varepsilon).
\]
\end{corollary}

\begin{proof}
Take $\ell = 1$ in Theorem~\ref{thm:limit0}. Since $|\varepsilon^{1 - z}| = \varepsilon^{1 - \mathrm{Re}\,z} = \varepsilon^\beta$, $\mathrm{Re}\,z - 1 = -\beta$ and $2/\sqrt{1 + \varepsilon^2\xi^2} = 2(1 + O(\varepsilon^2))$, the first form of $C$ follows, and $\mathrm{Im}\,z = \sin(2\pi\log_{10}2)$ gives the argument. For the second form, $\mathrm{Re}\,B(u) = -F(e^{-u})$, so $\mathrm{Re}\,\mathcal{J} = -I_1 - I_2$. From Step~3, $\log|G_1| = -\beta(M - \gamma) + \mathrm{Re}\sum_pR_0(p)$, and $\mathrm{Re}\,R_0(p) = \log|L_0(p)| - (\mathrm{Re}\,z - 1)/p = \log|L_0(p)| + \beta/p$, so $\mathrm{Re}\sum_pR_0(p) = K_0$. Hence $\log(C/2) = -\beta M + \beta\gamma + K_0 - \beta\gamma - I_1 - I_2$.
\end{proof}

\begin{proposition}[The first-order term]
\label{prop:limit0_first}
In the notation of Theorem~\ref{thm:limit0}, let $S_p = \sum_{a \geq 0}(a+1)^{i\tau}p^{-a}$ and $T_p = \sum_{a \geq 0}a(a+1)^{i\tau}p^{-a}$. Then, as $\varepsilon \to 0^+$,
\[
\hat{c}_\ell(g_\varepsilon) = G_\ell\,e^{(z - 1)\gamma + \mathcal{J}_\ell}\,\varepsilon^{1 - z}\exp\bigl(\varepsilon A_\ell + O_\ell(\varepsilon^2)\bigr), \qquad A_\ell = \frac{i\tau}{2}\Bigl[z\gamma - \sum_p\log p\Bigl(\frac{T_p}{S_p} - \frac{z}{p - 1}\Bigr)\Bigr],
\]
and the series converges absolutely. (The coefficient $A_\ell$ is not the amplitude $A_k$ of \S\ref{sec:family}.) In particular $A_\varepsilon = C\varepsilon^\beta\bigl(1 + \varepsilon\,\mathrm{Re}\,A^{(1)} + O(\varepsilon^2)\bigr)$, and $|A_1 - (-1.2672368 + 1.3719147i)| < 2.2 \times 10^{-8}$.
\end{proposition}

\noindent The proof (Supplement \S{S11}) keeps one more term in each step of the proof of Theorem~\ref{thm:limit0}. The prime sum contributes $-\frac{itz}{2}\varepsilon\bigl(\lim_x(\sum_{p \leq x}\log p/p - \log x)\bigr)$, and the local factors contribute their derivatives at $\varepsilon = 0$. The bound for $A^{(1)}$ is certified by interval arithmetic (\texttt{cert\_A1\_iv.py}): the primes below $2 \times 10^5$ are summed directly, and the rest are bounded through $-\zeta'(2)/\zeta(2)$ and an explicit remainder.

\noindent Numerically, $|G_1| = 0.65362$ and $|G_1/\Gamma(z)| = 1.1805$, the constant of the first mode of $d(n)$ in Table~\ref{tab:dn_modes}; $\mathcal{J} = 1.02475 + 0.56920i$; and both forms of~\eqref{eq:constant_C} give $C = 1.70495$. Table~\ref{tab:thmD} compares~\eqref{eq:limit0} with the Euler product $\hat{c}_1(g_\varepsilon)$ computed over the primes below $10^7$, with the remaining primes added through the prime number theorem. The residual $r(\varepsilon) = \operatorname{Log}\bigl(\hat{c}_1(g_\varepsilon)/(G_1e^{(z - 1)\gamma + \mathcal{J}}\varepsilon^{1-z})\bigr)$, with the branch of the logarithm near~$0$, divided by $\varepsilon$ is $-1.24 + 1.38i$ at $\varepsilon = 0.005$. It changes little below $\varepsilon = 0.02$, and by Proposition~\ref{prop:limit0_first} it tends to $A^{(1)} \approx -1.26724 + 1.37191i$. The relative error of the power law for $|\hat{c}_1(g_\varepsilon)|$ is $\exp(\mathrm{Re}\,r(\varepsilon)) - 1$: $-9.0\%$, $-7.8\%$ and $-5.0\%$ at $\varepsilon = 0.2$, $0.1$ and $0.05$, and $\varepsilon\,\mathrm{Re}\,A^{(1)} + O(\varepsilon^2) \approx -1.26724\,\varepsilon$ by Proposition~\ref{prop:limit0_first} (\texttt{thmD\_check.py}, \texttt{regularization\_check.py}).

\begin{table}[htbp]
\centering
\caption{The residual $r(\varepsilon)$ of the asymptotic~\eqref{eq:limit0} for $\ell = 1$. The real part is the logarithmic error of $|\hat{c}_1(g_\varepsilon)|$, and the imaginary part the error of its argument.}
\label{tab:thmD}
\begin{tabular}{@{}lcccccc@{}}
\toprule
$\varepsilon$ & $0.2$ & $0.1$ & $0.05$ & $0.02$ & $0.01$ & $0.005$ \\
\midrule
$\mathrm{Re}\,r(\varepsilon)$ & $-0.0941$ & $-0.0816$ & $-0.0517$ & $-0.0235$ & $-0.0122$ & $-0.0062$ \\
$\mathrm{Im}\,r(\varepsilon)$ & $0.2444$ & $0.1380$ & $0.0702$ & $0.0278$ & $0.0138$ & $0.0069$ \\
$|r(\varepsilon)|/\varepsilon$ & $1.31$ & $1.60$ & $1.74$ & $1.82$ & $1.85$ & $1.86$ \\
\bottomrule
\end{tabular}
\end{table}

\begin{figure}[t]
\centering
\includegraphics[width=0.85\textwidth]{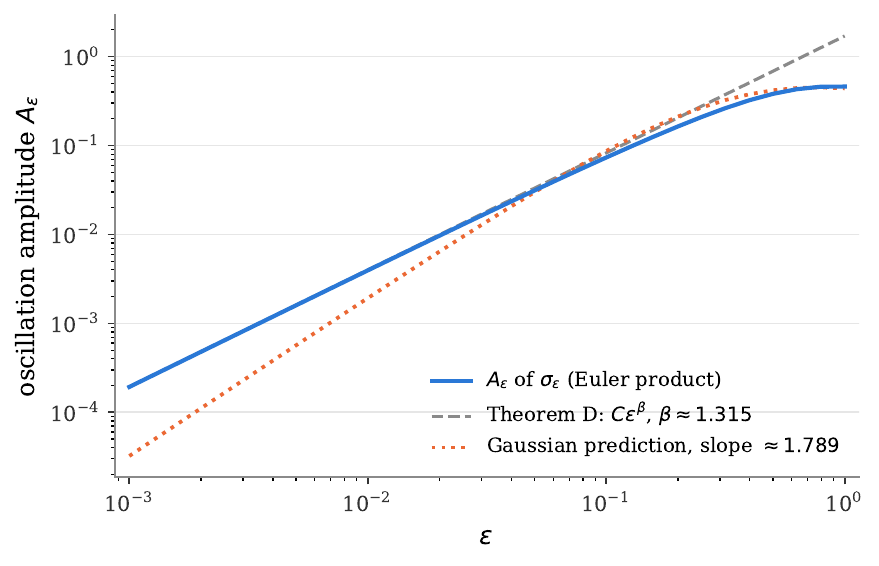}
\caption{Theorem~\ref{thm:D} at small~$\varepsilon$, on logarithmic axes. The solid curve is the amplitude $A_\varepsilon = 2|\hat{c}_1(g_\varepsilon)|/\sqrt{1+\varepsilon^2\xi^2}$ of $\sigma_\varepsilon$, from the Euler product~\eqref{eq:chat1_euler} over primes up to $10^7$ with an integral for the rest. The dashed line is the leading term $C\varepsilon^\beta$, $\beta \approx 1.315$. The dotted curve is the Gaussian approximation $2\exp(-\xi^2\Du^2/2)/\sqrt{1+\varepsilon^2\xi^2}$ of Supplement Proposition~{S6.3}, applied beyond its range $k \geq 1$; its exponent tends to $(\xi\ln 2)^2/2 \approx 1.789$ (Remark~\ref{rem:regularization}). At $\varepsilon = 0.01$ the amplitude is $0.9875$ times the leading term, as Proposition~\ref{prop:limit0_first} predicts ($1 + \varepsilon\,\mathrm{Re}\,A^{(1)} = 0.9873$). At $\varepsilon = 10^{-3}$ the Gaussian approximation is six times too small.}
\label{fig:thmD}
\end{figure}

\begin{remark}[Relation to the Gaussian approximation and the divisor function]
\label{rem:regularization}
The Gaussian approximation of Supplement Proposition~{S6.3} would predict a different power law: by the argument of Step~2 applied to $(\log(1 + p^{-\varepsilon}))^2$ in place of $B(\varepsilon\log p)$, $\Du(\sigma_\varepsilon)^2 \sim (\ln 2)^2\log(1/\varepsilon)$, so $-\xi^2\Du^2/2 \sim \frac{1}{2}(\xi\ln 2)^2\log\varepsilon$, and the Gaussian prediction $\exp(-\xi^2\Du^2/2)$ has logarithmic exponent $(\xi\ln 2)^2/2 \approx 1.789$. But its hypothesis (small $\xi\log g_k(p)$ at primes) fails here: as $k \to 0^+$, $\log(1+p^{-k}) \to \ln 2$ at every prime, so $\xi\log g_k(p) \to \xi\ln 2 \approx 1.89$ rad, which is not small. The exact Fourier-mode calculation replaces $(\xi\ln 2)^2/2$, the first term of the series for $1 - \cos(\xi\ln 2)$, by the full value $\beta \approx 1.315$. Figure~\ref{fig:thmD} shows the two exponents. The same exponent governs $d(n)$ itself as a function of~$N$: by Corollary~\ref{cor:dn_modes} its first mode decays like $(\log N)^{-\beta}$. Theorem~\ref{thm:limit0} makes the analogy exact. With $\varepsilon = 1/\log N$ we have $(\log N)^{z - 1} = \varepsilon^{1 - z}$, so the leading terms of~\eqref{eq:limit0} and of Corollary~\ref{cor:dn_modes} have the ratio $\Gamma(z)e^{(z - 1)\gamma + \mathcal{J}_\ell}$, and the two modes have this ratio up to a factor $1 + O(1/\log N)$. Here $\hat{c}_\ell(g_\varepsilon)$ is the limit as $N' \to \infty$ of the $\ell$-th mode of $g_\varepsilon(n)$, $n \leq N'$, at fixed $\varepsilon$, then evaluated at $\varepsilon = 1/\log N$; it is not a joint limit for $\sigma_{1/\log N}(n)$, $n \leq N$. For $\ell = 1$ the ratio has modulus $0.722$. The Euler product $G_\ell$ is common to both; only the cutoff differs, sharp at $n \leq N$ for $d(n)$ and smooth through $p^{-\varepsilon}$ for $\sigma_\varepsilon$.
\end{remark}

\section{Numerical Verification}
\label{sec:numerical}

\subsection{Methodology}

For $\sigma_k$ and $J_k$ with $k = 1, \ldots, 10$ we compute the correction factor $g(n) = f(n)/n^k$ by a sieve in double precision, $g(n) = \sum_{d \mid n} d^{-k}$ for $\sigma_k$ and $g(n) = \prod_{p \mid n}(1 - p^{-k})$ for $J_k$, with $N = 500{,}000$ for $k \leq 6$ and $N = 1{,}000{,}000$ for $k \geq 7$. From it we form the first Fourier mode $W_N(f) = N^{-1}\sum_{n \leq N}f(n)^{i\xi}$ (Remark~\ref{rem:phase_dictionary}), which depends only on the significands; $2|W_N|$ is the empirical amplitude. The Euler products~\eqref{eq:chat1_euler} run over the $1{,}031{,}130$ primes below $1.6 \times 10^7$, with prime powers $p^a$ for $a < 40$; the omitted terms change $|\hat{c}_1(g)|$ by less than $10^{-8}$. Elsewhere, prime sums such as $P(s)$, $\Du$ and $L_k$ use the first $10^6$ primes, and Table~\ref{tab:classification} uses the primes below $10^7$; the digits shown do not depend on the choice. The script \texttt{make\_tables.py} (Data and Code Availability) produces every value in this section without random numbers.

The proof of Proposition~\ref{prop:finiteN} gives $|(1/N)\sum_{n \leq N} g_k(n)^{i\xi} - \hat{c}_1(g_k)| = O(N^{-1+\varepsilon})$ for the correction-factor mean. For $\sigma(n)$ the agreement is quantified after Proposition~\ref{prop:finiteN}.

\subsection{Validation}
\label{subsec:bridge_accuracy}

The prediction $A_k = 2|\hat{c}_1(g_k)|/\sqrt{1+k^2\xi^2}$ (Corollary~\ref{thm:main_full}) is evaluated from the Euler product, with its truncation error bounded, and not from the Gaussian shortcut $2\exp(-\xi^2\Du^2/2)$, whose error $\varepsilon$ is in Supplement Proposition~{S6.3}.

\begin{table}[htbp]
\centering
\caption{Validation of the bridge factorization. $A$ (bridge) is $2|\hat{c}_1(g)|/\sqrt{1+k^2\xi^2}$ from the Euler product. The range column gives the smallest and largest empirical amplitude $2|W_N|$ over $10^4 \leq N \leq 5 \times 10^5$; the bridge ratio is $A$ (bridge) divided by $2|W_N|$ at $N = 5 \times 10^5$. The Gaussian error is $\varepsilon = |\hat{c}_1(g)|\exp(\xi^2\Du^2/2) - 1$. The class is the sign of $L_f$; for these functions it is also the sign of $-\phi_g$ (Corollary~\ref{cor:phase_opposition}). All entries come from \texttt{make\_tables.py}.}
\label{tab:validation}
\begin{tabular}{@{}lcccccc@{}}
\toprule
Function & $\Du$ & $A$ (bridge) & $2|W_N|$ range & Bridge ratio & $\varepsilon$ & Class \\
\midrule
$\sigma_1(n)$ & 0.347 & 0.4603 & $[0.4601, 0.4606]$ & 1.00001 & 4.8\% & $\mathcal{O}^+$ \\
$\sigma_2(n)$ & 0.170 & 0.3353 & $[0.3352, 0.3356]$ & 1.00001 & 3.6\% & $\mathcal{O}^+$ \\
$\sigma_3(n)$ & 0.086 & 0.2387 & $[0.2385, 0.2390]$ & 0.99998 & 1.2\% & $\mathcal{O}^+$ \\
$\sigma_4(n)$ & 0.043 & 0.1818 & $[0.1816, 0.1821]$ & 1.00003 & 0.33\% & $\mathcal{O}^+$ \\
$\sigma_5(n)$ & 0.022 & 0.1461 & $[0.1459, 0.1462]$ & 0.99998 & 0.09\% & $\mathcal{O}^+$ \\
$\sigma_6(n)$ & 0.011 & 0.1219 & $[0.1215, 0.1224]$ & 0.99993 & 0.02\% & $\mathcal{O}^+$ \\
\midrule
$\varphi(n)$ & 0.557 & 0.3337 & $[0.3332, 0.3339]$ & 0.99999 & 54.0\% & $\mathcal{O}^-$ \\
$J_2(n)$ & 0.215 & 0.3288 & $[0.3287, 0.3290]$ & 0.99999 & 8.4\% & $\mathcal{O}^-$ \\
$J_3(n)$ & 0.097 & 0.2382 & $[0.2381, 0.2384]$ & 0.99998 & 1.7\% & $\mathcal{O}^-$ \\
\midrule
$d(n)$ & $\infty$ & --- & --- & --- & --- & Benford (slow) \\
$n!$ & n/a & 0 & --- & --- & --- & Benford \\
\bottomrule
\end{tabular}
\end{table}

\noindent The bridge ratio lies within $7 \times 10^{-5}$ of~$1$ in every row, and for all twenty functions $\sigma_k$, $J_k$ with $k \leq 10$ at the sample sizes of Figure~\ref{fig:Ak_decay_new}, consistent with Theorem~\ref{thm:bridge_general} and Corollary~\ref{thm:main_full}. For the functions of Table~\ref{tab:validation}, over $10^4 \leq N \leq 5 \times 10^5$ the empirical amplitude stays within $0.4\%$ of the bridge value, as the $O(N^{-1+\varepsilon})$ rate of Proposition~\ref{prop:finiteN} leads one to expect. The Gaussian error is $4.8\%$ and $3.6\%$ at $k = 1, 2$ and falls to $1.2\%$, $0.3\%$, $0.09\%$ and $0.02\%$ for $k = 3, \ldots, 6$. For $\varphi(n)$ it is $54\%$ at $\Du = 0.557$, and for $J_2$ it is $8.4\%$ at $\Du = 0.215$, almost all from the second-order prime-value term at $p = 2$ (Supplement, \S{S6}). These errors concern only the Gaussian shortcut, not the bridge identity. The $\sigma_k$ and $J_k$ amplitudes agree to within $2\%$ for $k \geq 2$ but differ at $k = 1$, and the two families have correction-factor phases of opposite sign (Corollary~\ref{cor:phase_opposition}). Functions with leading constant $c \neq 1$, such as $d(n)$, have $\Du = \infty$ and fall outside the framework of \S\ref{sec:family}; \S\ref{sec:boundaries} treats them. For $\sigma(n)$ the second-mode amplitude is $0.043 \ll A_1 \approx 0.46$ (Remark~\ref{thm:main}). The higher modes are small because of the dilution factor $1/\sqrt{1+k^2\ell^2\xi^2}$; the Euler-product moduli $|\hat{c}_\ell(g_1)|$ themselves are not monotone for $\ell \leq 5$ (Lemma~\ref{lem:frequency_extension}). The linear phase prediction of Supplement Theorem~{S5.1} differs from the full Euler-product phase by $0.14$\,rad at $k = 1$ ($-1.05$ against $-1.19$\,rad for the correction-factor phase; the fixed part of the density phase adds $\arctan\xi$, giving $+0.17$ against $+0.03$\,rad; Supplement \S{S5}), by less than $0.05$\,rad at $k = 2$, and by less than $0.02$\,rad for $k \geq 3$.

\noindent The sign of $L_f$ sorts the oscillatory functions into prime-bias classes: $\mathcal{O}^+$ ($L_f > 0$, as for $\sigma_k$), $\mathcal{O}^-$ ($L_f < 0$, as for $J_k$), and a neutral class with $L_f = 0$, such as $n^k$. For $\sigma_k$ and $J_k$ the class also fixes the sign of the correction-factor phase (Corollary~\ref{cor:phase_opposition}); in general it does not (Remark~\ref{rem:phase_dictionary}). Table~\ref{tab:classification} lists the digit invariants of the principal arithmetic functions, with boundary and comparison cases.

\begin{table}[htbp]
\centering
\caption{Digit invariants of arithmetic functions. For each multiplicative function~$f$ with correction factor $g(p)$ at primes, the pretentious distance $\Du$, logarithmic bias $L_f$, Gaussian amplitude estimate~$A$, and prime-bias class~$\mathcal{S}$ are listed. The amplitude~$A$ incorporates the bridge dilution $\sqrt{1+k^2\xi^2}$ for functions with polynomial growth~$n^k$. Functions marked $\dagger$ are not multiplicative: $n!$ is Benford by~\cite[Thm.~3]{diaconis1977distribution} and $p(n)$ by~\cite[Cor.~1.2]{anderson2011benfords}. All prime sums are computed over the $664{,}579$ primes below $10^7$.}
\label{tab:classification}
\begin{tabular}{@{}llccccc@{}}
\toprule
\textbf{Function} & $g(p)$ & $\Du$ & $L_f$ & $A$ (Gauss.) & $\mathcal{S}$ & \textbf{Regime} \\
\midrule
$\sigma_1(n)$ & $1{+}p^{-1}$ & 0.347 & $+0.384$ & 0.439 & $\mathcal{O}^+$ & Oscillatory \\
$\sigma_2(n)$ & $1{+}p^{-2}$ & 0.170 & $+0.159$ & 0.324 & $\mathcal{O}^+$ & Oscillatory \\
$\sigma_3(n)$ & $1{+}p^{-3}$ & 0.086 & $+0.073$ & 0.236 & $\mathcal{O}^+$ & Oscillatory \\
$\sigma_4(n)$ & $1{+}p^{-4}$ & 0.043 & $+0.035$ & 0.181 & $\mathcal{O}^+$ & Oscillatory \\
$\sigma_5(n)$ & $1{+}p^{-5}$ & 0.022 & $+0.017$ & 0.146 & $\mathcal{O}^+$ & Oscillatory \\
$\sigma_6(n)$ & $1{+}p^{-6}$ & 0.011 & $+0.008$ & 0.122 & $\mathcal{O}^+$ & Oscillatory \\
\midrule
$\varphi(n)$ & $1{-}p^{-1}$ & 0.557 & $-0.580$ & 0.217 & $\mathcal{O}^-$ & Oscillatory \\
$J_2(n)$ & $1{-}p^{-2}$ & 0.215 & $-0.196$ & 0.303 & $\mathcal{O}^-$ & Oscillatory \\
$J_3(n)$ & $1{-}p^{-3}$ & 0.097 & $-0.082$ & 0.234 & $\mathcal{O}^-$ & Oscillatory \\
\midrule
$d(n)$ & $2$ & $\infty$ & $\infty$ & --- & --- & Benford (slow) \\
$2^{\omega(n)}$ & $2$ & $\infty$ & $\infty$ & --- & --- & Benford (slow) \\
$n!^\dagger$ & --- & n/a & --- & 0 & --- & Benford \\
$p(n)^\dagger$ & --- & n/a & --- & 0 & --- & Benford \\
\bottomrule
\end{tabular}
\end{table}

\noindent The bridge formula can also be run in reverse. Given the significands of an unknown $f$ among the twelve functions $\sigma_k$, $J_k$ with $1 \leq k \leq 6$, and their number~$N$, the nearest of the twelve predictions $\hat{c}_1(g)N^{ik\xi}/(1 + ik\xi)$ to the empirical first mode identifies $f$ at each $N \in \{1, 2, 3, 4, 5\} \times 10^5$, closer than the runner-up by a factor of at least~$99$. The sign of the de-drifted phase separates $\sigma_k$ from $J_k$ (Supplement, \S{S8}).

\subsection{The Limiting Discrepancy of $\sigma_k$}
\label{subsec:limitD}

Table~\ref{tab:limitD} compares the limit $D(\nu_{\sigma_k})$ of Theorem~\ref{thm:rotating}, computed from the Fourier coefficients~\eqref{eq:A_coeff} with $H = 2048$ modes and the primes below $2 \times 10^5$, with the empirical discrepancy of $\log_{10}\sigma_k(n)$, $n \leq N$. Since $|\hat{\nu}_f(\ell)| \leq 1/(k\ell\xi)$, the omitted modes change $\nu_f(I) - |I|$ by at most $2/(\pi k\xi H) < 1.2 \times 10^{-4}/k$ on every arc~$I$, and so change $D(\nu_{\sigma_k})$ by at most as much; the grid of $2^{16}$ points adds less than $4 \times 10^{-5}$. The empirical values hardly move with~$N$, as Theorem~\ref{thm:rotating}(c) predicts, and they lie within $7 \times 10^{-4}$ of the limit; this finite-$N$ difference is observed, not bounded. The wrapped exponential $q_\delta$, $\delta = \ln 10/k$, is the limit law with the arithmetic part removed; its discrepancy approaches $\ln 10/(8k)$ quickly, and $D(\nu_{\sigma_k})$ approaches it at the rate $O(k^{-2})$. Figure~\ref{fig:limitlaw}(b) extends the comparison to $k \leq 10$, where the empirical and limiting values differ by less than $10^{-4}$ for $k \geq 7$ (\texttt{create\_limitlaw\_fig.py}).

The same coefficients give the digit-1 function $F_1$ of Theorem~\ref{thm:rotating}(d) for $\sigma(n)$. Computed with these parameters, its minimum and maximum over the rotation are $0.186573$ and $0.425818$. An analytic budget bounds the error of the method by $1.4 \times 10^{-4}$. The primes above $X = 2 \times 10^5$ move every arc probability by at most $1/(kX) = 5 \times 10^{-6}$: write the law of $\log_{10}g_k(n)$ as that of a sum of independent local variables, one per prime, and use that an arc probability under $\nu_{\sigma_k}$ moves by at most $\delta$ times the shift, because its derivative is a difference of two values of the density, whose oscillation is at most that of $q_\delta$, namely~$\delta$. The omitted modes contribute at most $2/(\pi k\xi H) = 1.14 \times 10^{-4}$, the grid at most $\delta/(2M) = 1.8 \times 10^{-5}$ with $M = 2^{16}$, and the prime powers cut from the local factors (exponents above $40$ for $p < 1000$ and above $4$ beyond) less than $10^{-11}$. So $0.1866$ and $0.4258$ lie within $2 \times 10^{-4}$ of the extreme limit points of the digit-1 frequency. Ball arithmetic, with every rounding enclosed, certifies these bounds (\texttt{cert\_phi1\_iv.py}): with the primes below $10^5$ and an adaptive search over the rotation in place of the grid, the extreme limit points lie in $[0.18644, 0.18670]$ and $[0.42569, 0.42595]$. Over $10^4 \leq N \leq 5 \times 10^5$ the observed frequency ranges from $0.186$ to $0.427$ (\texttt{thmA\_check.py}).

\begin{table}[htbp]
\centering
\caption{The limiting discrepancy of $\sigma_k$. $D(\nu_{\sigma_k})$ is computed from the Fourier coefficients of the limit law; the empirical discrepancy is that of $\{\log_{10}\sigma_k(n)\}_{n \leq N}$; $D(q_\delta)$ is the discrepancy of the wrapped exponential, $\delta = \ln 10/k$ (\texttt{thmA\_check.py}).}
\label{tab:limitD}
\begin{tabular}{@{}rccccc@{}}
\toprule
$k$ & $D(\nu_{\sigma_k})$ & empirical, $N = 2.5{\cdot}10^5,\ 5{\cdot}10^5,\ 10^6$ & $D(q_\delta)$ & $\ln 10/(8k)$ \\
\midrule
1 & 0.1458 & 0.1464,\; 0.1464,\; 0.1462 & 0.2688 & 0.2878 \\
2 & 0.1121 & 0.1122,\; 0.1122,\; 0.1122 & 0.1413 & 0.1439 \\
3 & 0.0856 & 0.0857,\; 0.0857,\; 0.0857 & 0.0952 & 0.0959 \\
4 & 0.0680 & 0.0681,\; 0.0681,\; 0.0681 & 0.0716 & 0.0720 \\
5 & 0.0559 & 0.0560,\; 0.0560,\; 0.0560 & 0.0574 & 0.0576 \\
6 & 0.0473 & 0.0473,\; 0.0473,\; 0.0473 & 0.0479 & 0.0480 \\
\bottomrule
\end{tabular}
\end{table}

\FloatBarrier
\section{Concluding Remarks}
\label{sec:conclusion}

\subsection{Summary}

The leading digits of a positive multiplicative function with $f(p)$ close to $c\,p^k$ are governed by Euler products, and for $d(n)$ and $n^kd(n)$ also by one Diophantine constant. When $c = 1$, $k > 0$ and $\sum_p|\log g(p)|/p < \infty$, the significands rotated by $k\log_{10}N$ have a classical limit law whose Fourier coefficients are Euler products divided by $1 + ik\ell\xi$ (Theorem~\ref{thm:A}). We deduce that the digit frequencies never settle, but the discrepancy does, and for $\sigma_k$ its limit is $\ln 10/(8k) - (\ln 10)^3/(576k^3) + O(k^{-5})$. When the corrections at the primes decay like a power of~$p$, as for $\sigma_k$, the empirical law approaches the rotated limit law at the rate $O((\log N)^{-B})$ for every~$B$ (Proposition~\ref{prop:rateA}). In general, $f$ is Benford exactly when $\log_{10}c$ is irrational or the corrections $r(p)$ at the primes are large in mean square (Theorem~\ref{thm:B}, a consequence of the criterion of CLPSR). Under a power saving each mode has an explicit leading term, a constant times a power of $\log N$. It has exact order when the constant is nonzero, and a mode with $\ell\log_{10}c \in \mathbb{Z}$ does not decay unless its constant vanishes, which cannot happen for both of the first two such modes (Corollary~\ref{cor:log10c}). For the divisor function the record-slow modes sit at the continued-fraction denominators of $\log_{10}2$, and the supremum of the admissible exponents of $\log\log N$ in the discrepancy is $1/(2w)$, set by the irrationality exponent of $\log_{10}2$ (Theorem~\ref{thm:C}). The same holds for every multiplicative function with a constant prime value~$c$ and $\log_{10}c$ irrational, with $\log_{10}c$ in place of $\log_{10}2$ (Theorem~\ref{thm:constant_prime}), and the suprema survive when the prime values approach $c$ at a power rate (Theorem~\ref{thm:near_c}). These rates are unconditional, but the thresholds in $N$ beyond which they hold have not been made explicit. The limit $k \to 0$ of $\sigma_k$ carries the Euler product of the first mode of $d(n)$ (Theorem~\ref{thm:D}), and its first-order correction is explicit (Proposition~\ref{prop:limit0_first}). Direct computation is consistent with the bridge factorization to within $10^{-4}$ for $\sigma_k$ and $J_k$ with $k \leq 10$, with the limiting discrepancy of $\sigma_k$ for $k \leq 6$ to within $7 \times 10^{-4}$, and with the error term of Theorem~\ref{thm:D}. No result of the paper depends on the companion paper~\cite{hyman2026prime}, which extends the framework from polynomial-growth functions to general positive multiplicative functions.

\subsection{Limitations}
\label{subsec:limitations}

Several limitations should be noted. The bridge factorization needs positivity, leading constant~$1$ and $\sum_p |\log g(p)|/p < \infty$ (Theorem~\ref{thm:bridge_general}), and it is checked numerically only for the $\sigma_k$, $J_k$ and $\sigma_k(\cdot;\chi)^2$ families and for $|\sigma(\cdot;\chi_4)|$; extending to other families requires evaluating the Euler product with known prime values. Sums of two multiplicative functions are not multiplicative, so the Euler-product machinery does not apply to them directly. For $\sigma_k + \sigma_\ell$ with $k > \ell \geq 1$ this costs nothing: $\log(1 + \sigma_\ell(n)/\sigma_k(n)) \leq n^{\ell-k}(1 + \log n)$, so $\sigma_k + \sigma_\ell$ and $\sigma_k$ have the same digit modes in the limit. Sums of two functions of the same growth are not treated. The Gaussian approximation $2\exp(-\xi^2\Du^2/2)$ is within $5\%$ on the $\sigma_k$ family for integer~$k$, but off that family its accuracy is not set by $\Du$ alone, since the second-order prime-value terms at small primes and the prime powers contribute separately ($J_2$: $8.4\%$; $\varphi$: $54\%$); the Euler product is then evaluated directly (Supplement, \S{S6}). For sign-changing functions the amplitude formula sees only the absolute value: Supplement Corollary~{S10.3} treats $|\sigma_k(n;\chi)|$, Supplement Proposition~{S10.4} shows that the sign of $\sigma_k(n;\chi)$ is asymptotically independent of its significand, each sign carrying half of the limit law, and Supplement Proposition~{S10.5} gives the joint law for every real nonvanishing multiplicative function whose absolute value satisfies Theorem~\ref{thm:A}. Finally, the digit fingerprint (Supplement, Theorem~{S2.1}) is injective on $\{\sigma_k\} \cup \{J_k\}$, and its inversion from data was tested on twelve candidates; extending to larger families would require additional invariants. Theorem~\ref{thm:selberg_delange} assumes a power saving $|f(p)/(cp^k) - 1| \leq Cp^{-\vartheta}$ at primes. Without it, Theorem~\ref{thm:nps} still decides whether $f$ is Benford, but the rate is open. Proposition~\ref{prop:dn_twosided} fixes the order of the discrepancy of $d(n)$ only up to the partial quotients of $\log_{10}2$, whose boundedness is unknown. The explicit unconditional exponent of Corollary~\ref{cor:dn_power}(i) is tiny; part~(ii) raises it to $\gamma = 1/(2 \cdot 14.5640221) = 0.0343\ldots$, with an inexplicit constant. Theorem~\ref{thm:C} shows that the supremum of the admissible exponents is $1/(2w)$, so further progress needs new information on the irrationality exponent of $\log_{10}2$. The constants and $N_0$ are far from the computed values.

\subsection{Open Problems}
\label{subsec:open_problems}

\noindent The rate at which $d(n)$ becomes Benford is now a question about one number. Theorem~\ref{thm:C} reduces it to the irrationality exponent of $\log_{10}2$, and an effective bound better than $w \leq 14.5640221$, or a proof that $w = 1$, would sharpen every exponent in \S\ref{sec:dn}. The thresholds $N_0$ are inexplicit because the constant of Granville and Koukoulopoulos is; an explicit uniform Selberg--Delange remainder, together with the Diophantine input $H_0$ of Remark~\ref{rem:effectivity}, would make them numerical. Theorem~\ref{thm:near_c} keeps the suprema of Theorem~\ref{thm:constant_prime} when $F(p) = c(1 + O(p^{-\vartheta}))$, but its proved lower bounds carry a factor $(\log\mathcal{L})^{-2}$ unless $\sum_{F(p) \neq c}1/p < \infty$ (part~(iv)); whether this loss is necessary is open. Whether the endpoint equivalence of Theorem~\ref{thm:constant_prime}(ii) survives a perturbation at a set of primes with divergent reciprocal sum is open. Supplement Proposition~{S10.5} gives the joint law of sign and significand for every real nonvanishing multiplicative function whose absolute value satisfies Theorem~\ref{thm:A}; a rate beyond the twisted divisor sums of Proposition~{S10.4} is open. Finally, the general classification of which multiplicative functions satisfy Benford's Law, via the Prime Approximation Condition, is the subject of~\cite{hyman2026prime}.

\subsection*{Statements and Declarations}

\subsubsection*{Competing Interests}
The author declares no competing interests. This work was conducted independently and received no external funding.

\subsubsection*{Data and Code Availability}
\begin{sloppypar}
Python code (Python~3.10+, NumPy, SciPy, Matplotlib, mpmath, python-flint) for all numerical computations and figure generation is available at \url{https://github.com/machyman/hyman2026divisorsums} and archived on Zenodo~\cite{hyman2026divisorsumscode}. \texttt{make\_tables.py} produces every value in Table~\ref{tab:validation}, Supplement Table~{S2}, the moment table of Supplement \S{S6}, the phase comparisons of Section~\ref{subsec:bridge_accuracy} and the second-digit maxima of Supplement \S{S9}, which \texttt{checks/second\_digit\_exact.py} recounts from exact integer prefixes. \texttt{create\_Ak\_decay\_fig.py} draws Figure~\ref{fig:Ak_decay_new} from its output. \texttt{create\_digit1\_oscillation.py}, \texttt{create\_limitlaw\_fig.py} and \texttt{create\_two\_regimes\_fig.py} draw Figures~\ref{fig:digit1_oscillation}, \ref{fig:limitlaw} and~\ref{fig:two_regimes}, and \texttt{create\_figures\_v3.py} and \texttt{create\_fingerprint\_plot.py} draw Supplement Figures~{S2} and~{S1}. \texttt{compute\_classification.py}, \texttt{verify\_s3.py} and \texttt{convergents.py} produce Tables~\ref{tab:classification} and~\ref{tab:dn_modes} and Supplement Table~{S1}. \texttt{thmA\_check.py} produces Table~\ref{tab:limitD} and the digit-1 limit points of \S\ref{subsec:limitD}, and \texttt{thmD\_check.py} and \texttt{regularization\_check.py} the numerics after Corollary~\ref{thm:regularization}. \texttt{certify.py}, \texttt{cert\_dn.py}, \texttt{cert\_misc.py}, \texttt{cert\_s7.py}, \texttt{cert\_s29.py} and \texttt{cert\_s30.py} certify by interval arithmetic the numerical inequalities listed in Supplement Table~{S3}, and \texttt{check.sh} in the repository runs all six. The folder \texttt{checks/} holds two further interval certificates: \texttt{cert\_A1\_iv.py} for Proposition~\ref{prop:limit0_first} and \texttt{cert\_phi1\_iv.py} for the digit-1 limit points of \S\ref{subsec:limitD}.
\end{sloppypar}

\subsubsection*{AI-Assisted Preparation}
The author used Claude (Anthropic; Claude Opus 5.5 and earlier Claude models) for prose editing, citation checking, the Python scripts, and writing and checking proofs. Several results, including Theorem~\ref{thm:D} and parts of Theorems~\ref{thm:A}--\ref{thm:C}, began as proposals with proof sketches from ChatGPT (OpenAI; GPT-6.2 and earlier models), which also served as an independent reviewer with Kimi (Moonshot AI, K3.1). These tools were used between November 2025 and December 2026. The author directed the work, decided what to state, prove and include, and takes full responsibility for the article.

{\footnotesize
\bibliographystyle{plain}
\bibliography{zeta_RJ_vFINAL}
}

\end{document}


\maketitle

\noindent This Supplement holds results that support the main text: the coefficients $L_k$ (\S\ref{sec:S_lambda}), the digit fingerprint (\S\ref{subsec:fingerprint}), base dependence (\S\ref{sec:base}), the criterion of Chandee, Li, Pollack and Singha Roy (\S\ref{sec:S_clpsr}), the phase formula (\S\ref{sec:S_phase}), the Gaussian approximation of the amplitude and its accuracy (\S\ref{subsec:gaussian_regime}), parameter recovery (\S\ref{subsec:recovery_demo}), the second digit (\S\ref{sec:S_second}) and twisted divisor sums (\S\ref{sec:S_twisted}). Section~\ref{sec:S_proofs} is different in kind. Its lemmas and proofs are part of the proofs of Proposition~{5.3}, Corollary~{5.5}, Proposition~{5.6} and Theorem~{C}, and of Theorems~{5.10} and~{5.11}; Section~\ref{sec:S_added} holds the proofs of Propositions~{3.9} and~{6.3}. Both are placed here to keep the main text short. The Supplement is part of the article, and the table at the start of \S{5} lists where each ingredient of Theorem~{C} lies. Section~\ref{sec:S_certs} describes the scripts that certify the numerical inequalities. Numbers with the prefix S refer to this Supplement; all others refer to the main text, whose notation is used throughout.
\subsection*{Notation}
\begin{center}
\footnotesize
\begin{tabular}{@{}p{2.4cm}p{10.2cm}p{3.6cm}@{}}
\toprule
\textbf{Symbol} & \textbf{Meaning} & \textbf{Defined} \\
\midrule
$S(x)$ & significand of $x > 0$, $10^{\{\log_{10}x\}} \in [1, 10)$ & \S{2} \\
$\xi$, $\theta$ & $2\pi/\ln 10 \approx 2.7288$; $\log_{10}2 \approx 0.30103$ & \S{1.2} \\
$g$, $g_k$ & correction factor $f(n)/n^k$; $g_k(n) = \sigma_k(n)/n^k$ & Def.~{2.1} \\
$\hat{c}_\ell(g)$ & Euler product $\prod_p(1 - 1/p)\sum_{a \geq 0}g(p^a)^{i\ell\xi}p^{-a}$, the mean value of $g(n)^{i\ell\xi}$ & \S{1.2} \\
$W_N$ & first Fourier mode $N^{-1}\sum_{n \leq N}f(n)^{i\xi}$ & Rem.~{3.5} \\
$A(f)$, $A_k$ & first-mode amplitude $\lim 2|W_N|$; $A_k$ for $\sigma_k$ & eq.~\textup{(2)} \\
$\phi_g$, $\phi_N$ & Euler-product phase $-\arg\hat{c}_1(g)$; density phase $-\arg W_N$ & Rem.~{3.5} \\
$D_N(f)$, $D(\nu)$ & discrepancy of $\log_{10}f(n)$ modulo~1, $n \leq N$; of a law $\nu$ on $\mathbb{R}/\mathbb{Z}$ & \S{1.2} \\
$\nu_f$, $\mu_g$ & limit law of the rotated $\log_{10}f(n)$; limit law of $\log_{10}g(n)$ modulo~1 & Thm.~{3.8} \\
$L_f$, $L_k$ & logarithmic bias $\sum_p\log g(p)/p$; $L_k = L_{\sigma_k}$ & \S{2} \\
$\Du(f)$ & unbounded pretentious distance $\bigl(\sum_p(\log g(p))^2/p\bigr)^{1/2}$ & Def.~{2.2} \\
$P(s)$ & prime zeta function $\sum_p p^{-s}$ & \S{1} \\
$c$, $r(p)$, $\vartheta$ & leading constant in $f(p) = c\,p^ke^{r(p)}$; correction; power saving $|r(p)| \ll p^{-\vartheta}$ & Thm.~{B} \\
$z_\ell$, $\beta_\ell(c)$ & $c^{i\ell\xi}$; decay exponent $1 - \cos(2\pi\ell\log_{10}c)$ & Thm.~{B} \\
$G_f$, $G_\ell$ & Euler-product constants of a mode when $c \neq 1$ & Thm.~{4.2}, Cor.~{5.1} \\
$q_j$, $w$ & continued-fraction denominators of $\theta$; $\limsup_j\log q_{j+1}/\log q_j$ & Thm.~{C} \\
$\mathcal{L}$ & $\log\log N$ & Thm.~{C} \\
$\omega(n)$, $\Omega(n)$, $m_N$ & numbers of distinct and of all prime factors of $n$; $\sum_{p \leq N}1/p$ & Prop.~{5.2} \\
$e(x)$, $\|x\|$ & $e^{2\pi ix}$; distance from $x$ to the nearest integer & \S{1.3} \\
\bottomrule
\end{tabular}
\end{center}

\section{The coefficients $L_k$}
\label{sec:S_lambda}

\begin{theorem}[$L_k$ for the $\sigma_k$ Family]
\label{thm:lambda_k}
For fixed $k \geq 1$, the logarithmic bias of $\sigma_k(n)$ is given by
\begin{equation}
L_k = L_{\sigma_k} = \sum_p \frac{\log(1 + p^{-k})}{p} = P(k+1) - \frac{P(2k+1)}{2} + O(P(3k+1)).
\label{eq:lambda_k_full}
\end{equation}
The leading term is $L_k \approx P(k+1) = \sum_p p^{-(k+1)}$. This quantity is independent of the sample size $N$.
\end{theorem}

\begin{proof}
Using $\log(1 + x) = x - x^2/2 + x^3/3 - \cdots$ with $x = p^{-k}$:
\[
\frac{\log(1 + p^{-k})}{p} = \frac{1}{p^{k+1}} - \frac{1}{2p^{2k+1}} + \frac{1}{3p^{3k+1}} - \cdots
\]
Summing over primes:
\[
L_{\sigma_k} = P(k+1) - \frac{P(2k+1)}{2} + \frac{P(3k+1)}{3} - \cdots
\]
Since $P(2k+1) < P(k+1)$ for all $k \geq 1$ (as $p^{-(2k+1)} < p^{-(k+1)}$ term by term), with $P(2k+1)/P(k+1) \to 0$ as $k \to \infty$, the correction $-P(2k+1)/2$ is subdominant and $L_k \approx P(k+1)$.
\end{proof}

\begin{table}[htbp]
\centering
\caption{Values of $L_k = L_{\sigma_k}$ for small $k$. The leading term $P(k+1)$ is computed by explicit prime summation over the first $10^6$ primes (see \S{3.1}), and truncating there changes each entry by less than $10^{-7}$. Three entries lie within $10^{-7}$ of a rounding boundary, so the six-decimal rounding of every entry was confirmed from $P(s) = \sum_{n \geq 1}\mu(n)\log\zeta(ns)/n$ evaluated to $40$ digits (\texttt{check\_tableS1.py}); the first correction $-P(2k+1)/2$ is the leading-order deviation from $P(k+1)$; the net $L_k$ is the full sum $\sum_p \log(1+p^{-k})/p$ including all higher-order terms.}
\label{tab:lambda_k_values}
\begin{tabular}{@{}ccccc@{}}
\toprule
$k$ & $P(k+1)$ & Numerical Value & $-P(2k{+}1)/2$ & Net $L_k$ \\
\midrule
1 & $P(2)$ & 0.452247 & $-0.087381$ & $0.384031$ \\
2 & $P(3)$ & 0.174763 & $-0.017878$ & $0.159227$ \\
3 & $P(4)$ & 0.076993 & $-0.004142$ & $0.073155$ \\
4 & $P(5)$ & 0.035755 & $-0.001002$ & $0.034792$ \\
\bottomrule
\end{tabular}
\end{table}

\noindent The coefficients decrease in~$k$.

\begin{proposition}[Strict Monotonicity of $L_k$]
\label{prop:lambda_mono}
The logarithmic bias $L_k = L_{\sigma_k} = \sum_p \log(1+p^{-k})/p$ is strictly decreasing in $k$ for $k \geq 1$. In particular, $L_k \approx P(k+1)$ is strictly decreasing.
\end{proposition}

\begin{proof}
For each prime $p$, the function $k \mapsto \log(1+p^{-k})/p$ is strictly decreasing since
\[
\frac{d}{dk}\frac{\log(1+p^{-k})}{p} = \frac{-p^{-k}\log p}{p(1+p^{-k})} < 0.
\]
As $L_k = \sum_p \log(1+p^{-k})/p$ is a sum of strictly decreasing positive functions, it is strictly decreasing.
\end{proof}

\section{Digital fingerprinting}
\label{subsec:fingerprint}

The bridge factorization, combined with phase opposition, separates the functions $\sigma_k$ and $J_k$ by two invariants. For the union family $\mathcal{F} = \{\sigma_k : k \geq 1\} \cup \{J_k : k \geq 1\}$, define the \emph{digit fingerprint} of $f \in \mathcal{F}$ as the pair $(\Du(f), \mathrm{sgn}(L_f))$ of its pretentious distance and phase class.

\begin{theorem}[Digit Fingerprint Uniqueness]
\label{thm:fingerprint}
Let $\mathcal{F} = \{\sigma_k : k \geq 1\} \cup \{J_k : k \geq 1\}$. The map
\[
\Phi: \mathcal{F} \longrightarrow \mathbb{R}_{>0} \times \{+,-\}, \qquad f \mapsto (\Du(f), \mathrm{sgn}(L_f)),
\]
is injective, and both coordinates are base-independent.
\end{theorem}

\begin{proof}
The sign of $L_f$ separates the families: $L_{\sigma_k} = \sum_p \log(1+p^{-k})/p > 0$ and $L_{J_k} = \sum_p \log(1-p^{-k})/p < 0$ for all $k \geq 1$. Within each family $\Du$ is strictly decreasing in~$k$, because every term $(\log(1 \pm p^{-k}))^2/p$ is. So $(\Du(f), \mathrm{sgn}(L_f))$ determines~$f$. Base-independence is Theorem~\ref{thm:base}(i) and~(iii).
\end{proof}

\begin{remark}[Reading the fingerprint from data]
\label{rem:fingerprint_data}
Both coordinates are carried by the first Fourier mode $W_N = (1/N)\sum_{n \leq N} f(n)^{i\xi}$, which depends only on the significands. By Theorem~{3.2}, $W_N = \hat{c}_1(g_f)N^{ik\xi}/(1+ik\xi) + o(1)$. Its argument advances at the rate $k\xi$ per unit of $\log N$, which gives~$k$; its modulus gives $|\hat{c}_1(g_f)|$ once $k$ is known; and the de-drifted phase $-\arg W_N + k\xi\log N - \arctan(k\xi)$ tends to $-\arg\hat{c}_1(g_f)$, which is negative on $\{\sigma_k\}$ and positive on $\{J_k\}$ (Corollary~{3.14}). Without~$N$ the modulus alone can fail. Here $A(f) = 2|\hat{c}_1(g)|/\sqrt{1 + k^2\xi^2}$ includes the dilution factor, so it is not $2\exp(-\xi^2\Du^2/2)$, the Gaussian value for the correction factor alone. Within the real-parameter family $\{\sigma_k\}$ the amplitude varies continuously with~$k$, and $A(\sigma_3) < A(\varphi) < A(\sigma_2)$, so some $k_* \in (2, 3)$ has $A(\sigma_{k_*}) = A(\varphi)$; and the raw phase at one~$N$ carries the drift. For the twelve integer-parameter candidates of \S\ref{subsec:recovery_demo} the computed limiting amplitudes are pairwise distinct (the closest pair, $\sigma_6$ and $J_6$, differ by $4.4 \times 10^{-7}$), so the modulus alone identifies them for large enough~$N$, while the phase and $N$ identify them at the tested cutoffs. Section~\ref{subsec:recovery_demo} identifies all twelve functions $\sigma_k$, $J_k$ with $k \leq 6$ from $W_N$ and~$N$.
\end{remark}

The digit fingerprint provides a computable invariant that translates between analytic number theory (zeta and prime zeta values) and combinatorial data (digit frequencies). Reading these invariants back from data is a separate matter. In the twelve-candidate test of \S\ref{subsec:recovery_demo} the significands and~$N$ identify each function, but no inversion works for every~$N$: at $N = 2$, $\sigma_1$ and $J_2$ both give the values $1, 3$, and the first modes of $\sigma_k$ and $J_k$ come arbitrarily close as $k$ grows.

\begin{figure}[t]
\centering
\includegraphics[width=0.85\textwidth]{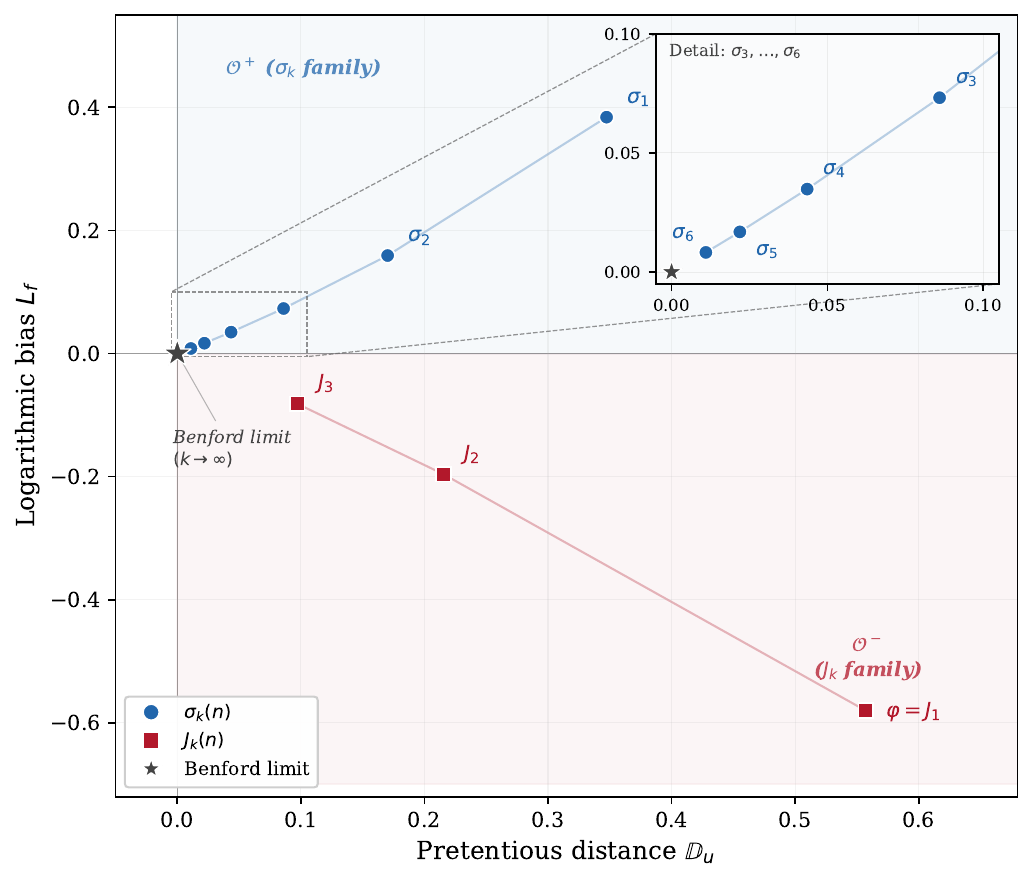}
\caption{Digit fingerprint scatter plot. Each arithmetic function is represented by its invariant pair $(\Du, L_f)$. The $\sigma_k$ family (circles, $L_f > 0$) and the $J_k$ family (squares, $L_f < 0$) occupy distinct half-planes and approach the origin (star) as $k \to \infty$. There the significand law of $f$ itself, with $N \to \infty$ taken first, tends to Benford's; the limit law of the correction factor $g$ tends to a point mass. Within each family, the parameter $k$ is uniquely determined by $\Du$ (Supplement, Theorem~\ref{thm:fingerprint}). Functions with leading constant $c \neq 1$ have $\Du = \infty$ (not shown); Theorem~{B} treats them.}
\label{fig:fingerprint}
\end{figure}

The pretentious distance and logarithmic bias together partition multiplicative functions into distinct regimes. Figure~\ref{fig:fingerprint} displays the digit fingerprint $(\Du, L_f)$ for the $\sigma_k$ and $J_k$ families: each function occupies a unique point, with the two families separated by the sign of $L_f$ and both converging to the Benford origin as $k \to \infty$.

\section{Base dependence and invariant parameters}
\label{sec:base}

The formulas of the main text are written in base~10, and they do depend on the base: the frequency is $\xi_b = 2\pi/\ln b$, and the Euler product $\hat{c}_1^{(b)}(g)$ and the amplitude $A^{(b)}$ change with~$b$. The first mode can vanish in one base and not in another (the example after the theorem). What does not depend on the base is the pretentious distance $\Du(f)$, the sign of the logarithmic bias $L_f$ and the structure of the argument. Hill~\cite{hill1995base} showed that base-invariance characterizes Benford's Law among continuous distributions.

\begin{theorem}[Base dependence]
\label{thm:base}
Let $f: \mathbb{N} \to \mathbb{R}_{>0}$ be multiplicative with correction factor $g(n) = f(n)/n^k$ for some $k \geq 0$ (Definition~{2.1}). For any integer base $b \geq 2$:
\begin{enumerate}[label=(\roman*), nosep]
\item The unbounded pretentious distance $\Du(f)^2 = \sum_p (\log g(p))^2/p$ is independent of $b$.
\item If $\sum_p |\log g(p)|/p < \infty$ and $\hat{c}_1^{(b)}(g) \neq 0$, the correction factor oscillation amplitude in base $b$ is $A^{(b)}(g) = 2|\hat{c}_1^{(b)}(g)|$, which equals $2\exp(-\xi_b^2 \Du^2/2)\,e^{\delta^{(b)}}$, where $\xi_b = 2\pi/\ln b$, $\hat{c}_1^{(b)}$ is the Euler product~\textup{(9)} with $\xi$ replaced by $\xi_b$, and $\delta^{(b)}$ is the correction of Theorem~\ref{thm:amplitude} at that frequency.
\item If $\sum_p |\log g(p)|/p < \infty$, the sign of the logarithmic bias $L_f = \sum_p (\log g(p))/p$, which defines the class $\mathcal{O}^{\pm}$, is base-independent.
\end{enumerate}
\end{theorem}

\begin{proof}
Part (i) follows directly from the definition: $\Du^2 = \sum_p (\log g(p))^2/p$ depends only on the values $g(p) = f(p)/p^k$ at primes, which are pure arithmetic quantities independent of any base representation.

Part (ii) follows from the amplitude formula (Theorem~\ref{thm:amplitude}) applied to the correction factor $g$ with the base-$b$ Benford frequency $\xi_b = 2\pi/\ln b$ replacing $\xi = 2\pi/\ln 10$.

Part (iii) follows similarly: $L_f = \sum_p (\log g(p))/p$ is base-independent, so $\mathrm{sgn}(L_f)$ and hence the phase class are invariant under base change.
\end{proof}

\noindent The nonvanishing hypothesis in~(ii) is needed. For $\varphi$ in base~$4$, $g(2^a) = 1/2$ and $\xi_4\ln(1/2) = -\pi$, so $g(2^a)^{i\xi_4} = -1$ for every $a \geq 1$, the local factor at~$2$ is zero, and $\hat{c}_1^{(4)}(g) = 0$.

\begin{remark}[Heuristic detection scale]
\label{cor:optimal_base}
For detecting oscillatory digit structure in a multiplicative function with $\sum_p |\log g(p)|/p < \infty$ and pretentious distance $\Du$, the Gaussian estimate $2\exp(-\xi_b^2\Du^2/2)$ of $A^{(b)}$ increases monotonically with~$b$, approaching~$2$ as $b \to \infty$; $A^{(b)}$ itself also tends to~$2$, since $\hat{c}_1^{(b)}(g) \to 1$ as $\xi_b \to 0$. For practical detection (balancing amplitude against the coarser digit granularity of larger bases), the characteristic scale $\xi_b \Du \approx 1$ suggests base $b^* \approx \exp(2\pi\Du)$. For $\sigma(n)$ with $\Du \approx 0.35$, this gives $b^* \approx 9$. This is a heuristic scale, not the solution of an optimization problem.
\end{remark}

\section{The criterion of Chandee, Li, Pollack and Singha Roy}
\label{sec:S_clpsr}

Chandee, Li, Pollack and Singha Roy (CLPSR)~\cite{chandee2023benfords} established a criterion for Benford behavior that applies to general positive multiplicative functions: $h$ is a strong Benford sequence if and only if $h(n)^{2\pi i\ell/\ln 10}$ has mean value zero for every nonzero integer~$\ell$. See also Pollack and Singha Roy~\cite{pollack2022dirichlet} for mean-value methods applied to digit distributions, and~\cite{pollack2025mean} for related uniform bounds. The criterion gives a yes/no classification; the formulas of this paper measure the deviation when the answer is no. For positive multiplicative $f$ with polynomial growth of degree $k$ at primes (Definition~{2.1}), the criterion holds if and only if $\Du(f) = \infty$ (Corollary~\ref{cor:clpsr_recovery}). With a leading constant $c \neq 1$ the distance is infinite, yet $f$ may be Benford ($d(n)$, $c = 2$) or not ($c = 10$); Section~{4} and Theorem~{4.1} treat this case. A companion paper~\cite{hyman2026prime} recasts the criterion as the Prime Approximation Condition, a single convergent series over primes, and proves an oscillating digit law for every function that satisfies it. The bridge factorization is its case $f = \sigma_k$.

\begin{theorem}[Weyl--Diaconis criterion; cf.\ CLPSR]
\label{thm:clpsr}
A positive multiplicative function $h$ is a ``strong Benford sequence'' if and only if $h(n)^{2\pi i \ell/\ln 10}$ has mean value zero for all nonzero integers $\ell$ (Weyl's criterion with~\cite[Lemma~2.5]{chandee2023benfords}, as in the proof of~\cite[Thm.~2.3]{chandee2023benfords}).
\end{theorem}

\noindent By Hal\'asz's theorem, this mean-zero condition is equivalent to the criterion that CLPSR state as their Theorems~2.2 and~2.3: $\mathbb{D}(f_\ell, n^{i\tau}; \infty) = \infty$ for all $\tau \in \mathbb{R}$ and all $\ell \neq 0$, where $f_\ell(n) = e^{2\pi i\ell \log_{10}|h(n)|}$ and $\mathbb{D}$ denotes the classical Granville--Soundararajan pretentious distance. The two forms coincide for positive multiplicative functions, which is the setting of this paper.

This criterion provides a yes/no classification. Our framework offers the complementary quantitative perspective: the explicit amplitude and phase formulas predict digit bias without direct computation and provide a diagnostic template for other multiplicative function families.

\begin{corollary}[CLPSR Recovery]
\label{cor:clpsr_recovery}
For positive multiplicative $f$ with polynomial growth of degree $k$ at primes (Definition~{2.1}), the CLPSR strong-Benford criterion (Theorem~\ref{thm:clpsr}) holds if and only if $\Du(f) = \infty$.
\end{corollary}

\begin{proof}
Write $H(p) = \log g(p)$ and, for an integer $\ell \neq 0$, $f_\ell(n) = f(n)^{i\ell\xi} = n^{ik\ell\xi}g(n)^{i\ell\xi}$, a multiplicative function of modulus one. We use Elliott's Theorem~6.2 (Wirsing, Hal\'asz)~\cite[Thm.~6.2]{elliott1979probabilistic}. For real $\tau$ put $\tau' = \tau - k\ell\xi$; then
\[
\sum_p \frac{1 - \mathrm{Re}\,f_\ell(p)p^{-i\tau}}{p} = \sum_p \frac{1 - \cos(\ell\xi H(p) - \tau'\log p)}{p}.
\]
\emph{If $\Du(f) < \infty$, the criterion fails.} Take $\ell \in \{1, 2\}$ and $\tau = k\ell\xi$, so $\tau' = 0$. Since $1 - \cos y \leq y^2/2$, the series is at most $\ell^2\xi^2\Du(f)^2/2 < \infty$, and Theorem~6.2 gives $\sum_{n \leq x}f_\ell(n) = x^{1+i\tau}(1+i\tau)^{-1}\prod_{p \leq x}L_p^{(\ell)} + o(x)$ with $L_p^{(\ell)} = (1 - 1/p)\sum_{a \geq 0}g(p^a)^{i\ell\xi}p^{-a}$. As in the proof of Proposition~\ref{thm:delange_applied}, $|\prod_{p \leq x}L_p^{(\ell)}|$ tends to a limit that vanishes only if $g(2^a)^{i\ell\xi} = -1$ for every $a \geq 1$, and this cannot hold for both $\ell = 1$ and $\ell = 2$. So the mean value of $f_\ell$ is not zero for $\ell = 1$ or $\ell = 2$, and the criterion fails.

\emph{If $\Du(f) = \infty$, the criterion holds.} Fix $\ell \neq 0$. By the second part of Theorem~6.2 it suffices to show that the series diverges for every real~$\tau$. The polynomial-growth hypothesis $f(p) \sim p^k$ gives $H(p) \to 0$, so there is $p_0$ with $|\ell\xi H(p)| \leq \pi/4 < 1$ for $p > p_0$. If $\tau' = 0$, then $1 - \cos y \geq y^2/4$ for $|y| \leq 1$ gives a lower bound $(\ell^2\xi^2/4)\sum_{p > p_0}H(p)^2/p$, which is infinite, because the primes $p \leq p_0$ contribute only a finite amount to $\Du^2$. If $\tau' \neq 0$, take the primes $p > p_0$ with $\cos(\tau'\log p) \leq 0$. For them $\ell\xi H(p) - \tau'\log p$ lies modulo $2\pi$ in $[\pi/4, 7\pi/4]$, so each term is at least $(1 - \cos(\pi/4))/p > 0.29/p$. These primes have divergent reciprocal sum. They include the primes in $(e^{v_j}, e^{v_j + \pi/|\tau'|}]$ with $v_j = (2j + 1/2)\pi/|\tau'|$, and the prime number theorem with the classical error term~\cite{tenenbaum2015introduction} gives $\sum_{e^a < p \leq e^b}1/p = \log(b/a) + O(e^{-c\sqrt{a}})$, while $\sum_j\log(1 + \pi/(|\tau'|v_j)) = \infty$. So the series diverges for every~$\tau$, the mean value of $f_\ell$ is zero for every $\ell \neq 0$, and the criterion holds.
\end{proof}

This classification connects to Delange's classical equidistribution criterion~\cite[\S5]{delange1971quelques}: a real additive function $H$ is uniformly distributed modulo~$1$ if and only if $\sum_p\sin^2\bigl(m\pi[H(p) - t\log p]\bigr)/p = \infty$ for every integer $m \geq 1$ and every real~$t$.

\begin{proposition}[Finite Distance Excludes Benford's Law]
\label{thm:delange_applied}
Let $f$ be positive and multiplicative with finite $\Du(f)$ and correction factor $g(n) = f(n)/n^k$. Then $g(n)$ is not Benford.
\end{proposition}

\begin{proof}
Define the additive function $H(n) = \log_{10} g(n)$. Benford's Law for $g(n)$ means that $H(n)$ is equidistributed modulo~1.

By Weyl's criterion~\cite{weyl1916gleichverteilung} it suffices to find an integer $m \geq 1$ for which $N^{-1}\sum_{n \leq N}e(mH(n))$, with $e(x) = e^{2\pi ix}$, does not tend to zero. The function $e(mH(n)) = g(n)^{im\xi}$ is multiplicative of modulus one, and since $|\sin x| \leq |x|$,
\[
\sum_p \frac{1 - \cos(2\pi mH(p))}{p} = 2\sum_p \frac{\sin^2(\pi mH(p))}{p} \leq 2\pi^2m^2\sum_p \frac{H(p)^2}{p} = \frac{2\pi^2m^2\Du^2}{(\ln 10)^2} < \infty.
\]
By the theorem of Wirsing and Hal\'asz~\cite[Thm.~6.2]{elliott1979probabilistic} with $\tau = 0$, the mean $N^{-1}\sum_{n \leq N}e(mH(n))$ differs by $o(1)$ from the partial Euler product $\prod_{p \leq N}L_p^{(m)}$, where $L_p^{(m)} = (1 - 1/p)\sum_{a \geq 0}e(mH(p^a))p^{-a}$. For $p \geq 3$, $|L_p^{(m)}| \geq (1 - 1/p)(1 - 1/(p-1)) > 0$ and $\log|L_p^{(m)}| = -(1 - \cos(2\pi mH(p)))/p + O(p^{-2})$, so $|\prod_{p \leq N}L_p^{(m)}|$ tends to a limit that vanishes only if $L_2^{(m)} = 0$, that is, only if $e(mH(2^a)) = -1$ for every $a \geq 1$. This cannot hold for both $m = 1$ and $m = 2$, since $e(H(2^a)) = -1$ forces $e(2H(2^a)) = 1$. So the Weyl sum for $m = 1$ or $m = 2$ does not tend to zero, and $g(n)$ is not Benford.
\end{proof}

\noindent For the $\sigma_k$ family, the bridge factorization (Corollary~{3.3}) independently confirms that $\sigma_k(n)$ itself is not Benford, since $A_k > 0$ for all $k \geq 1$.

\noindent The implication $\Du < \infty \Rightarrow$ the correction factor $g$ is not Benford requires no range assumption (Proposition~\ref{thm:delange_applied}); for $f$ itself, the bridge factorization confirms non-Benford behavior when $A(f) > 0$. Both directions use the normalization $f(p) \sim p^k$ with leading constant~$1$. With a constant $c \neq 1$ the distance is infinite, yet $f$ may be Benford ($d(n)$, $c = 2$) or not ($c = 10$). Section~{4} treats this case.

When $0 < \Du < \infty$ and $\sum_p |\log g(p)|/p < \infty$, the first harmonic of the correction factor's significands has amplitude exactly $A(g) = 2|\hat{c}_1(g)|$ (Theorem~\ref{thm:amplitude}); when $\hat{c}_1(g) \neq 0$ and the correction $\delta_f$ of that theorem is small, this is approximately $2\exp(-\xi^2 \Du^2/2)$. A companion paper~\cite{hyman2026prime} recasts the CLPSR criterion as the Prime Approximation Condition (PAC), a single convergent series over primes. It proves an oscillating digit law for every function that satisfies PAC, with Fourier coefficients that are Euler products divided by $1 + i\xi_\ell$. The bridge factorization is its case $f = \sigma_k$. There the deviation of $f$ itself from Benford's Law has size of order $1/k$, not an exponentially small one.

\section{Phase and shape of the oscillation}
\label{sec:S_phase}

\begin{theorem}[Phase Formula]
\label{thm:phase}
Let $f: \mathbb{N} \to \mathbb{R}_{>0}$ be multiplicative with correction factor $g(n) = f(n)/n^k$, $\sum_p |\log g(p)|/p < \infty$ and $\hat{c}_1(g) \neq 0$. The phase $\phi$ defined below, which modulo $2\pi$ is the limiting phase of the first harmonic of the significand distribution of $g(1), g(2), \ldots, g(N)$, satisfies
\begin{equation}
\bigl|\phi + \xi L_f\bigr| \leq \frac{\xi^3 \bar{S}_3}{6} + |\mathrm{Im}(R_E)|,
\label{eq:phase}
\end{equation}
where $L_f = \sum_p \log g(p)/p$ is the logarithmic bias, $\bar{S}_3 = \sum_p |\log g(p)|^3/p$, and $R_E = \sum_p [\log L_p - u_p]$, with $u_p = (g(p)^{i\xi} - 1)/p$, is the complex Euler remainder: it collects the second-order prime-value terms and the prime-power terms of the Euler product for $\hat{c}_1(g)$. The real part $\mathrm{Re}(R_E)$ is the quantity $\delta_E$ appearing in Proposition~\ref{prop:effective_bound}; the imaginary part $\mathrm{Im}(R_E)$ controls the phase error. Both are computable from the convergent Euler product. Here $\phi = -\sum_p \arg L_p$ sums the arguments of the local factors $L_p = (1-1/p)\sum_{a \geq 0} g(p^a)^{i\xi}p^{-a}$ of $\hat{c}_1(g)$; it equals $-\arg\hat{c}_1(g)$ whenever it lies in $[-\pi, \pi)$, as it does for every function in Table~{4}. The phase $\phi$ is independent of $N$.
\end{theorem}

\begin{proof}
From the Euler product logarithm in the proof of Theorem~\ref{thm:amplitude}:
\[
\log \hat{c}_1(g) = \sum_p \frac{e^{i\xi H(p)} - 1}{p} + R_E,
\]
where $R_E = \sum_p[\log L_p - u_p]$ as in the statement. At every prime with $|u_p| < 1$ it collects the absolutely convergent complex-valued prime-power terms ($a \geq 2$) and the higher-order logarithmic corrections $-u_p^2/2 + \cdots$ from the expansion $\log(1+u_p) = u_p - u_p^2/2 + \cdots$; at a prime with $1 + u_p = 0$, possible only at $p = 2$, the term $\log L_2 - u_2$ is kept whole. Taking the imaginary part and using $\mathrm{Im}[e^{ix} - 1] = \sin x = x + O(x^3)$:
\[
\mathrm{Im}\!\left[\sum_p \frac{e^{i\xi H(p)} - 1}{p}\right] = \xi \sum_p \frac{H(p)}{p} + O\!\left(\xi^3 \sum_p \frac{|H(p)|^3}{p}\right) = \xi L_f + O(\xi^3 \bar{S}_3),
\]
where $\bar{S}_3 = \sum_p |H(p)|^3/p \leq \max_p |H(p)| \cdot \Du^2$. The imaginary part of the Euler remainder is computed exactly from the convergent Euler product. No small bound such as $\sum_p p^{-2} = 0.452$ holds in general: for $\varphi$ the prime $p = 2$ alone contributes $-0.471$. Taking imaginary parts, $\sum_p \arg L_p = \xi L_f + \sum_p [\sin(\xi H(p)) - \xi H(p)]/p + \mathrm{Im}(R_E)$, and since $|\sin x - x| \leq |x|^3/6$ the stated inequality follows.
\end{proof}

\begin{corollary}[Phase Approximation for $\sigma_k$]
\label{cor:phase_sigma}
For the $\sigma_k$ family, the discrepancy between the correction-factor phase $\phi_{g_k}$ and its linear approximation $-\xi L_k$ is bounded by the two remainder terms of Theorem~\ref{thm:phase}, $|\phi_{g_k} + \xi L_k| \leq \xi^3 S_3/6 + |\mathrm{Im}(R_E)|$, where the Euler product gives $\mathrm{Im}(R_E) = 0.275$, $0.061$ and $0.013$ for $k = 1, 2, 3$. At $k = 1$ the discrepancy is carried mainly by the Euler remainder term $\mathrm{Im}(R_E)$, the cubic term $\xi^3 S_3/6$ being smaller and of opposite sign (see below). The discrepancy itself, $0.137$, $0.041$ and $0.010$\,rad for $k = 1, 2, 3$, decreases rapidly with $k$.
\end{corollary}

For $\sigma(n)$, $L_\sigma = +0.384$, so the linear prediction $-\xi L_\sigma$ gives $\phi_{g_1} \approx -1.05$\,rad, against $-1.19$\,rad from the convergent Euler product. For $\varphi(n)$, $L_\varphi = -0.580$ gives $\phi_g \approx +1.58$\,rad (Euler product: $+1.56$\,rad). The opposite signs of $L_\sigma$ and $L_\varphi$ explain the approximate phase opposition between $\sigma(n)$ and $\varphi(n)$. The discussion below traces the gap of $0.14$\,rad at $k = 1$ to the Euler remainder, relates the correction-factor phase to the significand phase, and gives an information-theoretic reading of the amplitude.

For $\sigma(n)$: $L_\sigma = +0.384$, giving correction factor phase $\phi_{g_1} \approx -1.05$ rad (theoretical, from $-\xi L_\sigma$). Direct computation of $-\arg \hat{c}_1(g_1)$ from the convergent Euler product gives $\phi_{g_1} \approx -1.19$ rad, a discrepancy of $0.14$ rad. The one-mode approximation $(s\ln 10)^{-1}(1 + A\cos(2\pi\log_{10}s + \phi_N))$ of the significand density has $\phi_N = -\arg W_N = -\arg\hat{c}_1(g_1) - \xi\log N + \arctan\xi + o(1)$ by the bridge factorization (Corollary~{3.3}). With the drift $-\xi\log N$ removed, its fixed part is $\phi_\sigma = \phi_{g_1} + \arctan\xi$: the linear prediction gives $\phi_\sigma \approx +0.17$ rad and the full Euler product $\phi_\sigma \approx +0.03$ rad. In general the full significand phase adds the bridge shift $+\arctan(k\xi)$ to the correction-factor phase $\phi$ of Theorem~\ref{thm:phase}. The significand phase at any fixed~$N$ also carries the drift (Figure~{1}), so only the modulus~$A_k$ and the correction-factor phase~$\phi_{g_k}$ are $N$-independent. The direction of this discrepancy identifies its source. The cubic Taylor remainder from the $\sin(\xi H(p)) - \xi H(p)$ expansion contributes $+0.138$\,rad to $\phi_{g_1}$ (at most $\xi^3 S_3/6 \approx 0.145$, with $\xi^3 S_3 \approx 0.87$), the opposite sign to the observed shift toward more negative phase, so it cannot account for the gap. The discrepancy is instead carried by the Euler remainder $\mathrm{Im}(R_E)$, which contributes $-\mathrm{Im}(R_E) = -0.275$\,rad to $\phi_{g_1}$; the smaller cubic term partially offsets it, leaving the net $0.14$\,rad. By contrast, the amplitude prediction is accurate to $5\%$ because this phase remainder affects only the \emph{phase}, not the magnitude (as noted after Proposition~\ref{prop:effective_bound}). For $k \geq 2$, $\Du$ and the Euler remainder are smaller and the phase discrepancy becomes negligible; at $k = 2$, the linear and full Euler-product phases agree to within $0.05$\,rad.

\begin{remark}[Information-theoretic reading]
\label{rem:spectral}
For a significand density with a single mode of amplitude $A < 1$, the Kullback--Leibler divergence from Benford's Law is $D_{KL} = A^2/4 + O(A^4)$, so about $1/A^2$ independent draws are needed to tell such a distribution from Benford's. Used as a one-mode surrogate for $\sigma_k$, whose limit laws have further modes of comparable order, this gives the detection scale $(1+k^2\xi^2)/(4|\hat{c}_1(g_k)|^2)$, which grows like $1.86\,k^2$. Where the Gaussian approximation holds, $|\hat{c}_1(g)|^{-2} \approx \exp(\xi^2\Du^2)$, so a larger pretentious distance makes the oscillation harder to detect.
\end{remark}

One might ask whether the oscillatory laws belong to the \emph{Generalized Benford Law} (GBL) family, with density $(1-\alpha) s^{-\alpha}/(10^{1-\alpha} - 1)$ on $[1, 10)$, a natural one-parameter generalization (classical Benford corresponds to $\alpha \to 1$). The question concerns the limit laws, since every empirical distribution is atomic. In the variable $u = \log_{10}s$ a GBL density is $q_v(u) = Ce^{v u}$ on $[0, 1)$, with $v = (1-\alpha)\ln 10$ and $C = v/(e^v - 1)$, and we allow any rotation $q_{v,r}(u) = q_v(\{u - r\})$. \emph{Some rotation of the limit law $\nu_f$ of Theorem~{3.8} is a GBL law if and only if $\log_{10}g(p^a) \in \mathbb{Z}$ for every prime power $p^a$; then $\mu_g$ is the point mass at~$0$ and $\nu_f = q_\delta$.} In particular no rotation of $\nu_{\sigma_k}$ or $\nu_{J_k}$ is a GBL law.

If every $\log_{10}g(p^a)$ is an integer, then $g(n)^{i\ell\xi} = 1$ for all $n$ and $\ell$, so $\mu_g = \delta_0$ and $\nu_f = q_\delta$, a GBL law with $v = \delta$. Conversely, $\nu_f = \mu_g * q_\delta$, and the wrapped exponential density grows by the factor $e^\delta$ across $[0, 1)$ and drops by $\delta$ at~$0$, so $q_\delta' = \delta q_\delta - \delta\,\delta_0$ as distributions on $\mathbb{T}$ and $\nu_f' = \delta\nu_f - \delta\mu_g$. In the same way $q_{v,r}' = v q_{v,r} + C(1 - e^v)\delta_r$. If $\nu_f = q_{v,r}$, then
\begin{equation}
\delta\mu_g = (\delta - v)\nu_f + C(e^v - 1)\delta_r.
\label{eq:S_gbl}
\end{equation}
At least one of $\hat{c}_1(g)$ and $\hat{c}_2(g)$ is nonzero (proof of Theorem~{3.8}(d)), so $\nu_f$ is not uniform, which excludes $v = 0$, and $\mu_g$ is a non-uniform limit law modulo~$1$ of the additive function $\log_{10}g(n)$. If $\sum_{g(p) \neq 1}1/p = \infty$, then $\mu_g$ is continuous: such a law is continuous if and only if $\sum_{\|m\log_{10}g(p)\| \neq 0}1/p$ diverges for every $m \geq 1$~\cite[Thm.~8.2]{elliott1979probabilistic}, and since $\log_{10}g(p) \to 0$, all but finitely many primes with $g(p) \neq 1$ enter each of these sums. Then~\eqref{eq:S_gbl} with $v \neq 0$ would give $\mu_g$ an atom at~$r$, which is impossible. If $\sum_{g(p) \neq 1}1/p < \infty$, write $\mu_g$, by the theorem of Erd\H{o}s and Wintner, as the law of $\sum_p\log_{10}g(p^{V_p})$ modulo~$1$ with independent $V_p$ and $\mathbb{P}(V_p = a) = (1 - 1/p)p^{-a}$. By the Borel--Cantelli lemma, almost surely only finitely many $p$ have $V_p \geq 2$ and only finitely many $p$ with $g(p) \neq 1$ have $V_p = 1$; the other terms vanish. So the sum is almost surely a finite sum of values $\log_{10}g(p^a)$, and $\mu_g$ is purely atomic. In~\eqref{eq:S_gbl} the absolutely continuous parts give $(\delta - v)\nu_f = 0$, so $v = \delta$ and $\mu_g = \delta_r$. Then $|\hat{c}_1(g)| = 1$. Each local factor $(1 - 1/p)\sum_{a \geq 0}g(p^a)^{i\xi}p^{-a}$ is an average of unimodular numbers with positive weights that include the value $1$ at $a = 0$, and their product has modulus~$1$. So each factor has modulus~$1$, which forces $g(p^a)^{i\xi} = 1$, that is $\log_{10}g(p^a) \in \mathbb{Z}$, for every $p$ and~$a$.

\begin{figure}[t]
\centering
\includegraphics[width=0.85\textwidth]{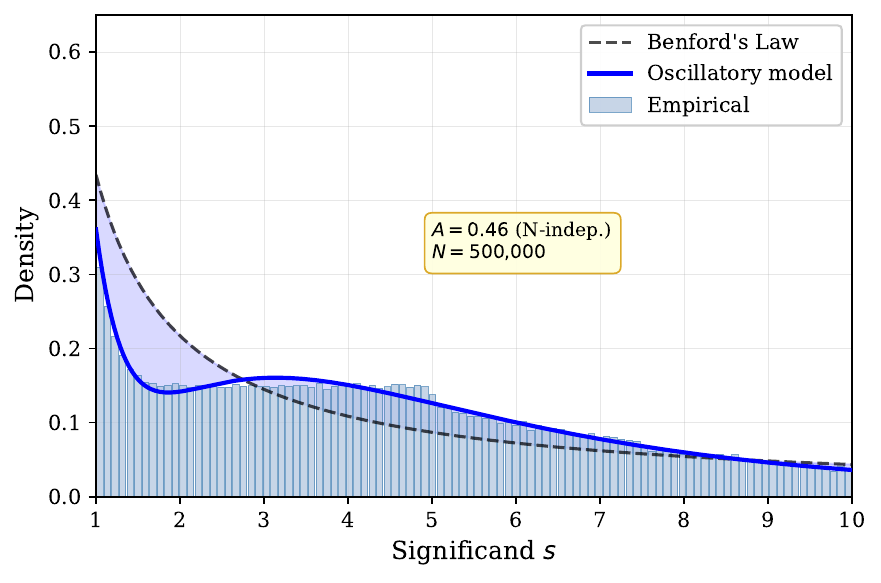}
\caption{The oscillatory significand density of $\sigma(n)$ for $N = 500{,}000$. The Benford prediction $\psi_B(s) = 1/(s\ln 10)$ (dashed) is compared to the one-mode approximation $\psi_\sigma(s) = (1/(s\ln 10))(1 + A\cos(2\pi\log_{10}s + \phi_N))$ with $N$-independent amplitude $A \approx 0.46$ (solid); the shaded region highlights the deviation. The systematic bias (digit~1 at 18.8\% versus the Benford prediction of 30.1\%, with middle digits substantially over-represented) is accounted for by the bridge factorization. The oscillation amplitude $A$ is approximated through the pretentious distance $\Du(\sigma) \approx 0.35$, whose leading term is the prime zeta value $P(3)$, and the theoretical phase by the logarithmic bias $L_\sigma \approx 0.384$ (Theorem~\ref{thm:phase}). The phase $\phi_N$ drifts with $N$ (Figure~{1}), causing individual digit frequencies to oscillate; the amplitude~$A$ is $N$-independent.}
\label{fig:sigma_oscillation}
\end{figure}

\section{The Gaussian approximation of the amplitude}
\label{subsec:gaussian_regime}

The Euler product $\hat{c}_1(g)$ is exact, and for $\sigma_k$ it converges fast. It also has a short approximate form. For $\sigma_k$ the series $\Du(\sigma_k)^2 = P(2k+1) - P(3k+1) + \cdots$ is a sum of prime zeta values, and $2\exp(-\xi^2\Du^2/2)$ approximates $2|\hat{c}_1(g_k)|$ to within $5\%$ for every integer $k \geq 1$ (Proposition~\ref{prop:effective_bound}). This is a computed and certified property of one family, not a general law. The series $\Du(f)^2$ is the second-moment series of the additive function $\log g$ in the theorem of Erd\H{o}s--Wintner (\S{2}), and $\exp(-\xi^2\Du^2/2)$ is the quadratic approximation to $|\hat{c}_1(g)|$ built from the prime values alone. It is not the characteristic function of a law with that variance, because prime powers do not enter $\Du^2$. Theorem~\ref{thm:amplitude} writes $\log|\hat{c}_1(g)|$ exactly as the Gaussian exponent plus a correction. The correction is computable, but it is not small in general.

\begin{theorem}[Amplitude Formula for Correction Factors]
\label{thm:amplitude}
Let $f: \mathbb{N} \to \mathbb{R}_{>0}$ be multiplicative with correction factor $g(n) = f(n)/n^k$ (Definition~{2.1}). If $\sum_p |\log g(p)|/p < \infty$ (which guarantees $\Du(f) < \infty$ and the absolute convergence of the Euler product $\hat{c}_1(g)$; cf.\ Theorem~{3.2}), and if $\hat{c}_1(g) \neq 0$ (by Theorem~{3.2}, unless every $g(2^a)^{i\xi} = -1$), then the first harmonic of the significand distribution of the correction factor sequence $g(1), g(2), \ldots, g(N)$ converges as $N \to \infty$, and its amplitude $A(g) = 2|\hat{c}_1(g)|$ satisfies
\begin{equation}
A(g) = 2\exp\left(-\frac{\xi^2 \Du(f)^2}{2}\right)\exp(\delta_f),
\label{eq:amplitude}
\end{equation}
where $\xi = 2\pi/\ln 10 \approx 2.73$ and the correction $\delta_f = \delta_T + \delta_E$ decomposes into a Taylor remainder
\begin{equation}
0 \leq \delta_T \leq \frac{\xi^4}{24}\,S_4(f), \qquad S_4(f) = \sum_p \frac{(\log g(p))^4}{p},
\label{eq:deltaT_general}
\end{equation}
and an Euler correction $\delta_E$, computable from the absolutely convergent Euler product for $\hat{c}_1(g)$. The Taylor remainder depends only on the prime values $g(p)$. The Euler correction $\delta_E = \delta_N + \delta_P$ has two parts. With $u_p = (g(p)^{i\xi} - 1)/p$, the term $\delta_N = \sum_p[\log|1 + u_p| - \mathrm{Re}\,u_p]$, taken over the primes with $1 + u_p \neq 0$, is the second-order part of the prime-value factors and, for $\sigma_k$ and $J_k$ with real $k \geq 1$, has its largest term at $p = 2$ (Lemma~\ref{lem:S_p2}); $\delta_P$ comes from the prime-power values $g(p^a)$, $a \geq 2$. Since $|u_p| \leq 2/p$, only $p = 2$ can have $1 + u_p = 0$ (for example when $g(2) = \sqrt{10}$); such a prime contributes its whole local term $\log\bigl|\frac{1}{2}\sum_{a \geq 0}g(2^a)^{i\xi}2^{-a}\bigr| - \mathrm{Re}\,u_2$ to $\delta_P$. Neither is a function of~$\Du$: a function with $g(p) = 1$ at every prime has $\Du = 0$ and can still have $\delta_P \neq 0$, and at small primes $\delta_N$ is of the same order as the Gaussian exponent ($0.149$ against $\xi^2\Du^2/2 = 0.449$ for $\sigma$). The amplitude $A(g)$ is independent of~$N$.

For the $\sigma_k$ family (and more generally for any positive multiplicative $f$ satisfying the hypotheses of Theorem~{3.2}), the oscillation amplitude of $f$ itself is reduced by the bridge dilution factor: $A(f) = A(g)/\sqrt{1+k^2\xi^2}$. For linear growth ($k = 1$), $A(f) = A(g)/\sqrt{1+\xi^2}$.
\end{theorem}

\begin{proof}
The amplitude is twice the modulus of the first Fourier coefficient of the limit law $\mu_g$ of $\log_{10}g(n)$ modulo~$1$, which need not have a density (for $f(n) = n^k$ it is a point mass): $A(g) = 2|\hat{c}_1(g)|$.

\textbf{Step 1: Fourier coefficient.} By the Euler product representation:
\[
\hat{c}_1(g) = \prod_p \left(1 + \frac{e^{i\xi H(p)} - 1}{p} + O(1/p^2)\right),
\]
where $H(p) = \log g(p)$.

\textbf{Step 2: Logarithm.} Taking logarithms and separating the prime-power contributions ($a \geq 2$) from the $\log(1 + u) = u - u^2/2 + \cdots$ expansion:
\[
\log \hat{c}_1(g) = \sum_p \frac{e^{i\xi H(p)} - 1}{p} + R,
\]
where $R$ collects the absolutely convergent prime-power terms $\sum_p \sum_{a \geq 2} O(p^{-a})$ and the higher-order logarithmic corrections. Since each summand is $O(p^{-2})$, the remainder $R$ converges absolutely.

\textbf{Step 3: Taylor expansion.} Using $e^{ix} - 1 = ix - x^2/2 + r(x)$ where $\mathrm{Re}(r(x)) = \cos x - 1 + x^2/2 \geq 0$:
\[
\sum_p \frac{e^{i\xi H(p)} - 1}{p} = i\xi \sum_p \frac{H(p)}{p} - \frac{\xi^2}{2}\sum_p \frac{H(p)^2}{p} + \sum_p \frac{r(\xi H(p))}{p}.
\]
The leading terms give $i\xi L_f - \xi^2 \Du^2/2$; the remainder has non-negative real part bounded by $\xi^4 S_4/24$.

\textbf{Step 4: Magnitude.} Taking the real part of the logarithm and applying the cosine remainder bound $\cos x - 1 + x^2/2 \leq x^4/24$:
\[
\log |\hat{c}_1(g)| = -\frac{\xi^2 \Du^2}{2} + \delta_T + \mathrm{Re}(R),
\]
where $0 \leq \delta_T = \sum_p [\cos(\xi H(p)) - 1 + \xi^2 H(p)^2/2]/p \leq \xi^4 S_4/24$ and $\delta_E = \mathrm{Re}(R)$ collects the second-order prime-value terms and the prime-power terms. Setting $\delta_f = \delta_T + \delta_E$ gives $A(g) = 2\exp(-\xi^2 \Du^2/2)\exp(\delta_f)$.
\end{proof}

\begin{lemma}[The prime $2$ dominates $\delta_N$]
\label{lem:S_p2}
For $\sigma_k$ and $J_k$ with real $k \geq 1$, let $T_p = \log|1 + u_p| - \mathrm{Re}\,u_p$ be the term of $\delta_N$ at~$p$ in Theorem~\ref{thm:amplitude}. Then $0 \leq T_p < T_2$ for every odd prime~$p$.
\end{lemma}

\begin{proof}
Put $r = 1/p$, $v_p = \xi|\log g(p)|$ with $g(p) = 1 \pm p^{-k}$, and $x_p = 1 - \cos v_p$. Since $|1 + u_p|^2 = 1 - 2r(1-r)x_p$ and $\mathrm{Re}\,u_p = -rx_p$,
\[
T_p = rx_p + \tfrac{1}{2}\log\bigl(1 - 2r(1-r)x_p\bigr).
\]
With $y = 2r(1-r)x_p$, the bounds $-y - y^2/(2(1-y)) \leq \log(1-y) \leq -y$ give $T_p \leq r^2x_p$, and $T_p \geq 0$ whenever $(1 - r^2)x_p < 1$. At $p = 2$, $T_2/x_2 = \frac{1}{2} + \log(1 - x_2/2)/(2x_2)$, which decreases in $x_2$, as its power series shows. For $\sigma_k$, $v_p \leq \xi\ln(3/2) < \pi/2$, so $0 < x_p < 1$, and $x_p \leq x_2$ because $v_p$ decreases in~$p$. Hence $T_2/x_2 \geq (1 - \ln 2)/2 > 1/9$, while $0 \leq T_p \leq x_p/9 \leq x_2/9$ for odd~$p$. For $J_k$, the function $-\log(1 - u)/u$ increases on $(0, 1)$, so $v_p/v_2 \leq (2/p)^k \leq 2/3$. Also $v_2 \leq \xi\ln 2 < 2$, and since $\sin t/t$ decreases on $(0, 1]$ and $\sin 1 > 4/5$, $\sin(v_p/2)/\sin(v_2/2) \leq (v_p/v_2)/\sin 1 \leq 5/6$. So $x_p/x_2 = \sin^2(v_p/2)/\sin^2(v_2/2) \leq 25/36$. Further $x_2 \leq 1 - \cos(\xi\ln 2) < 4/3$, so $x_p < 1$, $0 \leq T_p \leq x_p/9 \leq (25/324)x_2$, while $T_2/x_2 \geq \frac{1}{2} - \frac{3}{8}\ln 3 > 0.088 > 25/324$.
\end{proof}

\begin{proposition}[Effective Euler Product Bound]
\label{prop:effective_bound}
For $k \geq 1$, the correction factor amplitude satisfies
\begin{equation}
2|\hat{c}_1(g_k)| = 2\exp\!\left(-\frac{\xi^2\Du^2}{2}\right)\exp(\delta_k),
\label{eq:effective_bound}
\end{equation}
where $\delta_k = \delta_T(k) + \delta_E(k)$ decomposes into two explicitly computable components:
\begin{enumerate}[label=(\roman*), nosep]
\item The Taylor component $\delta_T(k) = \sum_p [\cos(\xi H(p)) - 1 + \xi^2 H(p)^2/2]/p$ satisfies
\begin{equation}
0 \leq \delta_T(k) \leq \frac{\xi^4}{24}\,S_4(k), \qquad S_4(k) = \sum_p \frac{(\log(1+p^{-k}))^4}{p}.
\label{eq:deltaT_bound}
\end{equation}
\item The Euler correction $\delta_E(k) = \mathrm{Re}[\log \hat{c}_1(g_k)] + \xi^2\Du^2/2 - \delta_T(k)$ captures the second-order part of the prime-value factors and the prime-power contributions ($\delta_E = \delta_N + \delta_P$, Theorem~\ref{thm:amplitude}) and is computable from the convergent product $\hat{c}_1(g_k) = \prod_p (1-1/p)\sum_{a \geq 0} g_k(p^a)^{i\xi}/p^a$.
\end{enumerate}
The relative error of the Gaussian approximation is $\varepsilon_k = e^{\delta_k} - 1$, and
\begin{equation}
|\varepsilon_k| \leq 0.05 \quad \text{for every integer } k \geq 1, \qquad \varepsilon_k \to 0 \text{ as } k \to \infty.
\label{eq:correction_amplitude_k}
\end{equation}
The bound fails for some non-integer~$k$: at $k = 5/4$, $\varepsilon_k = 0.0579$. Both $\delta_T(k)$ and $\delta_E(k)$ tend to zero as $k \to \infty$; the Taylor component satisfies $\delta_T \geq 0$, while $\delta_E$ is evaluated exactly from the convergent Euler product.
\end{proposition}

\begin{proof}
We decompose the real part of the Euler product logarithm. The key identity is
\begin{equation}
\mathrm{Re}[e^{ix} - 1 - ix + x^2/2] = \cos x - 1 + x^2/2,
\label{eq:cosine_remainder}
\end{equation}
which is non-negative for all $x$ and satisfies $\cos x - 1 + x^2/2 \leq x^4/24$ (for all real $x$: the difference $x^4/24 - (\cos x - 1 + x^2/2)$ is even, vanishes with its first derivative at $x = 0$, and has non-negative second derivative $\cos x - 1 + x^2/2$; for the $\sigma_k$ family $|x| = \xi H(p) \leq \xi\ln(3/2) < 1.11$ in any case). The imaginary counterpart $\mathrm{Im}[e^{ix} - 1 - ix + x^2/2] = \sin x - x = O(x^3)$ affects only the phase.

Taking $x = \xi H(p)$ with $H(p) = \log(1+p^{-k})$ and summing over primes gives $\mathrm{Re}\sum_p(e^{i\xi H(p)} - 1)/p = -\xi^2\Du^2/2 + \delta_T(k)$ with $0 \leq \delta_T(k) \leq (\xi^4/24)\,S_4(k)$. The remaining terms of the Euler product (prime powers $a \geq 2$ and the expansion of $\log(1+u)$) are absorbed into $\delta_E(k)$.

Both components decay as $k \to \infty$: $\delta_T(k) \leq (\xi^4/24)\,S_4(k) \to 0$ because $H(p) = \log(1+p^{-k}) \to 0$ uniformly, and $\delta_E(k) \to 0$ because $g_k(p^a) \to 1$ for all prime powers. For $k=1$, $S_4(1) = \sum_p (\log(1+1/p))^4/p \approx 0.016$ (dominated by $p=2$ contributing $0.014$; verified by explicit summation over $10^6$ primes; see \texttt{make\_tables.py} in the Data and Code Availability statement), giving $\delta_T(1) \leq \xi^4 \cdot 0.016/24 \approx 0.037$. Explicit computation gives $\delta_1 = 0.04711$, so $\varepsilon_1 = 0.04824 < 0.05$. For $k \geq 4$, the correction is below 1\%.

For~\eqref{eq:correction_amplitude_k}: for $k \leq 7$ the Euler products give $\varepsilon_k = 4.82$, $3.62$, $1.17$, $0.33$, $0.09$, $0.02$ and $0.006\%$ (\texttt{make\_tables.py}; the bound $|\varepsilon_k| \leq 0.05$ for $k \leq 7$ is certified by interval arithmetic in \texttt{certify.py}). For $k \geq 5$, the proof of Proposition~{3.11} gives $\log|\hat{c}_1(g_k)| \geq \log(1 - 3.28 \cdot 2^{-(k+1)})$, while $\log|\hat{c}_1(g_k)| \leq 0$ and $\Du(\sigma_k)^2 \leq P(2k+1)$, so $\log(1 - 3.28 \cdot 2^{-(k+1)}) \leq \delta_k \leq \xi^2 P(2k+1)/2$. For $k \geq 8$ this gives $|\varepsilon_k| < 0.007$. Hence $|\varepsilon_k| \leq 0.05$ for every integer $k \geq 1$, and $\varepsilon_k \to 0$. The argument for $k \geq 8$ holds for real~$k$ too, but the interval certification covers only the integers $k \leq 7$.
\end{proof}

\noindent Away from $\sigma_k$ the Gaussian law can fail badly. For $J_2$ its error is $8.4\%$ and for $\varphi$ it is $54\%$ (Table~{4}). The distance $\Du$ alone does not decide the error. Let $g$ be the multiplicative function with $g(p) = 1$ at every prime and $g(p^a) = \sqrt{10}$ for $a \geq 2$. Then $\Du = L_f = 0$, and the Gaussian value is~$2$. But $(\sqrt{10})^{i\xi} = e^{i\pi} = -1$, so each local factor of $\hat{c}_1(g)$ is $(1 - 1/p)\bigl(1 + 1/p - 1/(p(p-1))\bigr) = 1 - 2/p^2$, and $A(g) = 2\prod_p(1 - 2/p^2) \approx 0.645$. In the limit $k \to 0$ of \S{6} the amplitude follows a power law in~$k$, not $\exp(-\xi^2\Du^2/2)$ (Remark~{6.4}).

A different kind of boundary arises not from the framework's scope but from the accuracy of its approximations. Within the oscillatory class, the Gaussian approximation $2\exp(-\xi^2\Du^2/2)$ for the Euler product magnitude $2|\hat{c}_1(g)|$ has a limited regime of accuracy. The prime values contribute
\[
\sum_p \frac{\cos(\xi H(p)) - 1}{p} = -\frac{\xi^2 S_2}{2} + \frac{\xi^4 S_4}{24} - \frac{\xi^6 S_6}{720} + \cdots
\]
to $\log|\hat{c}_1(g)|$, where $H(p) = \log g(p)$ and $S_n = \sum_p (\log g(p))^n / p$ denotes the $n$-th prime moment sum. The Gaussian approximation retains only the $S_2 = \Du^2$ term and discards the Taylor remainder $\delta_T = \xi^4 S_4/24 - \xi^6 S_6/720 + \cdots$. Beyond this first-order prime sum the Euler product adds $\delta_E = \delta_N + \delta_P$ (Theorem~\ref{thm:amplitude}): the second-order part of the prime-value factors and the prime-power part. So $\log|\hat{c}_1(g)| = -\xi^2\Du^2/2 + \delta_T + \delta_N + \delta_P$.

The table lists these terms for representative functions, with the excess of the exact Euler product $|\hat{c}_1(g)|$ over the Gaussian value $\exp(-\xi^2\Du^2/2)$ and over the fourth-order value $\exp(-\xi^2\Du^2/2 + \xi^4S_4/24)$ (\texttt{make\_tables.py}):

\begin{center}
\begin{tabular}{@{}lccccccc@{}}
\toprule
\textbf{Function} & $\Du$ & $S_4$ & $\delta_T$ & $\delta_N$ & $\delta_P$ & Gauss.\ excess & 4th-order excess \\
\midrule
$\sigma_4(n)$ & 0.043 & $<0.001$ & $<0.001$ & $0.003$ & $<0.001$ & 0.3\% & 0.3\% \\
$\sigma_3(n)$ & 0.086 & $<0.001$ & $<0.001$ & $0.013$ & $-0.002$ & 1.2\% & 1.1\% \\
$\sigma_2(n)$ & 0.170 & $0.001$ & $0.003$ & $0.048$ & $-0.015$ & 3.6\% & 3.3\% \\
$\sigma_1(n)$ & 0.347 & $0.016$ & $0.036$ & $0.149$ & $-0.137$ & 4.8\% & 1.0\% \\
\midrule
$J_3(n)$ & 0.097 & $<0.001$ & $<0.001$ & $0.017$ & $<0.001$ & 1.7\% & 1.7\% \\
$J_2(n)$ & 0.215 & $0.003$ & $0.008$ & $0.073$ & $<0.001$ & 8.4\% & 7.6\% \\
$\varphi(n)$ & 0.557 & $0.125$ & $0.258$ & $0.173$ & $<0.001$ & 54.0\% & 15.4\% \\
\bottomrule
\end{tabular}
\end{center}

The fourth-order term recovers most of the Taylor remainder: for $\varphi$, $\delta_T = 0.258$, and the fourth-order excess is $15\%$ against $54\%$ for the Gaussian. It cannot recover $\delta_N$ and $\delta_P$. For the Jordan totients $g(p^a) = g(p)$, so each local factor is exactly $1 + u_p$ and $\delta_P = 0$: the whole of $\delta_E$ is $\delta_N$, which is $0.17$ for $\varphi$ and $0.07$ for $J_2$, mostly from $p = 2$. For $\sigma$ the two parts nearly cancel ($\delta_N = 0.149$, $\delta_P = -0.137$). So $\Du$ alone does not fix the accuracy. $J_2$, with $\Du = 0.215$, is $8.4\%$ off, while $\sigma$, with $\Du = 0.347$, is $4.8\%$ off. Within the $\sigma_k$ family the Gaussian error is at most $4.83\%$ for every integer $k \geq 1$ and at most $1.2\%$ for $k \geq 3$ (Proposition~\ref{prop:effective_bound}). Outside it, the Euler product~\textup{(9)} should be evaluated directly; it converges fast enough that this costs nothing in practice.

\begin{remark}[Approximation Hierarchy]
\label{rem:approx_hierarchy}
Three levels of computation are available: (i)~the Gaussian approximation $2\exp(-\xi^2\Du^2/2)$, which keeps the prime values to second order; (ii)~the first-order prime sum $2\exp(-\xi^2\Du^2/2 + \delta_T)$, whose first correction is the fourth-order term $\xi^4S_4/24$; and (iii)~the exact Euler product, which adds $\delta_N$ from the small primes and $\delta_P$ from prime powers. On the $\sigma_k$ family, for integer~$k$, level~(i) is within $5\%$; off it, $\delta_N$ can dominate. The bridge factorization itself involves no approximation: only the evaluation of $|\hat{c}_1(g)|$ does.
\end{remark}

Beyond the Gaussian regime, where $\Du \to \infty$, the Euler product expansion above no longer converges and the framework requires the regularized analysis of Corollary~{6.2}: the boundary case $d(n)$ ($\Du = \infty$ via $P(1) = \infty$) is recovered as the $\varepsilon \to 0^+$ limit of $\sigma_\varepsilon(n)$, with amplitude vanishing at the explicit power-law rate $\varepsilon^\beta$ with $\beta \approx 1.3152$. The same exponent governs the decay of the first mode of $d(n)$ in~$N$ (Corollary~{5.1}). The Gaussian approximation thus occupies a middle band: above it lies the exact Euler product (still finite); above that lies the regularized regime governed by the prime zeta divergence.

\section{Lemmas and proofs for Section~{5}}
\label{sec:S_proofs}

Throughout this section $\theta = \log_{10}2 = [0; a_1, a_2, \ldots]$, the $q_j$ are its convergent denominators ($q_0 = 1$, $q_1 = 3$, $q_2 = 10$), $K_j = \max(a_1, \ldots, a_j)$, $\|x\|$ is the distance from $x$ to the nearest integer, $e(x) = e^{2\pi ix}$ and $\mathcal{L} = \log\log N$. For integers $h \geq 1$ and $k \geq 0$ put
\[
z_h = 2^{ih\xi} = e(h\theta), \qquad \beta_h = 1 - \mathrm{Re}\,z_h = 2\sin^2(\pi\|h\theta\|), \qquad t_h = kh\xi,
\]
\[
G_h = \prod_p\Bigl(1 - \frac{1}{p}\Bigr)^{z_h}\sum_{a \geq 0}\frac{(a+1)^{ih\xi}}{p^a}, \qquad c_h = \frac{G_h}{\Gamma(z_h)},
\]
so that $G_h$ is the constant $G_\ell$ of Corollary~{5.1} at $\ell = h$. Since $2x \leq \sin(\pi x) \leq \pi x$ on $[0, 1/2]$, we have $8\|h\theta\|^2 \leq \beta_h \leq 2\pi^2\|h\theta\|^2$. For a finite sequence $(x_n)_{n \leq N}$ in $[0,1)$, $D_N$ is the extreme discrepancy $\sup_I |N^{-1}\#\{n : x_n \in I\} - |I||$ over subintervals $I \subseteq [0,1)$, and $W_h = N^{-1}\sum_{n \leq N}e(hx_n)$. For $x_n = \{\log_{10}(n^kd(n))\}$ we have $e(hx_n) = (n^kd(n))^{ih\xi}$, and we write $W_h^{(k)}(N)$ for $W_h$. The numerical inequalities of this section are certified by interval arithmetic in \texttt{cert\_s7.py}, which is in the repository named in the Data and Code Availability statement of the main text (\S\ref{sec:S_certs}).

\subsection{Four lemmas}

\begin{lemma}[Erd\H{o}s--Tur\'an]
\label{lem:S_ET}
For every finite sequence in $[0,1)$ and every integer $H \geq 1$,
\[
D_N \leq \frac{6}{H+1} + \frac{4}{\pi}\sum_{h \leq H}\frac{|W_h|}{h}.
\]
\end{lemma}

\begin{proof}
Kuipers and Niederreiter~\cite[Ch.~2, Thm.~2.5]{kuipers1974uniform} give the bound with $1/h - 1/(H+1)$ in place of $1/h$; the stated form is weaker.
\end{proof}

\begin{lemma}[One mode]
\label{lem:S_onemode}
For every finite sequence in $[0,1)$ and every integer $h \geq 1$, $|W_h| \leq 2hD_N$.
\end{lemma}

\begin{proof}
Let $F(x) = N^{-1}\#\{n : x_n \leq x\}$ and $R(x) = F(x) - x$ on $[0,1]$. For $0 \leq x < y \leq 1$, $R(y) - R(x)$ is the local discrepancy of $(x,y]$, so $\sup R - \inf R \leq D_N$, and there is a constant $m$ with $|R - m| \leq D_N/2$. For a $C^1$ function $\varphi$ with $\varphi(0) = \varphi(1)$, writing $\varphi(x_n) = \varphi(1) - \int_{x_n}^1\varphi'$ gives
\[
\frac{1}{N}\sum_{n \leq N}\varphi(x_n) - \int_0^1\varphi = -\int_0^1\varphi'(x)\bigl(R(x) - m\bigr)\,dx,
\]
since $\int_0^1\varphi' = 0$. Choose $\psi$ with $|W_h| = \mathrm{Re}(e^{-i\psi}W_h)$ and take $\varphi(x) = \cos(2\pi hx - \psi)$, so that $\int_0^1\varphi = 0$. Then $|W_h| \leq 2\pi h(D_N/2)\int_0^1|\sin(2\pi hx - \psi)|\,dx = 2hD_N$.
\end{proof}

\noindent Lemma~\ref{lem:S_onemode} improves the factor $\pi$ used after Proposition~{5.2} to~$2$.

\begin{lemma}[Euler-product constants]
\label{lem:S_G}
\begin{enumerate}[label=(\alph*), nosep]
\item For all $h \geq 1$, $|G_h| \leq 3.91$. For $|z| = 1$, $|1/\Gamma(z)| \leq e^{\gamma + \pi^2/12} < 4.06$. Hence $|c_h| \leq C_c := 15.9$.
\item If $\beta_h \leq 1/2$, then $|G_h| \geq \Pi_2 := \prod_p(1 - 2/p^2) > 0.3226$ and $|1/\Gamma(z_h)| \geq 1/\Gamma(1 - \beta_h) \geq 1/\sqrt{\pi}$.
\end{enumerate}
\end{lemma}

\begin{proof}
Write $z = z_h = r + iy$, so $|z| = 1$ and $r = 1 - \beta_h$. The local factor of $G_h$ is $E_p = (1 - 1/p)^zS_p$ with $S_p = 1 + z/p + T_p$ and $T_p = \sum_{a \geq 2}(a+1)^{ih\xi}p^{-a}$, so $|T_p| \leq 1/(p(p-1))$ and $|(1 - 1/p)^z| = (1 - 1/p)^r$.

(a) We have $|E_p| \leq A_p + B_p$ with $A_p = (1 - 1/p)^r(1 + 2r/p + p^{-2})^{1/2}$ and $B_p = (1 - 1/p)^r/(p(p-1)) \leq 1/(p-1)^2$. For $|r| \leq 1$, $r\log(1 - 1/p) \leq -r/p + 1/(2p(p-1))$ and $\frac{1}{2}\log(1 + 2r/p + p^{-2}) \leq r/p + 1/(2p^2)$, so $A_p \leq e^{1/(p(p-1))}$ and $|E_p| \leq \exp\bigl(1/(p(p-1)) + 1/(p-1)^2\bigr)$. Over $p \geq 3$ the exponents sum to less than $0.27316 + 0.37507$, and the product of these bounds is below $1.9122$. For $p = 2$, $|E_2| \leq 2^{-r}\bigl((5/4 + r)^{1/2} + 1/2\bigr) \leq 2.0413$ for $r \in [-1, 1]$. Hence $|G_h| \leq 3.91$. The Weierstrass product $1/\Gamma(z) = ze^{\gamma z}\prod_{n \geq 1}(1 + z/n)e^{-z/n}$ and $|1 + z/n|e^{-r/n} \leq e^{1/(2n^2)}$, which follows from $|1 + z/n|^2 = 1 + 2r/n + n^{-2}$, give $|1/\Gamma(z)| \leq e^{\gamma r + \pi^2/12} \leq e^{\gamma + \pi^2/12}$.

(b) Now $r \in [1/2, 1]$, and $|E_p| \geq (1 - 1/p)^r\bigl(1 + r/p - 1/(p(p-1))\bigr) =: \phi_p(r)$. For $p \geq 3$,
\[
\frac{d}{dr}\log\phi_p(r) = \log\Bigl(1 - \frac{1}{p}\Bigr) + \frac{1}{p + r - 1/(p-1)} \leq \log\Bigl(1 - \frac{1}{p}\Bigr) + \frac{1}{p} < 0,
\]
because $r \geq 1/2 \geq 1/(p-1)$, so $\phi_p(r) \geq \phi_p(1) = 1 - 2/p^2$. For $p = 2$, $\phi_2(r) = 2^{-r}(1+r)/2$ decreases on $[1/2, 1]$, so $\phi_2(r) \geq 1/2 = 1 - 2/2^2$. Hence $|G_h| \geq \Pi_2$. Finally $|\Gamma(z)| \leq \Gamma(r)$ for $r > 0$, and $\Gamma(r) \leq \Gamma(1/2) = \sqrt{\pi}$ on $[1/2, 1]$.
\end{proof}

\begin{lemma}[Uniform modes]
\label{lem:S_modes}
There is an absolute constant $C_3$ such that for all integers $h \geq 1$ and $k \geq 0$ and all $N \geq 16$,
\[
W_h^{(k)}(N) = \frac{c_h(\log N)^{z_h - 1}N^{it_h}}{1 + it_h} + \mathcal{R}_h(N), \qquad |\mathcal{R}_h(N)| \leq C_3(1 + t_h)\frac{\mathcal{L}}{\log N}.
\]
\end{lemma}

\begin{proof}
Fix $h$, and let $g(n) = d(n)^{ih\xi}$, $z = z_h$, $t = t_h$ and $T(u) = \sum_{n \leq u}g(n)$. The function $g$ is multiplicative with $|g| = 1 = \tau_1$, and $g(p) = z$ at every prime, so $\sum_{p \leq x}g(p)\log p = z\sum_{p \leq x}\log p = zx + O(x/\log x)$ with the implied constant of the prime number theorem, the same for every~$h$. Theorem~1 of Granville and Koukoulopoulos~\cite{granville2019beyond}, applied with their $k = 1$, their exponent equal to~$z$, and $A = 1$, so that only the term $j = 0$ occurs, gives
\[
T(u) = c_hu(\log u)^{z-1} + E(u), \qquad |E(u)| \leq C_{\mathrm{GK}}\frac{u\log\log u}{\log u} \qquad (u \geq 16).
\]
Its main coefficient is $\prod_p(1 - 1/p)^z\sum_{a \geq 0}g(p^a)p^{-a} = G_h$, and $C_{\mathrm{GK}}$ depends only on their $k = 1$, on $A = 1$ and on the constant in the prime number theorem, hence not on~$h$. So every parameter of their theorem is fixed in~$h$: their $k = 1$, $A = 1$, $\tau_1 = 1$ and the constant of the prime number theorem. Only the exponent $z_h = 2^{ih\xi} = e(h\theta)$ varies, and $|z_h| = 1$. %
The implied constants in~\cite[Thm.~1]{granville2019beyond} depend on their $k$, on~$A$ and on the implied constant in their hypothesis on $\sum_{p \leq x}g(p)\log p$, but not on the exponent~$z$. For $k = 0$ this is the lemma. For $k \geq 1$, partial summation gives
\[
\sum_{n \leq N}g(n)n^{it} = \sum_{n \leq 16}g(n)n^{it} + N^{it}T(N) - 16^{it}T(16) - it\int_{16}^NT(u)u^{it-1}\,du.
\]
Insert $T = c_hu(\log u)^{z-1} + E$. One integration by parts,
\[
\int_{16}^N(\log u)^{z-1}u^{it}\,du = \Bigl[\frac{(\log u)^{z-1}u^{1+it}}{1 + it}\Bigr]_{16}^N - \frac{z-1}{1+it}\int_{16}^N(\log u)^{z-2}u^{it}\,du,
\]
turns the main part into $c_hN^{1+it}(\log N)^{z-1}/(1+it)$, a boundary term at $u = 16$ of modulus at most $16|c_h|$, and the term $c_h\frac{it(z-1)}{1+it}\int_{16}^N(\log u)^{z-2}u^{it}\,du$ of modulus at most $2|c_h|\int_{16}^Ndu/\log u \leq 6|c_h|N/\log N$, because $\mathrm{Re}\,z \leq 1$ and $|z - 1| \leq 2$. The part from $E$ is at most $C_{\mathrm{GK}}(N\mathcal{L}/\log N + 16 + 3tN\mathcal{L}/\log N)$, by $\int_{16}^N\log\log u\,du/\log u \leq 3N\mathcal{L}/\log N$, and the initial sum is at most~$16$. Dividing by $N$ and using $16/N \leq 3\mathcal{L}/\log N$ for $N \geq 16$ proves the lemma with $C_3 = 9C_c + 4C_{\mathrm{GK}} + 3$. The three inequalities used here, $\int_{16}^N du/\log u \leq 3N/\log N$, $\int_{16}^N\log\log u\,du/\log u \leq 3N\mathcal{L}/\log N$ and $16\log N \leq 3N\mathcal{L}$, hold at $N = 16$, and for $N \geq 16$ the derivative of each right side is at least that of its left side, since $\log N > 2$ there.
\end{proof}

\noindent Lemma~\ref{lem:S_modes} with $k = 0$ is Corollary~{5.1} with a remainder uniform in~$\ell$. Tenenbaum's form of the Selberg--Delange method~\cite[Thm.~II.5.2]{tenenbaum2015introduction}, uniform for $|z| \leq 1$, gives the same with the smaller remainder $O((\log N)^{\mathrm{Re}\,z_h - 2})$; the bound above suffices.

\subsection{The divisor function}

\noindent The proof of Proposition~{5.3} is in the main text. It uses the mode bound~\textup{(12)}, the Diophantine sum of Lemma~{5.4} and the general bound~\textup{(13)}, in which $\mathcal{R}_N = (4C_3/\pi)(1 + \log(1 + 3\sqrt{\mathcal{L}}))\mathcal{L}/\log N = o(\mathcal{L}^{-1/2})$.

\noindent The partial quotients $a_1, \ldots, a_{40}$ of $\log_{10}2$ are 3, 3, 9, 2, 2, 4, 6, 2, 1, 1, 3, 1, 18, 1, 6, 1, 2, 1, 1, 4, 1, 42, 6, 1, 4, 2, 3, 1, 2, 6, 1, 3, 4, 1, 8, 1, 4, 1, 2, 2 (\texttt{cert\_s7.py}). So $K_j \leq 9$ for $j \leq 12$, and for $N \geq N_0$ part~(i) gives $D_N \leq 1210/q_j$ whenever $3 \leq (\log\log N)^{1/2} < q_{13} = 6\,107\,016$.

\begin{proof}[Proof of Corollary~{5.5}]
Matveev's Corollary~2.3~\cite{matveev2000explicit}, with $n = 2$, $D = 1$, $\varkappa = 1$, $\alpha_1 = 2$, $\alpha_2 = 10$, $A_1 = \ln 2$, $A_2 = \ln 10$ and $B^* = \max(|b_1|, |b_2|)$, gives for every nonzero $\Lambda = b_1\ln 2 + b_2\ln 10$ with integers $b_j$
\[
\log|\Lambda| > -C_1(2)\ln 2\,\ln 10\,\log(eB^*), \qquad C_1(2) = \min\{e \cdot 30^5 \cdot 2^{3.5},\ 2^{32}\} < 7.48 \times 10^8,
\]
so $\log|\Lambda| > -C(1 + \log B^*)$ with $C < 1.1937 \times 10^9$. For $q \geq 1$ let $p$ be the integer nearest to $q\theta$. Then $0 \leq p \leq q$, $\Lambda = q\ln 2 - p\ln 10 \neq 0$ because $\theta$ is irrational, and $\|q\theta\| = |\Lambda|/\ln 10$. For $q \geq 3$, $1 + \log q \leq 2\log q$, so $\|q\theta\| > q^{-2C}/\ln 10 > q^{-2C-1} \geq q^{-\mu}$ with $\mu = 2.4 \times 10^9$. For $q = 1, 2$, $\|q\theta\| \geq 0.301$. Hence $\|h\theta\| \geq 0.3\,h^{-\mu}$ for all $h \geq 1$.

Let $X = (0.3\sqrt{8\mathcal{L}})^{1/\mu}$ and $H = \lfloor X\rfloor$, so $H \geq 1$ and $H \geq X/2$ once $\mathcal{L} \geq 1.39$. For $1 \leq h \leq H$ we have $\|h\theta\| \geq c/h$ with $c = 0.3\,H^{1-\mu} \leq 0.3$. Then $M_* = c\sqrt{8\mathcal{L}} = H^{1-\mu}X^\mu \geq H$, so the indicator in~\textup{(13)} vanishes and
\[
D_N \leq \frac{6}{H+1} + \frac{20.3 \cdot 11.2}{M_*} + \mathcal{R}_N \leq \frac{234}{H} + \mathcal{R}_N \leq \frac{468}{X} + \mathcal{R}_N.
\]
Since $1/X = (0.3\sqrt{8})^{-1/\mu}\mathcal{L}^{-1/(2\mu)} < 1.001\,\mathcal{L}^{-\gamma_0}$ and $\mathcal{R}_N = o(\mathcal{L}^{-1/2})$, $D_N \leq 470\,\mathcal{L}^{-\gamma_0}$ for $N \geq N_0$. If instead $\|h\theta\| \geq c'h^{-\mu'}$ for all $h \geq 1$, the same argument with $X = (c'\sqrt{8\mathcal{L}})^{1/\mu'}$ gives $D_N \ll \mathcal{L}^{-1/(2\mu')}$. Taking $\mu' = \mu_0 - 1 + \varepsilon$ gives the remark after the corollary. This proves part~(i).

\emph{Part~(ii).} Luchin, Salikhov and Zolotukhina~\cite[Thm.~1]{luchin2019estimates} prove that there is $H_0$ such that $|b_0 + b_1\ln 2 + b_2\ln 3 + b_3\ln 5| > H^{-14.5640221}$ for all integers $b_0, b_1, b_2, b_3$ with $H = \max_{1 \leq i \leq 3}|b_i| \geq H_0$. For $q \geq 1$ and $p$ the integer nearest $q\theta$, take $(b_0, b_1, b_2, b_3) = (0, q - p, 0, -p)$. Then $b_1\ln 2 + b_3\ln 5 = q\ln 2 - p\ln 10 = \Lambda$, and $q/2 \leq H \leq q$ because $0 \leq p \leq q$. Hence $\|q\theta\| = |\Lambda|/\ln 10 \geq q^{-14.5640221}/\ln 10$ once $q \geq 2H_0$, and since $\theta$ is irrational there is $c \in (0, 0.3]$ with $\|h\theta\| \geq c\,h^{-14.5640221}$ for all $h \geq 1$. The argument above with $\mu' = 14.5640221$ gives $D_N \ll \mathcal{L}^{-1/(2\mu')}$, which is part~(ii).
\end{proof}

\subsection{The functions $n^k d(n)$}

\begin{lemma}[Diophantine sum, second form]
\label{lem:S_dioph2}
If $\|h\theta\| \geq c_0/h$ for all $h \geq 1$, then for every $\mathcal{L} > 0$
\[
S(\mathcal{L}) := \sum_{h \geq 1}\frac{e^{-\beta_h\mathcal{L}}}{h^2} \leq \frac{7.96}{c_0^2\mathcal{L}}.
\]
\end{lemma}

\begin{proof}
Use the blocks $B_X = [X, 2X)$, $X = 2^i$. For $h \in B_X$, $\|h\theta\| \geq c_0/h > \delta_0 := c_0/(2X)$. Sort the $h \in B_X$ into shells $\|h\theta\| \in [2^j\delta_0, 2^{j+1}\delta_0)$, $j \geq 0$. If $h < h'$ lie in shell~$j$, then $\|(h' - h)\theta\| < 2^{j+2}\delta_0$ and $h' - h < X$, so the hypothesis gives $h' - h > c_0/(2^{j+2}\delta_0) = 2^{-j-1}X$; shell~$j$ therefore holds at most $1 + 2^{j+1} \leq 3 \cdot 2^j$ integers. Each has $e^{-\beta_h\mathcal{L}} \leq e^{-8\mathcal{L}\|h\theta\|^2} \leq e^{-a4^j}$ with $a = 8\mathcal{L}\delta_0^2$, so
\[
T(X) := \sum_{h \in B_X}e^{-\beta_h\mathcal{L}} \leq 3\sum_{j \geq 0}2^je^{-a4^j}.
\]
If $a \geq 1$, this is at most $3e^{-a}(1 + 2e^{-3} + 4e^{-15} + \cdots) < 3.3e^{-a}$. If $a < 1$, it equals $3a^{-1/2}\sum_jy_je^{-y_j^2}$ with $y_j = \sqrt{a}\,2^j$, which is at most $3K_1a^{-1/2}$ with $K_1 = \sup_{y > 0}\sum_{j \in \mathbb{Z}}2^jye^{-(2^jy)^2} \leq 2 + 0.41$: the terms with $2^jy \leq 1$ sum to at most~$2$, and the others to at most $\sum_{j \geq 0}2^je^{-4^j} < 0.41$. Put $Y = (8\mathcal{L}c_0^2)^{1/2}$, so $a = (Y/(2X))^2$. On $B_X$, $1/h^2 \leq 1/X^2$. The blocks with $a \geq 1$ contribute at most $\sum 3.3e^{-a}/X^2 = (13.2/Y^2)\sum ae^{-a}$, and since these values of $a$ form a geometric sequence of ratio~$4$ in $[1, \infty)$, $\sum ae^{-a} \leq e^{-1} + 4e^{-4} + 16e^{-16} + \cdots < 0.4412$; this gives at most $5.83/Y^2$. The blocks with $a < 1$, that is $X > Y/2$, contribute at most $\sum 3K_1(2X/Y)/X^2 = (6K_1/Y)\sum X^{-1} \leq 24K_1/Y^2$. Hence $S(\mathcal{L}) \leq (5.83 + 24 \cdot 2.41)/Y^2 < 7.96/(c_0^2\mathcal{L})$.
\end{proof}

\begin{proof}[Proof of Proposition~{5.6}]
Write $D_N$ for $D_N^{(k)}$, and assume $\mathcal{L} \geq 1$.

\emph{Lower bound.} Let $q$ be the largest convergent denominator of $\theta$ with $q \leq 2\pi\sqrt{\mathcal{L}}$, and $q'$ the next one. Then $\|q\theta\| < 1/q' < 1/(2\pi\sqrt{\mathcal{L}})$, so $\beta_q < 1/(2\mathcal{L}) \leq 1/2$ and $e^{-\beta_q\mathcal{L}} > e^{-1/2}$. With $t = kq\xi \geq \xi$, $|1 + it| \leq t\sqrt{1 + \xi^{-2}} < 2.9063\,kq$. Lemmas~\ref{lem:S_G}(b) and~\ref{lem:S_modes} give
\[
|W_q^{(k)}| \geq \frac{\Pi_2 e^{-1/2}}{\sqrt{\pi}\cdot 2.9063\,kq} - C_3(1 + t)\frac{\mathcal{L}}{\log N}.
\]
Since $1 + t \leq 1 + 2\pi\xi k\sqrt{\mathcal{L}} < 18.2\,k\sqrt{\mathcal{L}}$ and $2.9063\,kq \leq 18.3\,k\sqrt{\mathcal{L}}$, the error is at most $6\%$ of the main term once $\log N \geq K_Ak^2\mathcal{L}^2$, with $K_A = 334\sqrt{\pi}e^{1/2}C_3/(0.06\,\Pi_2)$; this holds for $N \geq N_0(k)$. Lemma~\ref{lem:S_onemode} then gives
\[
D_N \geq \frac{|W_q^{(k)}|}{2q} \geq \frac{0.94\,\Pi_2 e^{-1/2}}{2\sqrt{\pi}\cdot 2.9063\,kq^2} > \frac{0.0178}{kq^2} \geq \frac{4.5 \times 10^{-4}}{k\mathcal{L}},
\]
by $q^2 \leq 4\pi^2\mathcal{L}$. As $N \to \infty$, $\beta_q \to 0$, so $1/|\Gamma(z_q)| \geq 1/\Gamma(1 - \beta_q) \to 1$, and the error ratio tends to~$0$. The factor $e^{-1/2}$ stays, because $\beta_q\mathcal{L} < 1/2$ holds for every~$N$ but $\beta_q\mathcal{L}$ need not tend to~$0$. Hence $\liminf_Nk\mathcal{L}D_N \geq \Pi_2 e^{-1/2}/(2 \cdot 2.9063 \cdot 4\pi^2) > 8.5 \times 10^{-4}$.

\emph{Converse.} Suppose the partial quotients are unbounded, and take $j$ along a sequence with $a_{j+1} \to \infty$. Put $X_j = q_{j+1}^2/(16\pi^2)$ and $N_j = \lfloor\exp(\exp X_j)\rfloor$. Then $\mathcal{L}_j = \log\log N_j \leq X_j$ and $\mathcal{L}_j = X_j + o(1)$, so eventually $\mathcal{L}_j \geq X_j/2$ and $N_j \geq N_0(k)$. Now $2\pi\sqrt{\mathcal{L}_j} \leq q_{j+1}/2 < q_{j+1}$, and $2\pi\sqrt{\mathcal{L}_j} \geq q_{j+1}/(2\sqrt{2}) \geq q_j$ once $a_{j+1} \geq 3$, because $q_{j+1} \geq a_{j+1}q_j$. So the convergent denominator $q$ of the lower bound is $q_j$, and
\[
k\mathcal{L}_jD_{N_j} > \frac{0.0178\,\mathcal{L}_j}{q_j^2} \geq \frac{0.0178}{32\pi^2}\Bigl(\frac{q_{j+1}}{q_j}\Bigr)^2 \geq \frac{0.0178\,a_{j+1}^2}{32\pi^2},
\]
which is unbounded. If the partial quotients are bounded, the upper bound below gives $k\mathcal{L}D_N \leq 61(M+2)^2$ for $N \geq N_0'(k)$, and $k\mathcal{L}D_N \leq k\log\log N_0'(k)$ for $16 \leq N < N_0'(k)$.

\emph{Upper bound.} Lemmas~\ref{lem:S_ET}, \ref{lem:S_G}(a) and~\ref{lem:S_modes}, with $|1 + it_h| \geq kh\xi$ and $\sum_{h \leq H}(1 + kh\xi)/h \leq (2 + k\xi)H$, give for every $H \geq 1$
\[
D_N \leq \frac{6}{H+1} + \frac{4C_c}{\pi k\xi}S(\mathcal{L}) + \frac{4C_3}{\pi}(2 + k\xi)H\frac{\mathcal{L}}{\log N}.
\]
The factor $1/(1 + it_h)$ from partial summation is what makes the mode sum converge like $\sum h^{-2}$. If every partial quotient is at most~$M$, the continued-fraction step in the proof of Proposition~{5.3} gives the hypothesis of Lemma~\ref{lem:S_dioph2} with $c_0 = 1/(M+2)$, and the middle term is at most $(4C_c/(\pi\xi)) \cdot 7.96(M+2)^2/(k\mathcal{L}) < 60(M+2)^2/(k\mathcal{L})$. With $H = \lceil(\log N)^{1/2}\rceil$ the other two terms are $O(k\mathcal{L}(\log N)^{-1/2})$, which is at most $1/(k\mathcal{L})$ for $N \geq N_0'(k)$. So $D_N \leq (60(M+2)^2 + 1)/(k\mathcal{L}) \leq 61(M+2)^2/(k\mathcal{L})$.
\end{proof}

\noindent The constants are far from the computed values. At $N = 10^6$, $k\mathcal{L}D_N^{(k)}$ is about $0.058$ for $k = 1, 2$, and $\sqrt{\mathcal{L}}D_N$ is about $0.37$ for $d(n)$; neither value tests the asymptotic order, since $\beta_{10} = 0.0021$ and the mode $\ell = 10$ begins to decay only when $\mathcal{L}$ is of order~$500$.

\subsection{Functions with a constant prime value}
\label{subsec:S_constant_prime}

\begin{proof}[Proof of Theorem~{5.10}]
Write $\theta$ for $\theta_c$, put $z_h = c^{ih\xi} = e(h\theta)$, and let
\[
G_h = \prod_p\Bigl(1 - \frac{1}{p}\Bigr)^{z_h}\sum_{a \geq 0}\frac{F(p^a)^{ih\xi}}{p^a}, \qquad c_h = \frac{G_h}{\Gamma(z_h)}.
\]
 The arguments of \S{5} and of this section use $d(n)$ only through three facts, and each holds for~$F$: (1)~$F(p)^{ih\xi} = z_h$ at every prime~$p$; (2)~$|F(p^a)^{ih\xi}| = 1$ for every prime power; (3)~all squarefree $n$ with $\omega(n) = j$ share the value $F(n) = c^j$. The proof of Lemma~\ref{lem:S_G} uses~(1), through $S_p = 1 + z_h/p + T_p$, and~(2), through $|T_p| \leq 1/(p(p-1))$, so the lemma holds for these $G_h$ and $c_h$. In Lemma~\ref{lem:S_modes}, fact~(1) gives $\sum_{p \leq x}F(p)^{ih\xi}\log p = z_h\sum_{p \leq x}\log p$, so the hypothesis of~\cite[Thm.~1]{granville2019beyond} holds with the constant of the prime number theorem, and~(2) gives $|F^{ih\xi}| \leq \tau_1$; the lemma holds with the same~$C_3$. Proposition~{5.2} holds verbatim by~(3). Lemmas~{5.4}, {5.7} and~\ref{lem:S_dioph2} and the continued-fraction step concern $\theta$ alone. Hence the proofs of Propositions~{5.3} and~{5.6} and of Theorem~{C} hold with $\theta = \theta_c$. Only explicit constants that use the partial quotients of $\log_{10}2$ change (the factor $110$ in Proposition~{5.3}(i) uses $a_1 = 3$), and none enters the statement. The denominators $q_j$ and the distances $\|h\theta\|$ do not change when $\theta$ is replaced by $\theta + 1$ or by $-\theta$, so we may use the fractional part of~$\theta$. If $w_c = \infty$, the lower-bound half of the proof of Theorem~{C}, run along denominators with $\log q_{j+1}/\log q_j \to \infty$, shows that no $\gamma > 0$ is admissible, so both suprema are $0 = 1/w_c$. This proves parts~(i) and~(iii).

(ii) If $\inf_h h^\nu\|h\theta\| > 0$, the upper-bound arguments in the proof of Theorem~{C}, run with this~$\nu$, give $D_N(F) \ll \mathcal{L}^{-1/(2\nu)}$ and $D_N(n^kF) \ll_k \mathcal{L}^{-1/\nu}$. Conversely, suppose that $h_i^\nu\|h_i\theta\| \to 0$ along a sequence $h_i$. Since $\|h\theta\| > 0$ for every $h$, $h_i \to \infty$. Let $q$ be the largest convergent denominator with $q \leq h_i$, and $q'$ the next one. By the best-approximation property $\|q\theta\| \leq \|h_i\theta\|$, so $q^\nu\|q\theta\| \to 0$ as $i \to \infty$, and $q \to \infty$. Since $\|q\theta\| > 1/(2q')$, the ratio $q'/q^\nu$ tends to infinity. Put $L = q'^2/(2\pi^2)$ and $N = \lfloor\exp(\exp L)\rfloor$. As in the proof of Theorem~{C}, Proposition~{5.3}(i) gives $D_N(F) \geq 0.033/q$ for large~$i$, so $\mathcal{L}^{1/(2\nu)}D_N(F) \gg q'^{1/\nu}/q = (q'/q^\nu)^{1/\nu} \to \infty$. With $L = q'^2/(16\pi^2)$ instead, the lower bound of Proposition~{5.6} gives $D_N(n^kF) > 0.0178/(kq^2)$, so $\mathcal{L}^{1/\nu}D_N(n^kF) \gg_k (q'/q^\nu)^{2/\nu} \to \infty$.

(iv) Let $q \geq 1$, let $p$ be the integer nearest $q\theta$, and put $\Lambda = q\ln c - p\ln 10 = (qa - p)\ln 2 + qb\ln 3 + (qe - p)\ln 5 + qm\ln 7$, so that $\|q\theta\| = |\Lambda|/\ln 10$. Let $H = \max(|qa - p|, |qb|, |qe - p|, |qm|)$. Then $H \leq (|a| + |b| + |e| + |m| + |\theta| + 1)q$. If $m \neq 0$, then $H \geq q$. If $m = 0$, then $b \neq 0$ or $a \neq e$, since $\theta$ is irrational, and $\max(|qa - p|, |qe - p|) \geq q|a - e|/2$, so $H \geq q/2$. For $H \geq H_0$, \cite[Thm.~1]{luchin2019estimates} (if $m = 0$) and \cite[Thm.~2]{luchin2019estimates} (if $m \neq 0$, with the integer term of that theorem equal to~$0$) give $|\Lambda| > H^{-\nu_c}$. Hence $\|q\theta\| \gg q^{-\nu_c}$ for large $q$, and since $\|q\theta\| > 0$ for every $q$, $\inf_h h^{\nu_c}\|h\theta\| > 0$. Part~(ii) gives the two bounds, and $w_c \leq \nu_c$ follows as in \S{5.2}. In base $b$ the same argument applies to $q\ln c - p\ln b$, a linear form in $\ln 2$, $\ln 3$, $\ln 5$ and $\ln 7$ whose coefficient vector is $q$ times that of $c$ minus $p$ times that of $b$. These two vectors are not proportional, because $\log_b c$ is irrational, so $H \gg q$.
\end{proof}

\subsection{Prime values near a constant}
\label{subsec:S_near_c}

In this subsection $F$ is positive and multiplicative with $F(p) = ce^{r(p)}$ and $|r(p)| \leq C_Fp^{-\vartheta}$, where $0 < \vartheta \leq 1/2$ (a smaller $\vartheta$ only weakens the hypothesis) and $\theta = \theta_c = \log_{10}c$ is irrational. We keep the notation of \S\ref{subsec:S_constant_prime}: $z_h = c^{ih\xi} = e(h\theta)$, $\beta_h = 1 - \mathrm{Re}\,z_h$, $t_h = kh\xi$, and $G_h$ and $c_h = G_h/\Gamma(z_h)$ built from~$F$; now $W_h^{(k)}(N) = N^{-1}\sum_{n \leq N}(n^kF(n))^{ih\xi}$. We fix $\eta = \vartheta/4$. Constants written $C$ depend only on $F$, and may change from line to line.

\begin{lemma}[Modes near a constant]
\label{lem:S_near_modes}
There is a constant $C$ such that, with $B_h = \exp(C(1 + h^{\eta/\vartheta}))$, for all integers $h \geq 1$ and $k \geq 0$ and all $N \geq 16$,
\[
W_h^{(k)}(N) = \frac{c_h(\log N)^{z_h - 1}N^{it_h}}{1 + it_h} + \mathcal{R}_h(N), \qquad |\mathcal{R}_h(N)| \leq (1 + t_h)B_h\frac{\mathcal{L}}{\log N}.
\]
\end{lemma}

\begin{proof}
Fix $h$, write $z = z_h$, $a(n) = F(n)^{ih\xi}$ and $A(n) = z^{\Omega(n)}$, and define $b$ by $a = A * b$. Since $A$ is completely multiplicative, $b$ is multiplicative with $b(p^j) = a(p^j) - za(p^{j-1})$. So $b(p) = z(e^{ih\xi r(p)} - 1)$, $|b(p)| \leq \min(2, h\xi C_Fp^{-\vartheta})$, and $|b(p^j)| \leq 2$ for $j \geq 2$. As in Step~1 of the proof of Proposition~{3.9}, $B_h' := \sum_{m \geq 1}|b(m)|m^{\eta - 1} \leq \exp(C(1 + h^{\eta/\vartheta}))$.

The function $A$ has $A(p) = z$ at every prime and $|A| = 1$, which is all the proof of Lemma~\ref{lem:S_modes} uses. So, with the same constant $C_{\mathrm{GK}}$,
\[
T_A(u) := \sum_{n \leq u}A(n) = \kappa u(\log u)^{z-1} + E_A(u), \qquad |E_A(u)| \leq C_{\mathrm{GK}}\frac{u\log\log u}{\log u} \quad (u \geq 16),
\]
where $\kappa = \Gamma(z)^{-1}\prod_p(1 - 1/p)^z(1 - z/p)^{-1}$. The factors with $p \geq 3$ are $1 + O(p^{-2})$ uniformly in $|z| = 1$, the factor at $p = 2$ has modulus at most~$4$, and $|1/\Gamma(z)| < 4.06$, so $|\kappa| \leq C$. Since $\sum_jb(p^j)p^{-j} = (1 - z/p)\sum_ja(p^j)p^{-j}$, the Euler products give $\kappa\sum_mb(m)/m = c_h$, and in particular $|c_h| \leq CB_h'$.

Let $x \geq 256$ and write $\sum_{n \leq x}a(n) = \sum_{m \leq x}b(m)T_A(x/m)$. Since $|T_A(u)| \leq u$, the terms with $m > \sqrt{x}$ contribute at most $x\sum_{m > \sqrt{x}}|b(m)|/m \leq B_h'x^{1-\eta/2}$. For $m \leq \sqrt{x}$ we have $x/m \geq 16$ and $\log(x/m) \geq \frac{1}{2}\log x$, so $|E_A(x/m)| \leq 2C_{\mathrm{GK}}(x/m)\log\log x/\log x$. On $s \geq 1$ the derivative of $s \mapsto s^{z-1}$ has modulus at most $2/s$, so $|(\log(x/m))^{z-1} - (\log x)^{z-1}| \leq 4\log m/\log x$. With $\log m \leq m^\eta/(e\eta)$ and $\sum_{m > \sqrt{x}}|b(m)|/m \leq B_h'x^{-\eta/2}$ this gives
\[
\sum_{n \leq x}a(n) = c_hx(\log x)^{z-1} + E(x), \qquad |E(x)| \leq CB_h'\frac{x\log\log x}{\log x}.
\]
For $16 \leq x < 256$ the same bound holds after enlarging $C$, since both $\sum_{n \leq x}a(n)$ and $c_hx(\log x)^{z-1}$ are $O(B_h'x)$ there. For $k = 0$ this is the lemma. For $k \geq 1$ the partial summation in the proof of Lemma~\ref{lem:S_modes} applies verbatim, with $CB_h'$ in place of both $C_c$ and $C_{\mathrm{GK}}$. Enlarging $C$ in $B_h$ absorbs every constant.
\end{proof}

\begin{lemma}[Euler-product constants near a constant]
\label{lem:S_near_G}
There is a constant $C$ such that for every $h \geq 1$:
\begin{enumerate}[label=(\alph*), nosep]
\item $|G_h| \leq C(\log(2 + h))^{\beta_h}$;
\item $|G_j| \geq C^{-1}(\log(2 + h))^{-2}$ for $j = h$ or for $j = 2h$.
\end{enumerate}
\end{lemma}

\begin{proof}
For each prime $p$ let $E_p(h)$ denote the local factor of $G_h$, namely $(1 - 1/p)^{z_h}\sum_{a \geq 0}F(p^a)^{ih\xi}p^{-a}$, and put $P = \max(P_0, (K_0h)^{1/\vartheta})$ with constants $P_0$ and $K_0$ chosen below. For $p > P$, $(1 - 1/p)^{z}(1 + z/p) = 1 + O(p^{-2})$ uniformly in $|z| = 1$, $F(p)^{ih\xi} = z_h + O(hp^{-\vartheta})$, and the terms $a \geq 2$ have total modulus at most $1/(p(p-1))$. So $E_p(h) = 1 + \delta_p$ with $|\delta_p| \leq C(hp^{-1-\vartheta} + p^{-2})$. Since $\sum_{p > P}p^{-1-\vartheta} \leq P^{-\vartheta}/\vartheta$ and $\sum_{p > P}p^{-2} \leq 1/P$, we can choose $K_0$ and $P_0$ so that $\sum_{p > P}|\delta_p| \leq 1/4$ for every $h$, and then $e^{-1/2} \leq |\prod_{p > P}E_p(h)| \leq e^{1/2}$. The same holds for $2h$ with $P' = \max(P_0, (2K_0h)^{1/\vartheta})$. In both cases $\log P \leq C\log(2 + h)$.

(a) For $p \leq P$, $|E_p(h)| \leq (1 - 1/p)^{\mathrm{Re}\,z_h}\sum_ap^{-a} = (1 - 1/p)^{-\beta_h}$, and Mertens' theorem gives $\prod_{p \leq P}(1 - 1/p)^{-1} \leq C\log P$. Since $0 \leq \beta_h \leq 2$, $|G_h| \leq e^{1/2}(C\log P)^{\beta_h} \leq C(\log(2 + h))^{\beta_h}$.

(b) For $3 \leq p \leq P$, $|\sum_aF(p^a)^{ih\xi}p^{-a}| \geq 1 - 1/(p-1)$ and $|(1 - 1/p)^{z_h}| = (1 - 1/p)^{\mathrm{Re}\,z_h} \geq 1 - 1/p$, so $|E_p(h)| \geq 1 - 2/p$. By Mertens' theorem $\prod_{3 \leq p \leq P}(1 - 2/p) \geq C^{-1}(\log P)^{-2}$, and likewise at~$2h$. At $p = 2$ let $w$ be a random variable that takes the value $F(2^a)^{ih\xi}$ with probability $2^{-a}$, $a \geq 1$, and put $\varpi(h) = \frac{1}{2}\sum_{a \geq 0}F(2^a)^{ih\xi}2^{-a} = (1 + \mathbb{E}w)/2$. Then $|E_2(h)| = 2^{1 - \mathrm{Re}\,z_h}|\varpi(h)| \geq |\varpi(h)|$. If $|\varpi(h)| \geq 1/16$, take $j = h$. Otherwise $\mathbb{E}|w + 1|^2 = 2 + 2\,\mathrm{Re}\,\mathbb{E}w = 4\,\mathrm{Re}\,\varpi(h) < 1/4$, so $\mathbb{E}|w + 1| < 1/2$. Since $F(2^a)^{2ih\xi}$ is the square of $F(2^a)^{ih\xi}$ and $|w - 1| \leq 2$, $|\varpi(2h) - 1| = |\mathbb{E}(w^2 - 1)|/2 \leq \mathbb{E}|w + 1| < 1/2$, and we take $j = 2h$. In both cases $|E_2(j)| \geq 1/16$, and the three ranges of primes give $|G_j| \geq C^{-1}(\log(2 + h))^{-2}$.
\end{proof}

\begin{proof}[Proof of Theorem~{5.11}]
Write $D_N$ for $D_N(n^kF)$ with $k \geq 0$, and $W_h = W_h^{(k)}(N)$. Recall $8\|h\theta\|^2 \leq \beta_h$ and $|1/\Gamma(z)| < 4.06$ for $|z| = 1$ (Lemma~\ref{lem:S_G}(a)). For $h \leq 2\mathcal{L}^2$ and $\mathcal{L}$ large, $(\log(2 + h))^{\beta_h} \leq e^{\beta_h\mathcal{L}/2}$ and $B_h \leq \exp(C(1 + (2\mathcal{L}^2)^{1/4})) = e^{O(\sqrt{\mathcal{L}})}$. So Lemmas~\ref{lem:S_near_modes} and~\ref{lem:S_near_G}(a) give, for $1 \leq h \leq 2\mathcal{L}^2$ and $N \geq N_0(F, k)$,
\begin{equation}
|W_h| \leq \frac{Ce^{-4\|h\theta\|^2\mathcal{L}}}{|1 + it_h|} + e^{-\mathcal{L}/2}, \qquad \Bigl|W_h - \frac{c_h(\log N)^{z_h - 1}N^{it_h}}{1 + it_h}\Bigr| \leq e^{-\mathcal{L}/2}.
\label{eq:S_near_mode}
\end{equation}

\emph{Upper bounds.} Suppose $\|h\theta\| \geq c'h^{-\nu}$ for all $h \geq 1$, with $\nu \geq 1$ and $c' \in (0, 0.3]$. This holds under the hypothesis of~(ii), and for every $\nu > w_c$ by the first step of the proof of Theorem~{C}, which uses only~$\theta$. For $k = 0$ let $X = (c'\sqrt{4\mathcal{L}})^{1/\nu}$ and $H = \lfloor X\rfloor$, so $H \leq 2\mathcal{L}^2$. As in the proof of Corollary~{5.5}, $\|h\theta\| \geq c'H^{1-\nu}/h$ for $h \leq H$ and $M_* = c'H^{1-\nu}\sqrt{4\mathcal{L}} \geq H$, so Lemma~\ref{lem:S_ET}, \eqref{eq:S_near_mode} and Lemma~{5.4} with $\lambda = 4\mathcal{L}$ give $D_N \leq 6/(H+1) + 11.2(4C/\pi)/M_* + (4/\pi)(1 + \log H)e^{-\mathcal{L}/2} \ll 1/X \ll \mathcal{L}^{-1/(2\nu)}$. For $k \geq 1$ take $H = \lceil\mathcal{L}^2\rceil$. Then $|1 + it_h| \geq kh\xi$, and Lemma~\ref{lem:S_ET}, \eqref{eq:S_near_mode} and Lemma~{5.7} with $\lambda = 4\mathcal{L}$ give
\[
D_N \leq \frac{6}{H+1} + \frac{4C}{\pi k\xi}\cdot\frac{21}{Q^2} + \frac{4}{\pi}(1 + \log H)e^{-\mathcal{L}/2}, \qquad Q = \lfloor(c'\sqrt{4\mathcal{L}})^{1/\nu}\rfloor,
\]
so $D_N \ll_k \mathcal{L}^{-1/\nu}$, because $6/(H+1) \leq 6\mathcal{L}^{-2}$. This proves~(ii), and, letting $\nu \downarrow w_c$ when $w_c < \infty$, that the suprema in~(i) are at least $1/(2w_c)$ and $1/w_c$. For $c$ as in Theorem~{5.10}(iv), the proof of that part gives $\inf_hh^{\nu_c}\|h\theta\| > 0$.

\emph{Lower bounds.} Let $q \geq 4\pi$ be a convergent denominator of $\theta$, let $q'$ be the next one, and suppose $q^2 \leq \mathcal{L} \leq q'^2$. Let $j \in \{q, 2q\}$ be given by Lemma~\ref{lem:S_near_G}(b) with $h = q$. Then $\|j\theta\| \leq 2\|q\theta\| < 2/q'$, so $\beta_j \leq 2\pi^2\|j\theta\|^2 < 8\pi^2/q'^2 < 1/2$ and $\beta_j\mathcal{L} < 8\pi^2$. By Lemma~\ref{lem:S_G}(b), $|1/\Gamma(z_j)| \geq 1/\sqrt{\pi}$, and $j \leq 2\sqrt{\mathcal{L}}$. So~\eqref{eq:S_near_mode}, with $|1 + it_j| \leq 1 + 2kq\xi$, gives
\[
|W_j| \geq \frac{e^{-8\pi^2}}{C\sqrt{\pi}(1 + 2kq\xi)(\log(2 + q))^2} - e^{-\mathcal{L}/2},
\]
and the last term is at most half the first for $N \geq N_0(F, k)$, since $q \leq \sqrt{\mathcal{L}}$. Lemma~\ref{lem:S_onemode} gives $D_N \geq |W_j|/(2j) \geq |W_j|/(4q)$. Hence, whenever $q^2 \leq \mathcal{L} \leq q'^2$ and $N \geq N_0(F, k)$,
\begin{equation}
D_N(F) \geq \frac{C^{-1}}{q(\log(2 + q))^2}, \qquad D_N(n^kF) \geq \frac{C_k^{-1}}{q^2(\log(2 + q))^2}.
\label{eq:S_near_lower}
\end{equation}

\emph{Part~(iii).} For large $N$ let $q$ be the largest convergent denominator with $q \leq \sqrt{\mathcal{L}}$. Its successor exceeds $\sqrt{\mathcal{L}}$, so~\eqref{eq:S_near_lower} applies, and $q \leq \sqrt{\mathcal{L}}$ gives~(iii).

\emph{Part~(i), upper limit.} Let $\gamma > 1/(2w_c)$. If $w_c = 1$, (iii) shows that $D_N(F) = O(\mathcal{L}^{-\gamma})$ fails. If $1 < w_c \leq \infty$, choose $v$ with $\max(1, 1/(2\gamma)) < v < w_c$. Infinitely many $j$ have $q_{j+1} > q_j^v$. For these put $N_j = \lfloor\exp(\exp(q_{j+1}^2))\rfloor$, so that $\mathcal{L}_j = \log\log N_j = q_{j+1}^2 + o(1) \leq q_{j+1}^2$ and $\mathcal{L}_j \geq q_j^2$ for large $j$. By~\eqref{eq:S_near_lower} with $q = q_j$,
\[
\mathcal{L}_j^\gamma D_{N_j}(F) \gg \frac{q_{j+1}^{2\gamma}}{q_j(\log(2 + q_j))^2} > \frac{q_j^{2\gamma v - 1}}{(\log(2 + q_j))^2} \to \infty.
\]
For $n^kF$ let $\gamma > 1/w_c$; the case $w_c = 1$ follows from~(iii), and otherwise $v$ with $\max(1, 1/\gamma) < v < w_c$ gives $\mathcal{L}_j^\gamma D_{N_j}(n^kF) \gg_k q_j^{2\gamma v - 2}/(\log(2 + q_j))^2 \to \infty$. So the suprema are at most $1/(2w_c)$ and $1/w_c$, which with the upper bounds proves~(i); if $w_c = \infty$ both are~$0$.

\emph{Part~(iv).} Let $E = \{p : F(p) \neq c\}$ with $\sum_{p \in E}1/p < \infty$, and let $j \in \{q, 2q\}$ be chosen as in the lower bounds, so that $\beta_j \leq 1/2$. At an odd prime $p \notin E$ the local factor of $G_j$ satisfies facts~(1) and~(2) of \S\ref{subsec:S_constant_prime}, so the proof of Lemma~\ref{lem:S_G}(b) gives $|E_p(j)| \geq 1 - 2/p^2$. At an odd prime $p \in E$, $|E_p(j)| \geq 1 - 2/p$ as in Lemma~\ref{lem:S_near_G}(b), and $\prod_{p \in E,\,p \geq 3}(1 - 2/p) > 0$. The prime~$2$ and the primes beyond $P$ are treated as in Lemma~\ref{lem:S_near_G}. Hence $|G_j| \geq C^{-1}$ with $C$ independent of~$q$, and~\eqref{eq:S_near_lower} holds without the factor $(\log(2 + q))^{-2}$; part~(iii) follows as before without the logarithm. For the converse in Theorem~{5.10}(ii), suppose $\inf_hh^\nu\|h\theta\| = 0$. As in the proof of that part (\S\ref{subsec:S_constant_prime}), there are convergent denominators $q$ whose successors $q'$ make $q'/q^\nu$ unbounded. Taking $\mathcal{L} = q'^2$ in the improved lower bounds gives $\mathcal{L}^{1/(2\nu)}D_N(F) \gg q'^{1/\nu}/q$ and $\mathcal{L}^{1/\nu}D_N(n^kF) \gg_k q'^{2/\nu}/q^2$, both unbounded, so neither bound of Theorem~{5.10}(ii) holds for~$F$.
\end{proof}

\section{Parameter recovery demonstration}
\label{subsec:recovery_demo}

\begin{corollary}[Parameter Recovery]
\label{thm:recovery}
Let $k \geq 1$ be an integer and $\hat{L}$ an estimate of $L_k$ with $P(k+3/2) < \hat{L} < P(k+1/2)$. Then
\begin{equation}
k = \text{round}(P^{-1}(\hat{L})) - 1,
\label{eq:recovery}
\end{equation}
where $P^{-1}$ denotes numerical inversion of the prime zeta function. The exact bias $\hat{L} = L_k$ satisfies the hypothesis.
\end{corollary}

\begin{proof}
Each term $p^{-(k+1)}$ decreases in $k$, so the map $k \mapsto P(k+1)$ is strictly decreasing and hence injective. Given $\hat{L}$, solve $P(s^*) = \hat{L}$ numerically; then $s^* \in (k + 1/2, k + 3/2)$, so $\text{round}(s^* - 1) = k$. The exact bias satisfies the hypothesis: for $x = p^{-k}$, $\log(1+x) < x$ and $\log(1+x) \geq x - x^2/2 > x/\sqrt{p}$, so $P(k+3/2) < L_k < P(k+1) < P(k+1/2)$ for every real $k \geq 1$, since $P$ decreases.
\end{proof}

\noindent With $\hat{L} = L_k$, $s^*$ lies $0.154$ (at $k = 1$) to $0.010$ (at $k = 6$) above $k + 1$, and $L_k$ lies $0.62$ to $0.98$ of the way up from $P(k+3/2)$ to $P(k+1)$. So an estimate may fall about $28\%$ below $L_k$ before the rounding fails, and it may rise to $P(k+1/2)$. The corollary concerns an estimate of the prime sum $L_k$; the digits do not supply one directly. In the test below the candidate comparison selects $k$ first, and the phase-based estimate of $L_k$ is then a consistency check.

The bridge formula can be run in reverse: given the significands of an unknown $f \in \{\sigma_k\} \cup \{J_k\}$ and their number~$N$, identify~$f$.

\smallskip\noindent\textbf{Protocol.} From the significands $\{S(f(n))\}_{n \leq N}$:
\begin{enumerate}[label=(\roman*), nosep]
\item Compute $\hat{W} = (1/N)\sum_{n \leq N} e^{2\pi i\log_{10} S(f(n))}$ and $\hat{A} = 2|\hat{W}|$.
\item For each candidate $c$ in the set $\mathcal{F}_6$ of the twelve functions $\sigma_k$ and $J_k$ with $1 \leq k \leq 6$, form the prediction $W_c(N) = \hat{c}_1(g_c)N^{ik_c\xi}/(1+ik_c\xi)$ from the Euler product (Theorem~{3.2}), and select the candidate nearest~$\hat{W}$.
\item With $k$ from step~(ii), compute the de-drifted phase $\hat{\phi}_g = -\arg\hat{W} + k\xi\log N - \arctan(k\xi)$, reduced to $(-\pi, \pi]$. Its sign gives the class: $\hat{\phi}_g < 0$ for $\mathcal{O}^+$ ($\sigma_k$) and $\hat{\phi}_g > 0$ for $\mathcal{O}^-$ ($J_k$), by Corollary~{3.14}.
\item Within $\{\sigma_k\}$, put $\hat{L} = -\hat{\phi}_g/\xi \approx P(k+1)$. If $P(k+3/2) < \hat{L} < P(k+1/2)$, which must be checked, Corollary~\ref{thm:recovery} returns~$k$; this is a consistency check on step~(ii), whose~$k$ the de-drifting uses.
\end{enumerate}

\smallskip\noindent\textbf{Results.} Table~\ref{tab:recovery} applies the protocol to all twelve members of $\mathcal{F}_6$ at $N = 500{,}000$.

\begin{table}[htbp]
\centering
\caption{Identification of $f \in \mathcal{F}_6$ from its significands at $N = 500{,}000$ (protocol of \S\ref{subsec:recovery_demo}). $\hat{A} = 2|\hat{W}|$, and $\hat{\phi}_g$ is the de-drifted correction-factor phase. The margin is the smallest ratio, over $N \in \{1, 2, 3, 4, 5\} \times 10^5$, of the runner-up's distance to $\hat{W}$ to the winner's. Values from \texttt{make\_tables.py}.}
\label{tab:recovery}
\begin{tabular}{@{}lccccr@{}}
\toprule
True $f$ & $\hat{A}$ & $\hat{\phi}_g$ (rad) & Class & Identified & Margin \\
\midrule
$\sigma_1(n)$ & 0.4603 & $-1.1850$ & $\mathcal{O}^+$ & $\sigma_1(n)$ & 11{,}030 \\
$\sigma_2(n)$ & 0.3353 & $-0.4752$ & $\mathcal{O}^+$ & $\sigma_2(n)$ & 2{,}501 \\
$\sigma_3(n)$ & 0.2387 & $-0.2101$ & $\mathcal{O}^+$ & $\sigma_3(n)$ & 1{,}524 \\
$\sigma_4(n)$ & 0.1818 & $-0.0976$ & $\mathcal{O}^+$ & $\sigma_4(n)$ & 899 \\
$\sigma_5(n)$ & 0.1461 & $-0.0466$ & $\mathcal{O}^+$ & $\sigma_5(n)$ & 931 \\
$\sigma_6(n)$ & 0.1219 & $-0.0226$ & $\mathcal{O}^+$ & $\sigma_6(n)$ & 100 \\
\midrule
$\varphi(n)$ & 0.3337 & $+1.5591$ & $\mathcal{O}^-$ & $\varphi(n)$ & 1{,}390 \\
$J_2(n)$ & 0.3288 & $+0.5345$ & $\mathcal{O}^-$ & $J_2(n)$ & 4{,}607 \\
$J_3(n)$ & 0.2382 & $+0.2224$ & $\mathcal{O}^-$ & $J_3(n)$ & 1{,}754 \\
$J_4(n)$ & 0.1817 & $+0.1004$ & $\mathcal{O}^-$ & $J_4(n)$ & 725 \\
$J_5(n)$ & 0.1461 & $+0.0472$ & $\mathcal{O}^-$ & $J_5(n)$ & 1{,}198 \\
$J_6(n)$ & 0.1219 & $+0.0228$ & $\mathcal{O}^-$ & $J_6(n)$ & 105 \\
\bottomrule
\end{tabular}
\end{table}

\noindent Every function is identified at each of the five values of~$N$, and the nearest prediction is closer than the runner-up by a factor of at least $99$. The de-drifted phase agrees with $-\arg\hat{c}_1(g)$ from the Euler product to within $4 \times 10^{-5}$\,rad at $N = 5 \times 10^5$, and within $3.1 \times 10^{-4}$\,rad over all five values of~$N$, so the class is never in doubt. For $\sigma_3$, step~(iv) gives $\hat{L} = 0.210/\xi = 0.0770$, matching $P(4) = 0.0770$ and returning $k = 3$. For every $\sigma_k$ in Table~\ref{tab:recovery}, $\hat{L}$ lies in $(P(k+3/2), P(k+1/2))$, so step~(iv) returns the correct~$k$ (\texttt{recovery\_interval\_check.py}). It matches $P(4)$ more closely than $L_3 = 0.0732$. To first order in~$\xi$ the local argument is $\arg L_p = \xi[p^{-(k+1)} - (p-2)p^{-2(k+1)}/2] + O(\xi p^{-3k})$, whose second-order term vanishes at $p = 2$, so $-\hat{\phi}_g/\xi$ tracks $P(k+1)$ rather than~$L_k$. The phase is what separates the families. $\sigma_2$ and $\varphi$ have amplitudes $0.335$ and $0.334$, and $\sigma_k$ and $J_k$ differ by less than $2\%$ in amplitude for $k \geq 2$, but their de-drifted phases have opposite signs. The raw phase at a single~$N$ does not show this, because it carries the drift $k\xi\log N$; knowing $N$ is what makes the phase usable.

\section{The Second Digit}
\label{sec:S_second}

\begin{proposition}[Second Digit Proximity]
\label{prop:second_digit}
For fixed integer $k \geq 1$, the conditional second-digit distribution of $\sigma_k(1), \ldots, \sigma_k(N)$ satisfies
\[
\limsup_{N \to \infty}\bigl|\hat{P}_N(D_2 = d_2 \mid D_1 = d_1) - P_B(D_2 = d_2 \mid D_1 = d_1)\bigr| \leq C \cdot A_k
\]
for all $d_1 \in \{1, \ldots, 9\}$, $d_2 \in \{0, \ldots, 9\}$, where $P_B$ denotes the Benford conditional $P_B(D_2 = d_2 \mid D_1 = d_1) = \log_{10}\!\bigl(1 + \frac{1}{10d_1+d_2}\bigr)\big/\log_{10}\!\bigl(1+\frac{1}{d_1}\bigr)$ and $C$ is an absolute constant.
\end{proposition}

\begin{proof}
Take any subsequence of $N$ along which the significand distributions of $\sigma_k(1), \ldots, \sigma_k(N)$ converge weakly. Each such limit is a rotation, in $\log_{10}s$ modulo~$1$, of the image of the limit law of $\log\sigma_k$ (Remark~{3.4}), which is absolutely continuous because $c = k \neq 0$: its characteristic function~\cite[Thm.~7.1]{elliott1979probabilistic} carries the factor $1/(1+ikt)$ of an exponential law. So the digit-interval probabilities converge along the subsequence, and it suffices to bound the deviation for these limits. By Lemma~{3.15}, the $\ell$-th Fourier mode of each limit density has modulus $|\hat{c}_\ell(g_k)|/\sqrt{1+k^2\ell^2\xi^2} \leq 1/(k\ell\xi)$, using only $|\hat{c}_\ell(g_k)| \leq 1$. The Gaussian value $\exp(-\ell^2\xi^2\Du^2/2)$ is not a bound on $|\hat{c}_\ell(g_k)|$ and can fall far below it (for $k = 1$ and $\ell = 3$ the Gaussian value is $0.018$ and the exact Euler-product modulus is $0.129$). Writing $\psi_k(s) = (s\ln 10)^{-1}[1 + 2\sum_{\ell \geq 1} \mathrm{Re}(c_\ell \, s^{i\ell\xi})]$, the joint probability is
\[
P(D_1{=}d_1, D_2{=}d_2) = \int_{d_1+d_2/10}^{d_1+(d_2+1)/10} \!\psi_k(s)\,ds = P_B(d_1,d_2) + \sum_{\ell \geq 1} r_\ell(d_1,d_2),
\]
where $P_B(d_1,d_2) = \log_{10}(1 + 1/(10d_1+d_2))$ and $|r_\ell| \leq 4|c_\ell|/(\ell\xi\ln 10)$. Since $\xi\ln 10 = 2\pi$, the $\ell = 1$ term gives $|r_1| \leq 2|c_1|/\pi = A_k/\pi$. For the tail, $|c_\ell| \leq 1/(k\ell\xi)$ gives $\sum_{\ell \geq 2}|r_\ell| \leq 4(\pi^2/6 - 1)/(k\xi^2\ln 10) < 0.151/k$. Since $|\hat{c}_1(g_k)| \geq 0.668$ for every integer $k \geq 1$ (the values in \S{3.6} of the main text for $k \leq 4$, and the proof of Proposition~{3.11} for $k \geq 5$) and $\sqrt{1+k^2\xi^2} \leq k\sqrt{1+\xi^2}$, we have $A_k > 0.459/k$, so the tail is at most $0.33\,A_k$. So the joint probability deviates from $P_B(d_1,d_2)$ by at most $e = 0.65\,A_k$, and the first-digit marginal, an integral over $[d_1, d_1+1)$, deviates from $P_B(d_1)$ by at most the same~$e$. If $e \leq P_B(d_1)/2$, which holds whenever $A_k \leq 0.035$ because $P_B(d_1) \geq \log_{10}(10/9) > 0.0457$, the quotient of joint by marginal differs from the Benford conditional by at most $2e/(P_B(d_1)/2) < 57\,A_k$. If $A_k > 0.035$, the difference is at most $1 < 29\,A_k$. So $C = 57$ suffices.
\end{proof}

\noindent The proof extends to any positive multiplicative $f$ with $f(p) \sim p^k$, $k \geq 1$, $\sum_p |\log g(p)|/p < \infty$ and $\hat{c}_1(g) \neq 0$, with $0.668$ replaced by a lower bound for $|\hat{c}_1(g)|$. The measured constant is far smaller than the proof's: at $N = 4 \times 10^6$ the largest deviation over all digit pairs is $0.022$, $0.044$ and $0.029$ for $k = 1, 2, 3$, at most $0.13\,A_k$. These maxima are counted from exact integer prefixes (\texttt{second\_digit\_exact.py}); a floating-point logarithm misplaces a few values just below a digit boundary, such as $\sigma(19) = 20$.

\section{$L$-Values from Twisted Divisor Sums}
\label{sec:S_twisted}

The bridge factorization extends beyond the $\sigma_k$ family to twisted divisor sums, connecting digit oscillations to Dirichlet $L$-function values. Jameson, Thorner and Ye~\cite{jameson2016benfords} study an adjacent family, the Hecke eigenvalues $\lambda_f(p)$ at the primes of a newform without complex multiplication: these are not Benford in natural density but are Benford in logarithmic density. The twisted sum $\sigma_k(n;\chi)$ can be negative (when $\chi(p) = -1$). Its significand is that of $|\sigma_k(n;\chi)|$, which Corollary~\ref{cor:abs_twisted} treats. The square $F(n) = \sigma_k(n;\chi)^2$ is positive and multiplicative, and its correction factor carries the $L$-value.

\begin{theorem}[$L$-Value Formula for Twisted Divisor Sums]
\label{thm:rankin_selberg}
Let $\chi$ be a non-principal real Dirichlet character modulo~$q$, and let $k \geq 1$ be an integer. Let $\sigma_k(n;\chi) = \sum_{d \mid n}\chi(d)d^k$ and $F(n) = \sigma_k(n;\chi)^2$. Then:
\begin{enumerate}[label=(\roman*), nosep]
\item $F$ is multiplicative and positive, with correction factor $g_F(p) = (1 + \chi(p)p^{-k})^2$ at primes $p \nmid q$.
\item The bridge factorization applies: $A_F = 2|\hat{c}_1(g_F)|/\sqrt{1+4k^2\xi^2}$, with $N$-independent modulus.
\item The pretentious distance is finite: writing $P^*(s) = \sum_{p \nmid q} p^{-s}$ for the prime zeta restricted to primes not dividing the modulus~$q$, the unramified primes contribute
\[
\Du^*(F)^2 := \sum_{p \nmid q}\frac{(\log g_F(p))^2}{p} = 4P^*(2k+1) + O(P(3k+1)),
\]
and the finitely many primes $p \mid q$ add an amount that is finite for fixed $k$ and~$q$, so $\Du(F)^2 < \infty$.
\item The unramified logarithmic bias $L_F^* = \sum_{p \nmid q}\log g_F(p)/p$, which differs from $L_F$ of \S{2} by the finitely many terms with $p \mid q$, encodes the $L$-function value:
\begin{equation}
L_F^* = 2\log L(k+1,\chi) - P^*(2k+2) - P^*(2k+1) + O(P^*(3k+1)).
\label{eq:LF_Lfunction}
\end{equation}
\end{enumerate}
Consequently, the unramified logarithmic bias of the correction factor encodes $L(k+1,\chi)$. The digit phase $\arg\hat{c}_1(g_F)$ need not be close to $\xi L_F^*$. The factors at the ramified primes, which $L_F^*$ omits, contribute an argument that does not tend to zero as $k$ grows: for $\chi_4$ the factor at $p = 2$ is $\frac{1}{2}\bigl(1 - \frac{1}{2}e^{-2ik\xi\ln 2}\bigr)^{-1}$, whose argument is dense in $[-\pi/6, \pi/6]$ as $k$ runs over the positive integers. At $k = 1$ the small unramified primes also lie outside the linear regime (Example~\ref{ex:catalan}).
\end{theorem}

\begin{proof}
Part (i): $F$ is the pointwise square of a multiplicative function and hence multiplicative; $F(n) > 0$ since it is the square of a nonzero integer: $\sigma_k(p^a;\chi) = 1$ for $p \mid q$, and $\sigma_k(p^a;\chi) = \bigl(1 - (\chi(p)p^k)^{a+1}\bigr)/\bigl(1 - \chi(p)p^k\bigr) \neq 0$ for $p \nmid q$. At primes $p \nmid q$: $\sigma_k(p;\chi) = 1 + \chi(p)p^k$, so $F(p) = (1 + \chi(p)p^k)^2$ and $g_F(p) = F(p)/p^{2k} = (1 + \chi(p)p^{-k})^2$.

Part (ii): The Abel summation argument of Theorem~{3.2} applies to $F$ with growth exponent $2k$: since $g_F$ is multiplicative with $|g_F(n)^{i\xi}| = 1$ and $\Du(F) < \infty$ (part (iii)), Theorem~{3.2} applies, since $\log g_F(p) = O(p^{-k})$. Its Euler product is nonzero because $g_F(2)^{i\xi} \neq -1$: $(\xi/\pi)\log g_F(2)$ equals $4\log_{10}(1 \pm 2^{-k})$ when $\chi(2) = \pm 1$ and $-4k\log_{10}2$ when $\chi(2) = 0$, and none of these is an odd integer. The bridge factorization follows identically, with $k$ replaced by $2k$ in the dilution factor.

Part (iii): Since $\chi(p)^2 = 1$ for $p \nmid q$, we have $\log g_F(p) = 2\log(1 + \chi(p)p^{-k}) = 2\chi(p)p^{-k} - \chi(p)^2 p^{-2k} + O(p^{-3k}) = 2\chi(p)p^{-k} - p^{-2k} + O(p^{-3k})$. Then $(\log g_F(p))^2 = 4p^{-2k} + O(p^{-3k})$ for $p \nmid q$, and summing over unramified primes gives $\sum_{p\nmid q}(\log g_F(p))^2/p = 4P^*(2k+1) + O(P(3k+1))$; the finitely many ramified primes contribute a bounded amount, so $\Du(F)^2 < \infty$.

Part (iv): Over unramified primes, $\sum_{p\nmid q} \log g_F(p)/p = 2\sum_{p\nmid q} \chi(p)/p^{k+1} - P^*(2k+1) + O(P^*(3k+1))$, using $\chi(p)^2 = 1$ for $p \nmid q$. Since $\sum_{p\nmid q} \chi(p)/p^{k+1} = \log L(k+1,\chi) - P^*(2k+2)/2 + O(P^*(3k+3))$, we obtain~\eqref{eq:LF_Lfunction}.
\end{proof}

\begin{example}[Catalan's Constant and the Digit Phase]
\label{ex:catalan}
For $\chi_4 = (-4/\cdot)$ (the Kronecker symbol, conductor $q = 4$) and $k = 1$: $L(2,\chi_4) = G \approx 0.9160$ (Catalan's constant), and the correction factor $g_F$ of $F(n) = \sigma(n;\chi_4)^2$ has Euler product $\hat{c}_1(g_F) = 0.185\,e^{-0.216i}$. The empirical mean $N^{-1}\sum_{n \leq N}g_F(n)^{i\xi}$ at $N = 500{,}000$ agrees with it to within $10^{-5}$ in modulus and $3 \times 10^{-5}$\,rad in argument. The logarithmic bias over unramified primes, evaluated by prime summation, is $L_F^* = -0.249$, in agreement with~\eqref{eq:LF_Lfunction}: here $2\log G - P^*(4) - P^*(3) = -0.176 - 0.014 - 0.050 = -0.240$, the residual $-0.010$ being the $O(P^*(3k+1))$ term. Inverting the relation recovers Catalan's constant from $L_F^*$, $G \approx \exp\bigl((L_F^* + P^*(4) + P^*(3))/2\bigr) = 0.912$, within $0.5\%$ of the true value. The measured digit phase does not give $L_F^*$ this accurately at $k = 1$. It is $-0.216$\,rad, against $\xi L_F^* = -0.681$: the ramified prime $p = 2$, which $L_F^*$ omits, contributes $+0.210$\,rad, and $\xi\log g_F(3) = -2.21$ lies far outside the linear regime. Reading $L_F^*$ from the phase as $\arg\hat{c}_1(g_F)/\xi$ gives $G \approx 0.993$ ($8\%$ high), or $0.955$ ($4\%$ high) after removing the $p = 2$ term. So the $0.5\%$ recovery of $G$ comes from the prime sum $L_F^*$, not from the digits. A digit-only estimate at $k = 1$ would need the exact Euler-product relation between $\hat{c}_1(g_F)$ and $L(2,\chi_4)$, which we do not develop.

\smallskip
\noindent The empirical mean approaches the Euler product quickly: for every $N$ between $100{,}000$ and $500{,}000$ the two agree to within $10^{-4}$ in modulus and $7 \times 10^{-4}$\,rad in argument (direct sieve computation, every prefix). Below $N = 100{,}000$ the deviations are larger: up to $3.4 \times 10^{-4}$ and $1.6 \times 10^{-3}$\,rad for $N \geq 25{,}000$. The $0.5\%$ relative error in recovering $G$ from $L_F$ comes from the higher-order corrections $O(P^*(3k+1))$ in the relation~\eqref{eq:LF_Lfunction}; no sampling enters, because $L_F$ is a prime sum.
\end{example}

The square is not needed for the digits. The significand of a nonzero real number depends only on its absolute value, and $|\sigma_k(n;\chi)|$ is itself positive and multiplicative.

\begin{corollary}[Unsquared Twisted Divisor Sums]
\label{cor:abs_twisted}
Let $\chi$ and $k$ be as in Theorem~\ref{thm:rankin_selberg}, and put $f(n) = |\sigma_k(n;\chi)|$, with correction factor $h(n) = f(n)/n^k$. Then $f$ is positive and multiplicative, $h(p) = 1 + \chi(p)p^{-k}$ for $p \nmid q$ and $h(p^a) = p^{-ka}$ for $p \mid q$, and Theorem~{3.2} applies with growth exponent~$k$. The amplitude $2|W_N|$ of the first digit mode of $\sigma_k(n;\chi)$ converges, as $N \to \infty$, to
\[
A(f) = \frac{2|\hat{c}_1(h)|}{\sqrt{1 + k^2\xi^2}} > 0.
\]
The unramified logarithmic bias of $h$ is $L_F^*/2 = \log L(k+1,\chi) - \frac{1}{2}P^*(2k+2) - \frac{1}{2}P^*(2k+1) + O(P^*(3k+1))$.
\end{corollary}

\begin{proof}
Multiplicativity and positivity follow from part~(i) of the proof of Theorem~\ref{thm:rankin_selberg}, since $\sigma_k(\cdot;\chi)$ is multiplicative and never zero. At $p \nmid q$, $|1 + \chi(p)p^k| = p^k(1 + \chi(p)p^{-k})$ because $1 - 2^{-k} > 0$, and at $p \mid q$, $\sigma_k(p^a;\chi) = 1$. So $f(p) \sim p^k$, and $\sum_p|\log h(p)|/p < \infty$: the unramified primes contribute at most $\sum_p 2p^{-k-1}$, and the finitely many ramified primes a finite amount. The Euler product is nonzero by the criterion of Theorem~{3.2}. If $\chi(2) = \pm 1$, then $|\xi\log h(2)| \leq \xi\ln 2 < \pi$; if $\chi(2) = 0$, then $h(2)^{i\xi} = e^{-2\pi ik\log_{10}2} \neq -1$, because $\log_{10}2$ is irrational. Since $h^2 = g_F$, the bias is half of~\eqref{eq:LF_Lfunction}.
\end{proof}

\noindent Because $g_F = h^2$, the first mode of the square is the second mode of $|\sigma_k(n;\chi)|$: $\hat{c}_1(g_F) = \hat{c}_2(h)$. For $\chi_4$ and $k = 1$ the Euler product gives $|\hat{c}_1(h)| = 0.343$ and $A(f) = 0.2361$, and the empirical amplitude $2|W_N|$ of $\sigma(n;\chi_4)$ at $N = 500{,}000$ is $0.2360$. The sign of $\sigma_k(n;\chi)$ is asymptotically independent of its significand.

\begin{proposition}[Sign and significand]
\label{prop:sign}
Let $\chi$, $k$ and $f = |\sigma_k(\cdot;\chi)|$ be as in Corollary~\ref{cor:abs_twisted}, let $s(n) \in \{1, -1\}$ be the sign of $\sigma_k(n;\chi)$, and let $\nu_f$ be the limit law of Theorem~{3.8} for~$f$. Then $s$ is multiplicative, with $s(p^a) = \chi(p)^a$ for $p \nmid q$ and $s(p^a) = 1$ for $p \mid q$. For each $\epsilon \in \{1, -1\}$ and every arc $I$,
\[
\frac{1}{N}\#\bigl\{n \leq N : s(n) = \epsilon,\ \log_{10}f(n) - k\log_{10}N \in I \pmod 1\bigr\} \longrightarrow \frac{\nu_f(I)}{2}.
\]
So each sign has density $1/2$, and the sign is asymptotically independent of the significand. More precisely, for every integer $j$ and every $\eta < 1/2$, $N^{-1}\sum_{n \leq N}s(n)f(n)^{ij\xi} = O_{\chi,k,j,\eta}(N^{-\eta})$.
\end{proposition}

\begin{proof}
For $p \nmid q$, $\sigma_k(p^a;\chi) = \sum_{i \leq a}\chi(p)^ip^{ik}$, and the last term outweighs the others, since $\sum_{i < a}p^{ik} < p^{ak}$; so its sign is $\chi(p)^a$. For $p \mid q$, $\sigma_k(p^a;\chi) = 1$. Since $\sigma_k(\cdot;\chi)$ is multiplicative, so is~$s$. Let $h$ be the correction factor of Corollary~\ref{cor:abs_twisted}, fix an integer $j$, and put $u(n) = s(n)h(n)^{ij\xi}$, so that $s(n)f(n)^{ij\xi} = n^{ijk\xi}u(n)$. Write $u = \chi * b$. Then $b$ is multiplicative with $b(p^a) = u(p^a) - \chi(p)u(p^{a-1})$. For $p \nmid q$, $h(p^a) = \sum_{i \leq a}\chi(p)^ip^{-ik}$, so $b(p^a) = \chi(p)^a\bigl(h(p^a)^{ij\xi} - h(p^{a-1})^{ij\xi}\bigr)$. Here $h(p^a) - h(p^{a-1}) = \chi(p)^ap^{-ak}$ and $h(p^{a-1}) \geq 1 - p^{-k} \geq 1/2$, so $|\log h(p^a) - \log h(p^{a-1})| \leq 3p^{-ak}$ and $|b(p^a)| \leq \min(2, 3|j|\xi p^{-ak})$. For $p \mid q$, $\chi(p) = 0$ and $|b(p^a)| = |u(p^a)| = 1$. With $0 < \eta < 1/2$ and $k \geq 1$, it follows that $B := \sum_{m \geq 1}|b(m)|m^{\eta - 1} < \infty$, since the finitely many $p \mid q$ contribute convergent geometric series. The partial sums of the non-principal character $\chi$ are bounded by~$q$, so
\[
\Bigl|\sum_{n \leq x}u(n)\Bigr| = \Bigl|\sum_{m \leq x}b(m)\sum_{r \leq x/m}\chi(r)\Bigr| \leq q\sum_{m \leq x}|b(m)| \leq qB\,x^{1 - \eta}.
\]
Partial summation against $n^{ijk\xi}$ gives $\sum_{n \leq N}s(n)f(n)^{ij\xi} = O\bigl((1 + |j|k\xi)qB\,N^{1 - \eta}\bigr)$, which is the last claim; it includes $j = 0$. Now let $\nu_N^\epsilon$ be the measure on $\mathbb{T}$ that counts, with weight $1/N$, the points $\log_{10}f(n) - k\log_{10}N$ with $n \leq N$ and $s(n) = \epsilon$. Since $\mathbf{1}_{s(n) = \epsilon} = (1 + \epsilon s(n))/2$, its Fourier coefficients are half those of the empirical distribution of all the points plus $\epsilon/2$ times $N^{-ijk\xi}N^{-1}\sum_{n \leq N}s(n)f(n)^{ij\xi}$, in the convention of Theorem~{3.8}. The first part tends to $\hat{\nu}_f(j)/2$ by Theorem~{3.8}(a), and the second to~$0$. So $\nu_N^\epsilon \to \nu_f/2$ weakly, and, since $\nu_f$ has a continuous distribution function, uniformly over arcs, as in the proof of Theorem~{3.8}(c).
\end{proof}

\begin{proposition}[Signs of real multiplicative functions]
\label{prop:sign_general}
Let $F$ be real, nonvanishing and multiplicative, with $f = |F|$ satisfying the hypotheses of Theorem~{3.2} with growth exponent $k > 0$ and correction factor~$g$. Let $s = \operatorname{sgn}F$, $E_- = \{p : s(p) = -1\}$, and let $\nu_N^\epsilon$ be as in the proof of Proposition~\ref{prop:sign}.
\begin{enumerate}[label=(\alph*), nosep]
\item If $\sum_{p \in E_-}1/p = \infty$, then $\nu_N^\epsilon \to \nu_f/2$ uniformly over arcs, for each~$\epsilon$.
\item If $\sum_{p \in E_-}1/p < \infty$, then $\nu_N^\epsilon$ converges uniformly over arcs to the measure with Fourier coefficients $\frac{1}{2}\bigl(\hat{\nu}_f(\ell) + \epsilon\,\hat{c}^s_\ell/(1 + ik\ell\xi)\bigr)$, $\ell \in \mathbb{Z}$, where $\hat{c}^s_\ell = \prod_p(1 - 1/p)\sum_{a \geq 0}s(p^a)g(p^a)^{i\ell\xi}p^{-a}$. The sign is then asymptotically independent of the significand if and only if $\hat{c}^s_\ell = \hat{c}^s_0\,\hat{c}_\ell(g)$ for every~$\ell$.
\end{enumerate}
\end{proposition}

\begin{proof}
For unimodular multiplicative $f_1$, $f_2$ put
\[
\mathbb{D}(f_1, f_2)^2 = \sum_p\frac{1 - \mathrm{Re}\,f_1(p)\overline{f_2(p)}}{p} = \frac{1}{2}\sum_p\frac{|f_1(p) - f_2(p)|^2}{p},
\]
a distance of $\ell^2$ type, so it obeys the triangle inequality. Fix $\ell \in \mathbb{Z}$, put $\tau = k\ell\xi$ and $u = s\,g^{i\ell\xi}$. As in the proof of Proposition~\ref{prop:sign}, the $\ell$-th Fourier coefficient of $\nu_N^\epsilon$ is $\frac{1}{2}$ that of the empirical distribution plus $\frac{\epsilon}{2}N^{-1}\sum_{n \leq N}u(n)(n/N)^{i\tau}$, and the first part tends to $\hat{\nu}_f(\ell)/2$. Since $1 - \cos x \leq \min(2, |x|)$, $\mathbb{D}(u, s)^2 \leq \sum_p\min(2, |\ell|\xi|\log g(p)|)/p < \infty$.

(a) For real $v$ and $s(p) = \pm1$, $1 - s(p)\cos(v\log p) \geq \frac{1}{4}(1 - \cos(2v\log p))$. So $\mathbb{D}(s, n^{iv})^2 = \infty$: for $v = 0$ because $\sum_{p \in E_-}1/p = \infty$, and for $v \neq 0$ because $\sum_p(1 - \cos(2v\log p))/p = \infty$ by the prime number theorem. By the triangle inequality $\mathbb{D}(u\,n^{i\tau}, n^{iv}) = \mathbb{D}(u, n^{i(v - \tau)}) = \infty$ for every real~$v$, and the theorem of Wirsing and Hal\'asz~\cite[Thm.~6.2]{elliott1979probabilistic} gives $N^{-1}\sum_{n \leq N}u(n)n^{i\tau} \to 0$.

(b) Now $\sum_p(1 - \mathrm{Re}\,u(p))/p \leq 2\sum_{p \in E_-}1/p + \mathbb{D}(u, s)^2 < \infty$, and $\sum_p|u(p) - 1|/p < \infty$, so the same theorem, applied to $u(n)n^{i\tau}$ with its parameter equal to~$\tau$, gives $\sum_{n \leq N}u(n)n^{i\tau} = \hat{c}^s_hN^{1 + i\tau}/(1 + i\tau) + o(N)$, the Euler product converging.

In both cases every Fourier coefficient of $\nu_N^\epsilon$ converges, so $\nu_N^\epsilon$ converges weakly. Since $\nu_N^+ + \nu_N^-$ is the empirical distribution, the limits are dominated by $\nu_f$, whose distribution function is continuous, and the convergence is uniform over arcs. Independence means that $\lambda^\epsilon = \rho_\epsilon\nu_f$, where $\rho_\epsilon = (1 + \epsilon\hat{c}^s_0)/2$ is the limiting mass of the sign~$\epsilon$; comparing Fourier coefficients, this holds if and only if $\hat{c}^s_\ell = \hat{c}^s_0\,\hat{c}_\ell(g)$ for every~$\ell$. In case~(a), $\rho_\epsilon = 1/2$ and the limits are $\nu_f/2$.
\end{proof}

\noindent Case~(a) contains the twisted divisor sums, for which Proposition~\ref{prop:sign} also gives a power rate, and the Liouville sign $(-1)^{\Omega(n)}$. Balanced signs do not give independence: with $s(2^a) = -1$ and $g(2^a) = \sqrt{10}$ for $a \geq 1$, and $s(p^a) = g(p^a) = 1$ at every odd prime power, the sign has mean zero ($\hat{c}^s_0 = 0$) but $\hat{c}^s_1 = 1 \neq \hat{c}^s_0\,\hat{c}_1(g)$. Unequal masses do not prevent independence: if $s(n) = -1$ exactly when $3 \mid n$, and $g = 1$, then $\hat{c}^s_\ell = 1/3 = \hat{c}^s_0\,\hat{c}_\ell(g)$ for every~$\ell$.

\section{Proofs of Propositions~{3.9} and~{6.3}}
\label{sec:S_added}

\begin{proof}[Proof of Proposition~{3.9}]
\emph{Step 1 (each mode, uniformly).} For $\ell \geq 1$ put $a_\ell(n) = g(n)^{i\ell\xi}$ and write $a_\ell = 1 * b_\ell$, so that $b_\ell(p^j) = a_\ell(p^j) - a_\ell(p^{j-1})$, $|b_\ell(p)| \leq \min(2, \ell\xi C_0p^{-\vartheta})$ and $|b_\ell(p^j)| \leq 2$ for $j \geq 2$. Fix $0 < \eta < \min(\vartheta, 1/2)$ and put $B_\ell = \sum_{m \geq 1}|b_\ell(m)|m^{\eta - 1}$. Then $\log B_\ell \leq \sum_p\sum_{j \geq 1}|b_\ell(p^j)|p^{-j(1-\eta)}$. The terms with $j \geq 2$ add up to at most $2\sum_p\sum_{j \geq 2}p^{-j(1-\eta)} < \infty$, because $2(1 - \eta) > 1$. For $j = 1$ let $Y = \max\bigl(1, (\ell\xi C_0)^{1/\vartheta}\bigr)$. The primes $p \leq Y$ contribute at most $2\sum_{n \leq Y}n^{\eta - 1} \ll Y^\eta$, and the primes $p > Y$ at most $\ell\xi C_0\sum_{n > Y}n^{\eta - \vartheta - 1} \ll \ell\xi C_0Y^{\eta - \vartheta} \leq Y^\eta$. Hence $\log B_\ell \leq C_1(1 + \ell^{\eta/\vartheta})$, with $C_1$ depending on $C_0$, $\vartheta$ and~$\eta$. Since $\sum_jb_\ell(p^j)p^{-j} = (1 - 1/p)\sum_ja_\ell(p^j)p^{-j}$, we have $\sum_mb_\ell(m)/m = \hat{c}_\ell(g)$, and
\[
\sum_{n \leq x}a_\ell(n) = \sum_{m \leq x}b_\ell(m)\Bigl\lfloor\frac{x}{m}\Bigr\rfloor = \hat{c}_\ell(g)\,x + E_\ell(x),
\]
where $|E_\ell(x)| \leq x\sum_{m > x}|b_\ell(m)|/m + \sum_{m \leq x}|b_\ell(m)| \leq 2B_\ell x^{1-\eta}$.
Put $\tau = kh\xi$. The $\ell$-th Fourier coefficient of $\nu_N$ is $\hat{\mu}_N(\ell) = N^{-1}\sum_{n \leq N}a_\ell(n)(n/N)^{i\tau}$. Partial summation, with $\int_1^N x\,d(x/N)^{i\tau} = i\tau(N - N^{-i\tau})/(1 + i\tau)$, gives
\[
\hat{\mu}_N(\ell) = \frac{\hat{c}_\ell(g)}{1 + i\tau} + O\Bigl(\frac{|\tau|}{N}\Bigr) + O\Bigl(\frac{1}{N}\Bigl(|E_\ell(N)| + |\tau|\int_1^N\frac{|E_\ell(x)|}{x}\,dx\Bigr)\Bigr) = \hat{\nu}_f(\ell) + O\bigl((1 + \ell)B_hN^{-\eta}\bigr),
\]
with an implied constant depending on $k$ and~$\eta$. The coefficients with $\ell < 0$ are the complex conjugates.

\emph{Step 2 (smoothing).} Let $K_H(x) = \sum_{|\ell| \leq H}(1 - |\ell|/(H+1))e(\ell x)$ be the Fej\'er kernel. It is nonnegative with integral~$1$, and $K_H(x) \leq 1/((H+1)\sin^2\pi x) \leq 1/(4(H+1)x^2)$ for $|x| \leq 1/2$, so for $0 < \varepsilon \leq 1/4$ its mass outside $[-\varepsilon, \varepsilon]$ is $\tau_\varepsilon \leq 1/(2(H+1)\varepsilon)$. Let $M$ bound the density of $\nu_f$ (Theorem~{3.8}(b)). Since $\nu_N(I) - \nu_f(I) = \nu_f(I^c) - \nu_N(I^c)$ and $I^c$ is an arc, it suffices to treat arcs $I$ of length at most $1/2$. Let $I^+$ be $I$ lengthened by $\varepsilon$ at each end. For $x \in I$, $(\mathbf{1}_{I^+} * K_H)(x) \geq 1 - \tau_\varepsilon$, so $\mathbf{1}_I \leq \mathbf{1}_{I^+} * K_H + \tau_\varepsilon$. Integrating against $\nu_N$, and using $|\hat{\mathbf{1}}_{I^+}(\ell)| \leq 1/(\pi|\ell|)$ for $\ell \neq 0$,
\[
\nu_N(I) \leq \int(\mathbf{1}_{I^+} * K_H)\,d\nu_f + \tau_\varepsilon + \frac{2}{\pi}\sum_{\ell=1}^H\frac{|\hat{\mu}_N(\ell) - \hat{\nu}_f(\ell)|}{\ell}.
\]
Here $\int(\mathbf{1}_{I^+} * K_H)\,d\nu_f = \int K_H(y)\nu_f(I^+ - y)\,dy \leq \nu_f(I) + 4M\varepsilon + \tau_\varepsilon$, since $I^+ - y$ lies within $2\varepsilon$ of $I$ at each end when $|y| \leq \varepsilon$. Shrinking $I$ by $\varepsilon$ at each end gives the lower bound in the same way (if $|I| < 2\varepsilon$ the lower bound is trivial, since then $\nu_f(I) \leq 2M\varepsilon$). Hence
\[
\sup_I|\nu_N(I) - \nu_f(I)| \leq 4M\varepsilon + \frac{1}{(H+1)\varepsilon} + \frac{2}{\pi}\sum_{\ell=1}^H\frac{|\hat{\mu}_N(\ell) - \hat{\nu}_f(\ell)|}{\ell}.
\]

\emph{Step 3 (choice of parameters).} Take $\varepsilon = H^{-1/2}$ and $H = \lceil(\log N)^{2B}\rceil$, and choose $\eta < \min(\vartheta, 1/2)$ with $2B\eta < \vartheta$. The first two terms are $O((\log N)^{-B})$. By Step~1 the sum is $\ll HN^{-\eta}\exp\bigl(C_1(1 + H^{\eta/\vartheta})\bigr)$, and $H^{\eta/\vartheta} \ll (\log N)^{2B\eta/\vartheta}$ with exponent below~$1$, so the sum is $O(N^{-\eta/2})$. The last two claims follow, because $|D_N(f) - D(\nu_f)| \leq \sup_I|\nu_N(I) - \nu_f(I)|$, and the frequency of digit $d$ is $\nu_N(I_d - r_N)$ while $\nu_f(I_d - r_N) = F_d(r_N)$. For $\sigma_k$, $0 < \log g_k(p) = \log(1 + p^{-k}) \leq p^{-k}$.
\end{proof}

\noindent\emph{The exponent of a fixed mode for $0 < k < 1$.} For $\sigma_k$ with $0 < k < 1$ and a fixed $\ell \neq 0$, the bound $|b_\ell(p^j)| \leq |\ell|\xi p^{-jk}$ makes $\sum_m|b_\ell(m)|m^{\eta - 1}$ converge for every $\eta < k$, so Step~1 gives the error $O(N^{-\eta})$ for these~$\eta$. No $\eta > k$ is possible, so $k$ is the supremum of the admissible exponents; whether $\eta = k$ itself is admissible is left open. Put $\tau = \ell\xi$ and $D(s) = \sum_ng_k(n)^{i\tau}n^{-s}$. Near $s_0 = 1 - k$, $D(s) = \zeta(s)\zeta(s+k)^{i\tau}H(s)$ with $H$ holomorphic and not identically zero, because the local factors of $H$ are $1 + O(p^{-\sigma - 2k} + p^{-2(\sigma + k)})$ there. Since $\zeta(s_0) \neq 0$ and $\tau \neq 0$, $D$ has a branch point at $s_0$. An error $O(N^{-\eta})$ with $\eta > k$ would, by partial summation, continue $D(s - ikt)$ meromorphically to $\mathrm{Re}\,s > 1 - \eta$ with its only pole at $1 + ikt$, which the branch point at $s_0 + ikt$ forbids.

\noindent\emph{A faster rate.} If $\eta$ shrinks with $N$, Steps~1 to~3 give more. Put $T = \log N$, $S = \sqrt{T\log T}$, $a = \sqrt{\vartheta}/4$, $H = \lfloor e^{aS}\rfloor$, $\varepsilon = H^{-1/2}$ and $\eta = 2a\sqrt{\log T/T}$. In Step~1 bound the primes $p \leq Y = \max(1, (H\xi C_0)^{1/\vartheta})$ by $2Y^\eta\sum_{p \leq Y}1/p$. Then $\max_{\ell \leq H}\log B_\ell \ll 1 + Y^\eta\log\log(3Y) = T^{1/8 + o(1)} = o(S)$, since $Y^\eta = \exp(\eta\log Y) = T^{1/8 + o(1)}$ and $\log\log(3Y) = O(\log T)$. The mode errors are at most $(1 + \ell)e^{-2aS + o(S)}$, their weighted sum over $\ell \leq H$ is at most $e^{-aS + o(S)}$, and Step~2 gives
\[
\sup_I|\nu_N(I) - \nu_f(I)| \ll H^{-1/2} \ll \exp\Bigl(-\frac{\sqrt{\vartheta}}{8}\sqrt{\log N\log\log N}\Bigr).
\]

\begin{proof}[Proof of Proposition~{6.3}]
We keep one more term in each step of the proof of Theorem~{6.1}, with its notation and $0 \leq \varepsilon \leq \varepsilon_0$.

\emph{Local factors.} The argument that gives~\textup{(18)} also bounds the second derivative, $|\partial_\varepsilon^2R_\varepsilon(p)| \leq C_\ell(\log p)^2/p^2$, because $|\partial_\varepsilon^2\log g_\varepsilon(p^a)| \leq (a\log p)^2$ and the term $\partial_\varepsilon^2u_\varepsilon(p)$, of size $(\log p)^2/p$, enters $\partial_\varepsilon^2R_\varepsilon$ only multiplied by $1/L_\varepsilon(p) - 1 = O(1/p)$. Hence $\sum_pR_\varepsilon(p) = \sum_pR_0(p) + \varepsilon\sum_pR_0'(p) + O_\ell(\varepsilon^2)$, where $R_0'(p) = \partial_\varepsilon R_\varepsilon(p)|_{\varepsilon = 0}$. At $\varepsilon = 0$, $g_0(p^a) = a + 1$ and $\partial_\varepsilon\log g_\varepsilon(p^a)|_{\varepsilon = 0} = -(a + 1)^{-1}\sum_{j \leq a}j\log p = -\frac{a}{2}\log p$, so $\partial_\varepsilon L_\varepsilon(p)|_{\varepsilon = 0} = -\frac{i\tau}{2}\log p\,(1 - 1/p)T_p$, while $L_0(p) = (1 - 1/p)S_p$. Since $B'(0) = -itz/2$, $\partial_\varepsilon u_\varepsilon(p)|_{\varepsilon = 0} = -\frac{itz}{2}\frac{\log p}{p}$. Therefore
\[
R_0'(p) = -\frac{i\tau}{2}\log p\Bigl(\frac{T_p}{S_p} - \frac{z}{p}\Bigr).
\]

\emph{The prime sum.} In Step~2 of that proof, $B(\varepsilon\ln 2) = z - 1 + B'(0)\varepsilon\ln 2 + O(\varepsilon^2)$ and $\int_0^{\varepsilon\ln 2}(B(u) - z + 1)\,du/u = B'(0)\varepsilon\ln 2 + O(\varepsilon^2)$. Since $|B'(u) - B'(0)| \leq \|B''\|_\infty u$ and $\int_{\ln 2}^\infty y|E(e^y)|\,dy < \infty$, the last term there is $-\varepsilon B'(0)\int_{\ln 2}^\infty E(e^y)\,dy + O(\varepsilon^2)$. Hence
\[
\sum_p\frac{B(\varepsilon\log p)}{p} = (z - 1)\log(1/\varepsilon) + (z - 1)M + \mathcal{J}_\ell + \varepsilon B'(0)K + O_\ell(\varepsilon^2),
\]
where $K = \ln 2\,(\ln\ln 2 + M - 1) - \int_{\ln 2}^\infty E(e^y)\,dy$.
The same partial summation applied to $\sum_{p \leq x}\log p/p$ shows that $K = \lim_{x \to \infty}\bigl(\sum_{p \leq x}\log p/p - \log x\bigr)$, and $\sum_{n \leq x}\Lambda(n)/n = \log x - \gamma + o(1)$ gives $K = -\gamma - \sum_p\log p/(p(p-1))$.

\emph{Assembly.} Adding, the coefficient of $\varepsilon$ in $\log\hat{c}_\ell(g_\varepsilon)$ is
\[
B'(0)K + \sum_pR_0'(p) = \frac{itz}{2}\Bigl(\gamma + \sum_p\frac{\log p}{p(p-1)}\Bigr) - \frac{i\tau}{2}\sum_p\log p\Bigl(\frac{T_p}{S_p} - \frac{z}{p}\Bigr) = A_\ell,
\]
since $z/p + z/(p(p-1)) = z/(p-1)$. The series converges absolutely: $S_p = 1 + z/p + O(p^{-2})$ and $T_p = z/p + O(p^{-2})$, so $T_p/S_p - z/(p-1) = O(p^{-2})$. Finally $A_\varepsilon = 2|\hat{c}_1(g_\varepsilon)|(1 + O(\varepsilon^2)) = C\varepsilon^\beta\exp(\varepsilon\,\mathrm{Re}\,A^{(1)} + O(\varepsilon^2))$, and $\mathrm{Re}\,A^{(1)} \approx -1.26724$. The script \texttt{cert\_A1\_iv.py} encloses $A^{(1)}$ by interval arithmetic and gives $|A_1 - (-1.2672368 + 1.3719147i)| < 2.2 \times 10^{-8}$. It sums $T_p/S_p - z/(p-1)$ over the primes below $X = 2 \times 10^5$, with the omitted terms of each local series enclosed. For $p > X$, with $x = 1/p$, the coefficients $q_j$ of $T/S$ satisfy $|q_j| \leq 2^j - 1$, so $T_p/S_p - z/(p-1) = d_2/(p^2 - 1) + R_p$ with $d_2 = 2\cdot 3^{i\tau} - z^2 - z$ and $|R_p| \leq (8/(1 - 2x) + 4/(1 - x))x^3$. The first part sums to $d_2(-\zeta'(2)/\zeta(2) - \sum_{p \leq X}\log p/(p^2 - 1))$, with $-\zeta'(2)$ enclosed by a partial sum and integral bounds, and the second is bounded by $\sum_{p \leq x}\log p < x\ln 4$. (The floating-point script \texttt{cert\_A1.py}, with the primes below $2 \times 10^8$, agrees.)
\end{proof}

\section{Computational certificates}
\label{sec:S_certs}

The repository named in the Data and Code Availability statement of the main text holds the six scripts of Table~\ref{tab:S_certs} in its folder \texttt{certificates/}. Each bounds, by interval arithmetic (\texttt{mpmath.iv}, outward rounding), numerical inequalities used in a proof. Each also tests planted faults, tightened constants that are false, and fails unless it rejects them. The command \texttt{bash check.sh} runs all six scripts in about one minute, reports PASS or FAIL for each, and exits with a nonzero status if any check fails; \texttt{tests/test\_runner\_fails.sh} plants a false inequality in a copy and confirms that \texttt{check.sh} then fails. The folder \texttt{checks/} also holds \texttt{cert\_A1\_iv.py} and \texttt{cert\_A1.py} (Proposition~{6.3}), \texttt{check\_\allowbreak tableS1.py} (Table~\ref{tab:lambda_k_values}), \texttt{second\_\allowbreak digit\_\allowbreak exact.py} (\S\ref{sec:S_second}) and \texttt{cert\_\allowbreak phi1\_\allowbreak iv.py} (the digit-1 limit points of \S{7.3}). The integral bounds of Lemma~\ref{lem:S_modes} are proved in the text and need no certificate.

\begin{table}[H]
\centering
\caption{Certificate scripts. Precision is that of the interval arithmetic; prime sums run to the stated bound and the tail is bounded explicitly.}
\label{tab:S_certs}
\small
\begin{tabular}{@{}p{2.2cm}p{7.6cm}p{4.4cm}p{2.4cm}@{}}
\toprule
\textbf{Script} & \textbf{Quantities bounded} & \textbf{Used in} & \textbf{Precision} \\
\midrule
\texttt{certify.py} & Monotonicity $A_1 > \cdots > A_5$; the constants $2.82$, $1.093$, $3.28$; $|\varepsilon_k| \leq 0.05$ for $k \leq 7$ and the bound for $k \geq 8$; $|\arg\hat{c}_1| \leq 1.56$ for $k \leq 6$; $\|E_k\|_2 \leq 0.18$ for $k = 1, 2$ & Propositions~{3.11} and~\ref{prop:effective_bound}; Corollary~{3.14} & 80 bits; Euler products over $p \leq X$, tail from explicit bounds \\
\texttt{cert\_dn.py} & $1 - P(2) > 0.5477$; $0.5477 - 2/11 > 0.3658$; $2\sqrt{11} \leq 6.634$; $\pi(N) \leq N/2$ & Proposition~{5.2} & 80 bits \\
\texttt{cert\_misc.py} & Second-digit constants $0.151$, $0.668$, $0.459$, $0.33$, $0.65$, $0.0457$, $57$; the bound $0.42$; the monotonicity constants for $k \geq 5$ & \S\ref{sec:S_second}; Proposition~{3.11} & 80 bits \\
\texttt{cert\_s29.py} & Constants of Lemma~{5.7}, Theorem~{3.8}(e), Theorem~{4.1}, Theorem~{6.1} ($\ell = 1$) and Theorem~{C} & As listed & 100 bits \\
\texttt{cert\_s30.py} & The phase bound of Corollary~{3.14} for every real $k \geq 1$ ($S < 1.56$); a sampled check of Lemma~\ref{lem:S_p2} & Corollary~{3.14}; \S\ref{subsec:gaussian_regime} & Intervals to $p \leq 10^4$ \\
\texttt{cert\_s7.py} & Constants of Lemmas~\ref{lem:S_dioph2} and~\ref{lem:S_G}, and the partial quotients of $\log_{10}2$ & \S\ref{sec:S_proofs} & 100 bits; primes to $10^6$ \\
\bottomrule
\end{tabular}
\end{table}

{\small
\bibliographystyle{plain}
\bibliography{zeta_RJ_vFINAL}
}